\documentclass[11pt]{article}

\usepackage{color}
\usepackage{amsmath}
\usepackage{graphicx}
\usepackage{amsfonts,color}
\usepackage{amsmath,amssymb}
\usepackage{mathtools}
\usepackage{amsthm}
\usepackage[english]{babel}
\usepackage[utf8]{inputenc}
\usepackage{mathrsfs}
\usepackage{dsfont}
\usepackage{hyperref}
\hypersetup{hidelinks}
\usepackage{tikz}
\usetikzlibrary{arrows.meta,positioning,calc}

\usepackage{bbm}
\newcommand{\id}{{\boldsymbol{\mathbbm{1}}}}

\newcommand{\tr}{\operatorname{tr}}
\newcommand{\sym}{\operatorname{sym}}
\newcommand{\skw}{\operatorname{skew}}
\newcommand{\Curl}{\operatorname{Curl}}
\newcommand{\Div}{\operatorname{Div}}
\newcommand{\anti}{\operatorname{anti}}
\newcommand{\axl}{\operatorname{axl}}
\newcommand{\Cof}{\operatorname{Cof}}
\newcommand{\D}{\mathrm{D}}
\newcommand{\eps}{\varepsilon}
\newcommand{\Wstr}{W_{\rm str}}
\newcommand{\so}{\mathfrak{so}(3)}
\newcommand{\SO}{{\rm SO}(3)}
\newcommand{\Lp}[1]{{\rm L}^{#1}}
\newcommand{\Hs}[1]{{\rm H}^{#1}}
\DeclareMathOperator*{\esssup}{ess\,sup}

\newtheorem{theorem}{Theorem}[section]
\newtheorem{lemma}[theorem]{Lemma}
\newtheorem{proposition}[theorem]{Proposition}

\theoremstyle{definition}
\newtheorem{remark}[theorem]{Remark}
\newtheorem{definition}[theorem]{Definition}

\begin{document}

\title{Global finite-energy weak solutions for geometrically nonlinear Cosserat elastodynamics with dislocation-density curvature energy}

\author{Ionel-Dumitrel Ghiba\thanks{ Ionel-Dumitrel Ghiba, Department of Mathematics, Alexandru Ioan Cuza University of Ia\c si, Blvd. Carol I, no. 11, 700506 Ia\c si, Romania; and Octav Mayer Institute of Mathematics of the Romanian Academy, Ia\c si Branch, 700505 Ia\c si, Romania; email: dumitrel.ghiba@uaic.ro.} \quad and \quad
Claudiu M\^{i}ndril\u{a}\thanks{Corresponding author: Claudiu M\^{i}ndril\u{a}, ``Gheorghe Mihoc--Caius Iacob'' Institute of Mathematical Statistics and Applied Mathematics of the Romanian Academy, Bucharest, Romania; and D\'epartement de Math\'ematique, Universit\'e Libre de Bruxelles, Belgium; email: claudiu.mindrila@ismma.ro}}

\maketitle

\begin{abstract}
We prove the existence of global finite-energy weak solutions for the three-dimensional geometrically nonlinear Cosserat elastodynamics. We consider the general isotropic quadratic positive definite strain energy with arbitrary coercive constitutive coefficients and the quadratic curvature energy of the dislocation density tensor $R^T\Curl R$. The micro-inertia is scalar, and body forces and body couples are included. The rotation constraint  $R\in {\rm SO}(3)$ is treated as for wave maps, by an invariant penalization, and the rotational equation is tested with spatial tangent fields, since only these fields are compatible with the operator $\Curl$. The gradient of the microrotation is controlled, but only after the rotation constraint is recovered.
\end{abstract}

\medskip
\noindent\textbf{Keywords.} nonlinear Cosserat elasticity; elastodynamics; micropolar continuum; dislocation density tensor; wave maps; weak solutions; finite energy; invariant penalization; compensated compactness; conservation of angular momentum.

\medskip
\noindent\textbf{2020 Mathematics Subject Classification.} 35L70, 35Q74, 74A35, 74B20, 74H20.

\section{Introduction}\label{s1}\setcounter{equation}{0}

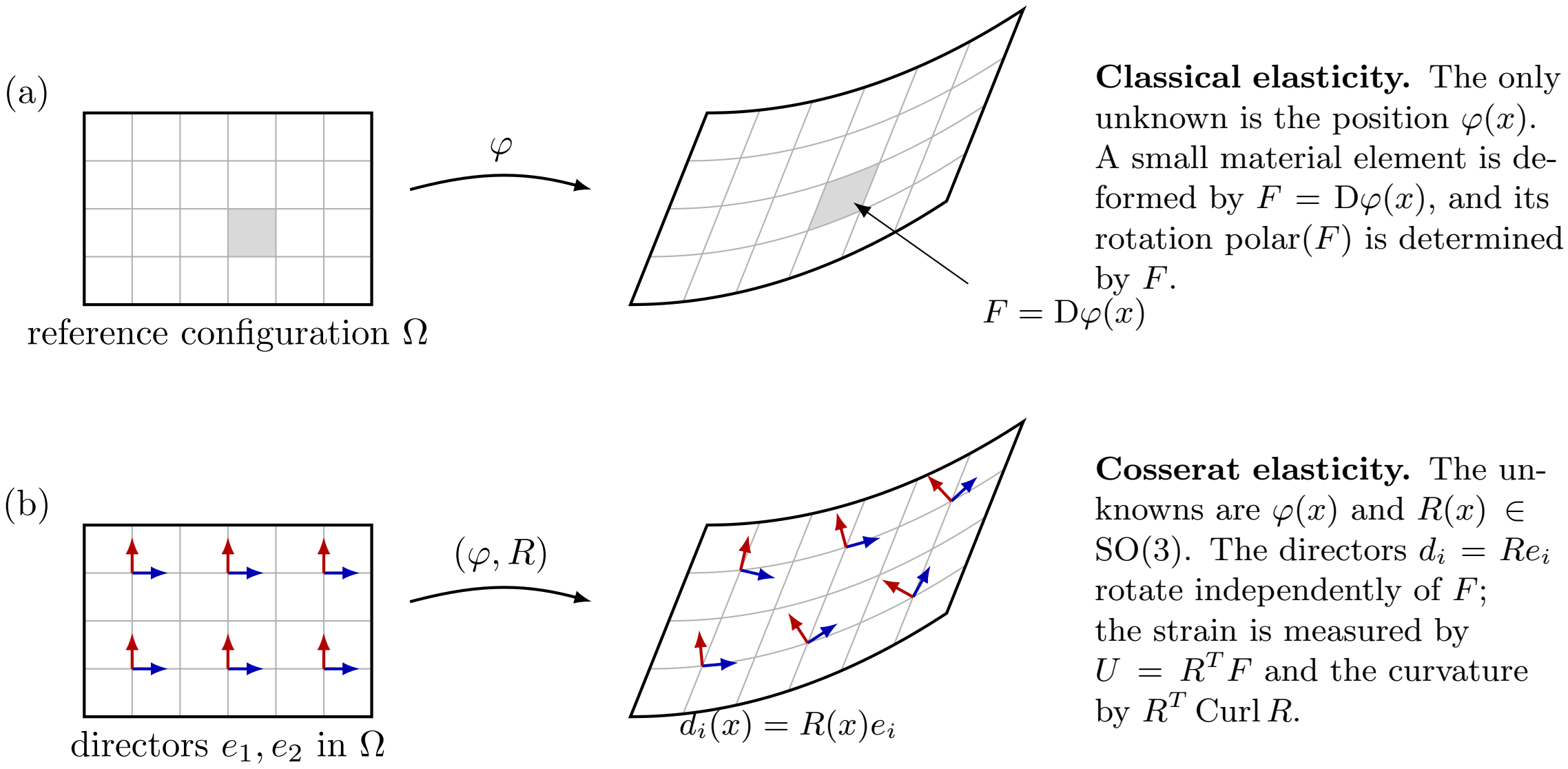
\begin{figure}[t]
\centering
\begin{tikzpicture}[scale=0.92,font=\small,>={Latex[length=1.7mm]},
 declare function={px(\a,\b)=1.1*\a+0.4*\b; py(\a,\b)=\b+0.12*\a*\a; th(\a,\b)=28*\a-18*\b;},
 txt/.style={align=left,anchor=west,text width=4.6cm,font=\footnotesize}]
% ---------- (a) classical elasticity
\node at (-0.6,2.2) {(a)};
\fill[gray!30] (1.5,0.5) rectangle (2,1);
\draw[step=0.5,gray!60] (0,0) grid (3,2);
\draw[thick] (0,0) rectangle (3,2);
\node[anchor=north] at (1.5,0) {reference configuration $\Omega$};
\draw[->,thick] (3.4,1.2) to[bend left=15] node[above] {$\varphi$} (5.3,1.2);
\begin{scope}[shift={(5.7,0)}]
\fill[gray!30] plot[domain=1.5:2,variable=\t] ({px(\t,0.5)},{py(\t,0.5)}) -- plot[domain=0.5:1,variable=\t] ({px(2,\t)},{py(2,\t)}) -- plot[domain=2:1.5,variable=\t] ({px(\t,1)},{py(\t,1)}) -- plot[domain=1:0.5,variable=\t] ({px(1.5,\t)},{py(1.5,\t)}) -- cycle;
\foreach \X in {0,0.5,...,3} \draw[gray!60] plot[domain=0:2,samples=8,variable=\t] ({px(\X,\t)},{py(\X,\t)});
\foreach \Y in {0,0.5,...,2} \draw[gray!60] plot[domain=0:3,samples=20,smooth,variable=\t] ({px(\t,\Y)},{py(\t,\Y)});
\draw[thick] plot[domain=0:3,samples=20,smooth,variable=\t] ({px(\t,0)},{py(\t,0)}) -- plot[domain=0:2,samples=8,variable=\t] ({px(3,\t)},{py(3,\t)}) -- plot[domain=3:0,samples=20,smooth,variable=\t] ({px(\t,2)},{py(\t,2)}) -- cycle;
\draw[->] ({px(1.75,0.75)+1.3},{py(1.75,0.75)-0.9}) node[anchor=north west,font=\footnotesize] {$F=\D\varphi(x)$} -- ({px(1.75,0.75)+0.1},{py(1.75,0.75)-0.05});
\end{scope}
\node[txt] at (10.4,1.3) {\textbf{Classical elasticity.} The only unknown is the position $\varphi(x)$. A small material element is deformed by $F=\D\varphi(x)$, and its rotation ${\rm polar}(F)$ is determined by $F$.};
% ---------- (b) Cosserat elasticity
\begin{scope}[yshift=-4.3cm]
\node at (-0.6,2.2) {(b)};
\draw[step=0.5,gray!60] (0,0) grid (3,2);
\draw[thick] (0,0) rectangle (3,2);
\foreach \X in {0.5,1.5,2.5} \foreach \Y in {0.5,1.5} {
 \draw[->,thick,blue!70!black] (\X,\Y) -- ++(0.38,0);
 \draw[->,thick,red!70!black] (\X,\Y) -- ++(0,0.38);}
\node[anchor=north] at (1.5,0) {directors $e_1,e_2$ in $\Omega$};
\draw[->,thick] (3.4,1.2) to[bend left=15] node[above] {$(\varphi,R)$} (5.3,1.2);
\begin{scope}[shift={(5.7,0)}]
\foreach \X in {0,0.5,...,3} \draw[gray!60] plot[domain=0:2,samples=8,variable=\t] ({px(\X,\t)},{py(\X,\t)});
\foreach \Y in {0,0.5,...,2} \draw[gray!60] plot[domain=0:3,samples=20,smooth,variable=\t] ({px(\t,\Y)},{py(\t,\Y)});
\draw[thick] plot[domain=0:3,samples=20,smooth,variable=\t] ({px(\t,0)},{py(\t,0)}) -- plot[domain=0:2,samples=8,variable=\t] ({px(3,\t)},{py(3,\t)}) -- plot[domain=3:0,samples=20,smooth,variable=\t] ({px(\t,2)},{py(\t,2)}) -- cycle;
\foreach \X in {0.5,1.5,2.5} \foreach \Y in {0.5,1.5} {
 \draw[->,thick,blue!70!black] ({px(\X,\Y)},{py(\X,\Y)}) -- ++({th(\X,\Y)}:0.38);
 \draw[->,thick,red!70!black] ({px(\X,\Y)},{py(\X,\Y)}) -- ++({th(\X,\Y)+90}:0.38);}
\node[anchor=north,font=\footnotesize] at ({px(1.5,0)},{py(1.5,0)-0.05}) {$d_i(x)=R(x)e_i$};
\end{scope}
\node[txt] at (10.4,1.3) {\textbf{Cosserat elasticity.} The unknowns are $\varphi(x)$ and $R(x)\in\SO$. The directors $d_i=Re_i$ rotate independently of $F$; the strain is measured by $U=R^TF$ and the curvature by $R^T\Curl R$.};
\end{scope}
\end{tikzpicture}
\caption{Classical elasticity and Cosserat elasticity (two-dimensional sketch). (a) In classical elasticity a material point has only a position. A small material element (shaded) is deformed by the deformation gradient $F=\D\varphi$, and its rotation is the orthogonal factor ${\rm polar}(F)$ in the polar decomposition $F={\rm polar}(F)\sqrt{F^TF}$, which is determined by $\varphi$. (b) In the Cosserat theory each material point carries, in addition, a triad of orthonormal directors $d_i(x,t)=R(x,t)e_i$, $R\in\SO$, which rotates independently of the deformation. The strain is measured by the first Cosserat deformation tensor $U=R^TF$, which is not symmetric in general, and the curvature by the change of the triad from point to point, here through the dislocation density tensor $R^T\Curl R$. If $R={\rm polar}(F)$, the triad follows the material element and $U=\sqrt{F^TF}$ is symmetric. The rotation of the triads has its own inertia, given by the kinetic energy $\frac{\mu_r}2|R_t|^2$.}\label{fig0}
\end{figure}

In the geometrically nonlinear Cosserat theory, besides its position $\varphi(x,t)$, each material point of an elastic body carries an independent triad of orthonormal directors, described by a microrotation $R(x,t)\in{\rm SO}(3)=\{R\in\mathbb{R}^{3\times3}:R^TR=\id,\ \det R=1\}$. In classical elasticity only the positions of the material points are unknown, and the rotation of a small material element is determined by the deformation gradient. In the Cosserat theory the microrotation is an additional independent unknown, see Figure~\ref{fig0}. In this paper we prove the existence of global finite-energy weak solutions of the corresponding three-dimensional initial-boundary value problem of elastodynamics. Let $\Omega\subset\mathbb{R}^3$ be the reference configuration, $F=\D\varphi$ the deformation gradient and $Z=R_tR^T$ the angular velocity of the microrotation, which, since $RR^T=\id$, belongs to the space $\mathfrak{so}(3)$ of skew-symmetric $3\times3$ matrices. 

The system of partial differential equations studied in our paper reads
\begin{align}
\rho\,\varphi_{tt}&=\Div P(R,\D\varphi)+f,\notag\\
\mu_r\,Z_t+\kappa\,\skw\big((\Curl\Curl R)\,R^T\big)&=\skw\big(P(R,\D\varphi)\,\D\varphi^T\big)+M\qquad\text{in }\Omega\times(0,T),\label{sys}
\end{align}
where $P(R,F)=R\,\Wstr'(R^TF)$ is the first Piola--Kirchhoff stress tensor, $\Wstr$ is the general isotropic quadratic Cosserat strain energy
\begin{align}
\Wstr(U)=\mu\,|\sym(U-\id)|^2+\mu_c\,|\skw U|^2+\frac{\lambda}{2}\,\tr^2(U-\id),\qquad U=R^TF\in \mathbb{R}^{3\times 3},\label{gcei0}
\end{align}
where $\id$ is the identity matrix, $\sym U$ and $\skw U$ are the symmetric and the skew-symmetric parts of $U$, $\tr U$ is its trace and $|U|^2=\tr(U^TU)$ defines the Frobenius norm of the matrix $U$. Moreover, $\Wstr'(U)\in\mathbb{R}^{3\times3}$ is the matrix which represents the derivative of $\Wstr$, so that $\frac{d}{ds}\Wstr(U+sH)|_{s=0}=\tr(\Wstr'(U)^TH)$ for all $H\in\mathbb{R}^{3\times3}$. The operators $\Div$ and $\Curl$ act on the rows of matrix fields. The basic notation is fixed in Section~\ref{s2.1}, and further notation is introduced at its first use. The first equation is the balance of linear momentum and the second one is the balance of angular momentum of the microstructure. Here $\rho>0$ is the mass density, $\mu_r>0$ is the scalar micro-inertia, $f$ is the body force and $M$ is the body couple. 

We complete the system with the boundary conditions \begin{align}\varphi=x \qquad \text{and}\qquad  \skw\big((\Curl R)\,\anti(n)\,R^T\big)=0\qquad  \text{on}\qquad  \partial\Omega
\end{align}
and with initial conditions for $\varphi,\varphi_t,R,R_t$. Here $n$ is the unit outward normal and $\anti(n)b=n\times b$. 

The system \eqref{sys} is formally derived from the stored energy
\begin{align*}
\mathcal E(\varphi,R)=\int_\Omega\Big[\Wstr(R^T\D\varphi)+\frac\kappa2\,|\Curl R|^2\Big]\,dx,\qquad\kappa>0,
\end{align*}
where $|\Curl R|=|R^T\Curl R|$ is the norm of the dislocation density tensor. The notation, the balance laws and the variational origin of \eqref{sys} are presented in Section~\ref{s2}. There we also say which parts of the derivation are known. Our main result is the following (the precise statement is Theorem~\ref{th2}).

\begin{theorem}\label{th0}
Let $\Omega\subset\mathbb{R}^3$ be a bounded Lipschitz domain, $T>0$, $\rho,\mu_r,\kappa>0$, and let $\mu>0$, $\mu_c>0$, $2\mu+3\lambda>0$. Let $\varphi_0-\mathrm{id}\in{\rm H}^1_0(\Omega;\mathbb{R}^3)$, where $\mathrm{id}(x)=x$, $v_0\in{\rm L}^2(\Omega;\mathbb{R}^3)$, $R_0\in{\rm H}^1(\Omega;{\rm SO}(3))$ (that is, $R_0\in{\rm H}^1(\Omega;\mathbb{R}^{3\times3})$ and $R_0(x)\in{\rm SO}(3)$ for a.e. $x$), $Z_0\in{\rm L}^2(\Omega;\mathfrak{so}(3))$, $f\in{\rm L}^1(0,T;{\rm L}^2(\Omega;\mathbb{R}^3))$ and $M\in{\rm L}^1(0,T;{\rm L}^2(\Omega;\mathfrak{so}(3)))$. Then the system \eqref{sys}, with the above boundary conditions and the initial conditions $\varphi(0)=\varphi_0$, $\varphi_t(0)=v_0$, $R(0)=R_0$, $R_t(0)=Z_0R_0$, has a global finite-energy weak solution with $R(x,t)\in{\rm SO}(3)$, and this solution satisfies the mechanical energy inequality \eqref{eat}.
\end{theorem}

As far as we are aware, this is the first global existence result for the geometrically nonlinear Cosserat elastodynamics in three dimensions. Already in \cite{BoehmerNeffSeymenoglu2016} it was remarked that no existence theorems were known for the geometrically nonlinear dynamical Cosserat or micromorphic models. In the static case the situation is different. The existence of minimizers for finite-strain micromorphic and Cosserat models is known in several settings \cite{Neff2006,NeffBirsanOsterbrink2015,LankeitNeffOsterbrink2017}. The regularity of the solutions of static Cosserat variational problems has been studied by Gastel \cite{Gastel2019}, Li and Wang \cite{LiWang2022} and H\"usken \cite{Huesken2025}. The fully nonlinear dynamical Cosserat equations have been considered, until now, only in connection with special wave and soliton solutions \cite{BoehmerNeffSeymenoglu2016,BoehmerLeeNeff2019}. For the strain measures and the balance laws of micropolar continua we refer to \cite{PietraszkiewiczEremeyev2009,Eringen1999}.

At the energy level we have to manage with two main difficulties at the same time. The first one is the pointwise constraint $R(x,t)\in{\rm SO}(3)$, since weak limits do not preserve it. The second one is the elastic torque $\skw(PF^T)$ in the second equation of \eqref{sys}. For general constitutive coefficients this torque is quadratic in $F$ (it is affine only for $\mu_c=\mu$, $\lambda=0$, see Proposition~\ref{p1}), while the energy gives only the weak ${\rm L}^2$-compactness of $F$, and therefore its limit cannot be identified term by term.

The treatment of the rotation constraint is closely related to the theory of wave maps. In order to construct global finite-energy weak solutions for the ${\rm SU}(2)$ $\sigma$-model, Shatah \cite{Shatah1988} has used a penalization, and Freire \cite{Freire1996} has extended the argument to compact homogeneous spaces. Further existence and weak compactness results in the energy class have been obtained by M\"uller and Struwe and by Freire, M\"uller and Struwe \cite{MullerStruwe1996,FreireMuellerStruwe1997,FreireMuellerStruwe1998}, see also the monograph of Shatah and Struwe \cite{ShatahStruwe1998}. In the $1+2$ dimensional case Zhou \cite{Zhou1999} has used an approximation by vanishing viscosity. In Struwe's lectures \cite{Struwe1995} it is remarked that the penalization construction can be used for ${\rm SO}(n)$. In Shatah's argument the equation of wave maps into a sphere is written as a conservation law. This is the Noether law associated with the rotational symmetry of the target, and in this form we can pass to the weak limit. Other coupled hyperbolic systems with a manifold-valued unknown have also been studied, for instance the hyperbolic Ericksen--Leslie models of liquid crystals \cite{JiangLuo2019,HuangJiangLuoZhao2021,HuangJiangZhao2025,Wang2026,ChengJiangLuo2021}. Even if the structure of these systems is different from that of the Cosserat equations, they show that the penalization of the manifold-valued variable is not sufficient, by itself, in order to solve a coupled problem. Let us also mention the magnetostriction, where a manifold-valued unknown is coupled with the elastodynamics. For the Landau--Lifschitz equation coupled with the balance of linear momentum, Carbou, Efendiev and Fabrie \cite{CarbouEfendievFabrie2011} have obtained global weak solutions, but in their model the equation for the magnetization is of first order in time and dissipative. 

Last but not least, let us observe that lately there has been an increasing interest for understanding the properties of shell models regarding the interaction of fluids and thin membranes. The existence of solutions for fluid-shell interactions are restricted to possible self-intersections of the membrane with itself, thus providing global existence until contact, see e.g \cite{mindrilua2026multilayered}. and the references therein. We believe that studying more advanced models, such as \cite{ghiba2026nonlinear} for example, could help overcome this issue.
To this end, the existence theory for shell models itself needs to be established first. The present work aligns with this program.

Let us explain now the main ideas of the proof. The stored energy is invariant under simultaneous superposed rigid rotations of $\varphi$ and $R$, and Noether's theorem gives a conservation law for the total angular momentum of the body, in which $\skw(PF^T)$ is exactly the quantity exchanged between the macroscopic motion and the rotation of the microstructure. If we test the balance of linear momentum with $B(\varphi-\mathrm{id})$, where $B$ is a skew-symmetric test field, we obtain the local (space--time) form of this conservation law. This is an explicit compensated identity for $\skw(PF^T)$, which allows us to pass to the weak limit in the torque without treating it term by term. The argument is related to the div--curl lemma of Murat and Tartar \cite{Murat1978,Tartar1979}, and for the elastic torque it plays the same role as the conservation law in Shatah's argument. In the rotational equation we use the spatial tangent fields $BQ$, where $Q$ is the approximate rotation. Since $\Curl$ acts on the rows of a matrix field, it commutes with the left multiplication by skew-symmetric matrices up to terms of order zero. Hence, after testing with $BQ$, the singular penalization force and the quadratic part of the curvature term disappear algebraically, which is not the case for the body tangent fields $QA$. The third ingredient is the inequality of Neff and M\"unch \cite{NeffMuench2008}. Together with the formula of Nye \cite{Nye1953}, it gives $|\D R|^2\le2|\Curl R|^2$ for rotation fields, but outside ${\rm SO}(3)$ the curvature energy $\frac\kappa2|\Curl R|^2$ does not control $\D R$. For this reason, in the intermediate approximate problem we use the vanishing regularization $\frac\eps2\int_\Omega(|\D Q|^2+|\D^2\varphi|^2)\,dx$, which is removed only after the rotation constraint has been recovered. We note also that Ginster and Acharya \cite{GinsterAcharya2022} have shown that the regularity of a measurable rotation field is determined by the regularity of its distributional curl.

The scheme of the proof is sketched in Figures~\ref{fig1} and \ref{fig2}. At the beginning we leave $\SO$: in the approximate problem the microrotation is replaced by a matrix field $Q$ with values in $\mathbb{R}^{3\times3}$, the constraint $R\in\SO$ is replaced by the penalty $\frac1\delta\int_\Omega\Psi(Q)\,dx$, where the polynomial $\Psi\ge0$ vanishes exactly on $\SO$, and the vanishing regularization with $\eps$ is added. For fixed $\eps$ and $\delta$ we obtain a solution $(\varphi_{\eps,\delta},Q_{\eps,\delta})$ by the Galerkin method, and the energy estimate gives $\int_\Omega\Psi(Q_{\eps,\delta})\,dx\le C\delta$. Hence the approximate rotations stay, in the mean, in a neighbourhood of $\SO$ which shrinks as $\delta\to0$. The two parameters are removed one after the other. In the first limit, $\delta\to0$ with $\eps$ fixed, we return to $\SO$, since $Q_{\eps,\delta}\to R_\eps$ and $R_\eps\in\SO$ almost everywhere. The penalization force $\frac1\delta D\Psi(Q)$ is not bounded uniformly in $\delta$, but it is orthogonal to the level sets of $\Psi$, while the spatial tangent fields $BQ$ are tangent to these level sets (Figure~\ref{fig2}). Therefore this force disappears from the rotational equation tested with $BQ$, for every $\delta>0$. In the second limit, $\eps\to0$, all the rotations take values in $\SO$, the gradient $\D R_\eps$ is controlled by the inequality of Neff and M\"unch, and the weak limit of the elastic torque is identified by the compensated identity.

\begin{figure}[t]
\centering
\begin{tikzpicture}[font=\small,
 box/.style={draw,rounded corners=3pt,align=left,text width=7.1cm,inner sep=4pt},
 arr/.style={-{Latex[length=2.4mm]},thick},
 lab/.style={align=left,text width=7.4cm,anchor=west,font=\footnotesize}]
\node[box] (A) {\textbf{Data:} $\varphi_0$, $v_0$, $R_0\in\SO$, $R_t(0)=Z_0R_0$ with $Z_0\in\so$.};
\node[box,below=1.0cm of A] (B) {\textbf{Approximate problem} ($\eps,\delta\in(0,1]$ fixed): the matrix field $Q(t,x)\in\mathbb{R}^{3\times3}$ replaces $R$; energy \eqref{ae}, with the penalty $\frac1\delta\int_\Omega\Psi(Q)\,dx$, the extension $\widetilde W(Q,F)$ and the regularization $\frac\eps2\big(\lVert\D Q\rVert_2^2+\lVert\D^2\varphi\rVert_2^2\big)$.};
\node[box,below=1.0cm of B] (C) {\textbf{Solution} $(\varphi_{\eps,\delta},Q_{\eps,\delta})$, Proposition~\ref{p10}: $\int_\Omega\Psi(Q_{\eps,\delta})\,dx\le C\delta$, $\sqrt\eps\,\lVert\D Q_{\eps,\delta}\rVert_2\le C$.};
\node[box,below=1.0cm of C] (D) {\textbf{Back in $\SO$}, Proposition~\ref{p4}: $(\varphi_\eps,R_\eps)$ with $R_\eps\in\SO$, which satisfies the regularized equations \eqref{me} and \eqref{te}.};
\node[box,below=1.0cm of D] (E) {\textbf{Weak solution} $(\varphi,R)$ with $R\in\SO$, Theorem~\ref{th2}.};
\draw[arr] (A) -- (B); \draw[arr] (B) -- (C); \draw[arr] (C) -- (D); \draw[arr] (D) -- (E);
\node[lab] at ($(A.south east)!0.5!(B.north east)+(0.3,0)$) {We leave $\SO$: $R$ is replaced by $Q\in\mathbb{R}^{3\times3}$, with $Q(0)=R_0$ and $Q_t(0)=Z_0R_0$ (Section~\ref{s4}).};
\node[lab] at ($(B.south east)!0.5!(C.north east)+(0.3,0)$) {Galerkin approximation and energy estimate, $n\to\infty$ (Section~\ref{s5}).};
\node[lab] at ($(C.south east)!0.5!(D.north east)+(0.3,0)$) {$\delta\to0$, $\eps$ fixed: the test fields $BQ$ eliminate $\frac1\delta D\Psi(Q)$ (Proposition~\ref{p7}), and $\Psi(Q_{\eps,\delta})\to0$ gives $R_\eps\in\SO$ (Section~\ref{s6}).};
\node[lab] at ($(D.south east)!0.5!(E.north east)+(0.3,0)$) {$\eps\to0$: $\lVert\D R_\eps\rVert_2^2\le2\lVert\Curl R_\eps\rVert_2^2$ by \eqref{nm}, and the torque is identified by the compensated identity of Lemma~\ref{l11} (Sections~\ref{s7} and \ref{s8}).};
\end{tikzpicture}
\caption{The order of the approximations and of the limits in the proof of Theorem~\ref{th2}. Only the first step leaves $\SO$. The limit $\delta\to0$ brings the approximate rotations back to $\SO$, and the limit $\eps\to0$ is performed for fields with values in $\SO$.}\label{fig1}
\end{figure}
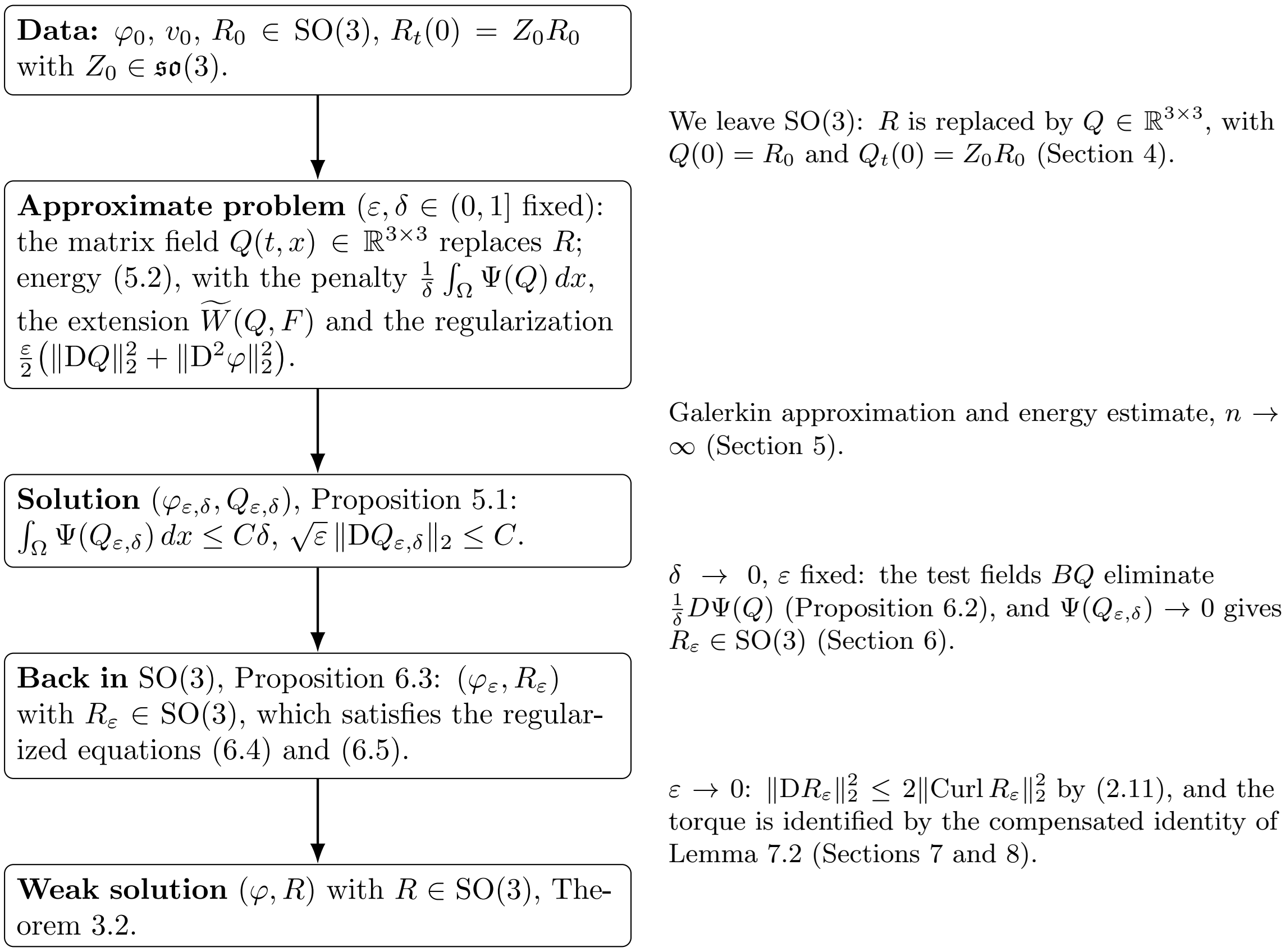

\begin{figure}[t]
\centering
\begin{tikzpicture}[font=\small,>={Latex[length=2.2mm]}]
\coordinate (O) at (0,-7);
\fill[gray!15] ($(O)+(54:6.1)$) arc[start angle=54,end angle=126,radius=6.1] -- ($(O)+(126:7.9)$) arc[start angle=126,end angle=54,radius=7.9] -- cycle;
\draw[dashed] ($(O)+(54:7.9)$) arc[start angle=54,end angle=126,radius=7.9];
\draw[dashed] ($(O)+(54:6.1)$) arc[start angle=54,end angle=126,radius=6.1];
\draw[very thick] ($(O)+(54:7)$) arc[start angle=54,end angle=126,radius=7];
\node[anchor=east] at ($(O)+(126:7)$) {$\SO$};
\node[anchor=east] at ($(O)+(126:7.9)$) {$\Psi=c$};
\node[anchor=east] at ($(O)+(126:6.1)$) {$\Psi=c$};
\node at ($(O)+(61:6.5)$) {$\{\Psi\le c\}$};
\node at ($(O)+(57:9.0)$) {$\mathbb{R}^{3\times3}$};
\coordinate (R0) at ($(O)+(113:7)$);
\coordinate (Q) at ($(O)+(84:7.55)$);
\coordinate (P1) at ($(O)+(100:6.5)$);
\draw[thick,gray!70!black] (R0) .. controls ($(R0)+(23:0.6)$) and ($(P1)+(190:0.6)$) .. (P1) .. controls ($(P1)+(10:0.7)$) and ($(Q)+(205:0.8)$) .. (Q);
\draw[thin] (P1) -- ($(O)+(100:5.55)$) node[anchor=north] {$t\mapsto Q_{\eps,\delta}(t,x)$};
\draw[->,thick] (R0) -- ($(R0)+(23:1.0)$) node[anchor=south] {$Z_0R_0$};
\fill (R0) circle (1.6pt);
\node[anchor=south east] at ($(R0)+(-0.05,0.05)$) {$R_0(x)$};
\draw[dotted,thick] ($(O)+(71:7.55)$) arc[start angle=71,end angle=97,radius=7.55];
\draw[->,thick] (Q) -- ($(Q)+(84:1.15)$) node[anchor=south] {$D\Psi(Q)$};
\draw[->,thick] (Q) -- ($(Q)+(-6:1.5)$) node[anchor=west] {$BQ$};
\fill (Q) circle (1.6pt);
\node[anchor=south east] at ($(Q)+(-0.08,0.12)$) {$Q$};
\draw[->,thick,gray] ($(O)+(66:7.75)$) -- ($(O)+(66:7.08)$);
\node[anchor=west] at ($(O)+(65:7.4)$) {\footnotesize $\delta\to0$};
\end{tikzpicture}
\caption{A schematic picture in $\mathbb{R}^{3\times3}$. The thick curve represents $\SO$, the dashed curves are level sets of the penalty $\Psi$, and the shaded region represents the neighbourhood of $\SO$ in which the approximate rotations stay, in the mean, since $\int_\Omega\Psi(Q_{\eps,\delta})\,dx\le C\delta$. The trajectory $t\mapsto Q_{\eps,\delta}(t,x)$ starts at $R_0(x)\in\SO$ with the tangent velocity $Z_0(x)R_0(x)$. At a point $Q$ the penalization force is parallel to $D\Psi(Q)$, which is orthogonal to the level set of $\Psi$ through $Q$ (dotted), while $BQ$ is tangent to this level set, because $\Psi(e^{sB}Q)=\Psi(Q)$. As $\delta\to0$ the approximate rotations return to $\SO$.}\label{fig2}
\end{figure}
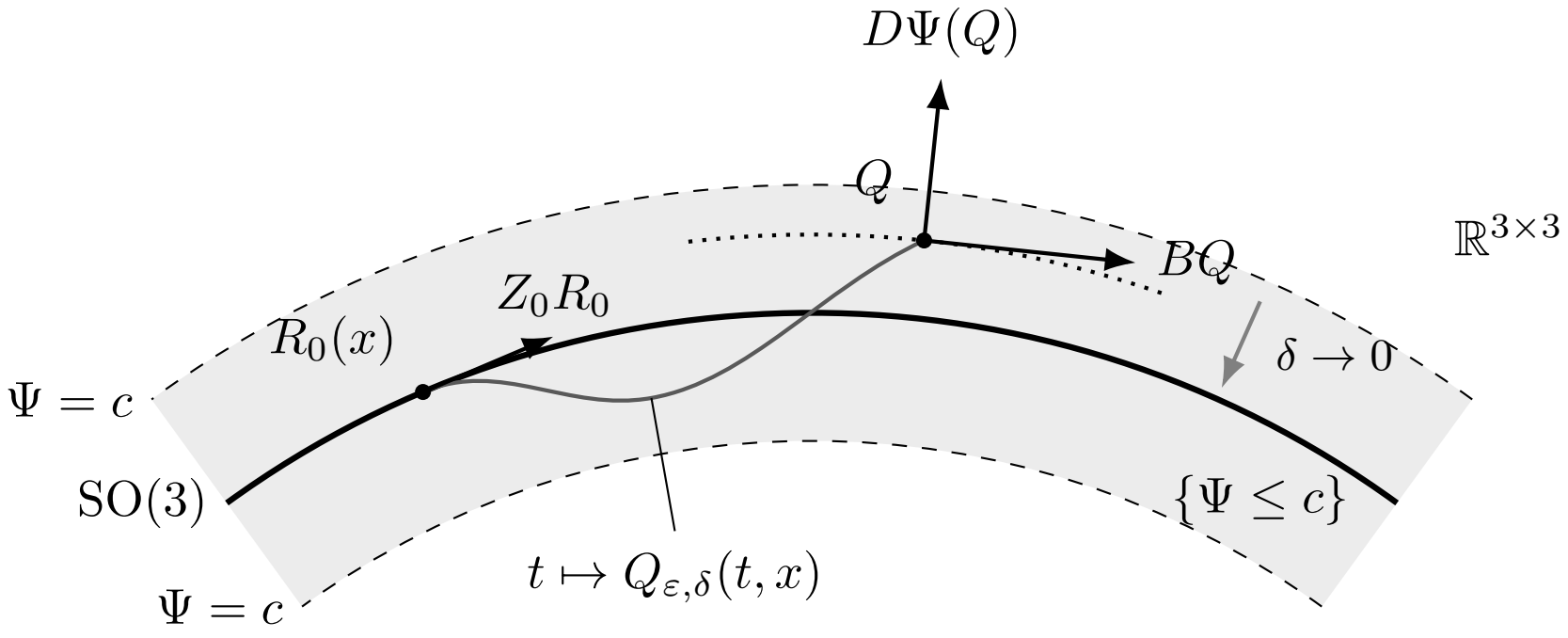

As regards the initial data, we assume that $R(0)\in{\rm SO}(3)$ and $R_t(0)=Z_0R(0)$, with $Z_0$ skew-symmetric, i.e., the data are well prepared with respect to the rotation constraint. The reason for this assumption is given by the results of Shatah and Zeng \cite{ShatahZeng2003}, who have shown that normal oscillations generated by non-tangential initial data may survive a strong penalization and may modify the limit system. Finally, let us mention that Acharya and his coworkers have proposed dual variational principles for nonlinear elastostatics and elastodynamics \cite{SinghGinsterAcharya2024}, in which a different notion of solution is used, while the solutions constructed here are finite-energy weak solutions in the usual sense.

The paper is organized as follows. In Section~\ref{s2} we fix the basic notation and we derive \eqref{sys} from the balance laws and from Hamilton's principle, in the form which is needed later. Section~\ref{s3} contains the weak formulation and the precise statement of the main theorem. In Sections~\ref{s4}--\ref{s6} we construct the two-parameter approximation and we let $\delta\to0$, and in this limit the rotation constraint is recovered. The compensated torque identity is proved in Section~\ref{s7}, and in Section~\ref{s8} we let $\eps\to0$, we identify the initial values of the velocities and we prove the energy inequality. In Section~\ref{s9} we discuss the particular case $\mu_c=\mu$, $\lambda=0$, the relation with the theory of wave maps and a class of other curvature energies, and in Section~\ref{s10} we give some final comments. The appendix contains the compactness results and the algebraic identities used in the paper.

\section{Notation and the description of the studied model}\label{s2}\setcounter{equation}{0}

In this section we fix the basic notation and we derive the system \eqref{sys}. The balance laws of linear and angular momentum of micropolar continua and their derivation from energy and invariance principles are classical, see Eringen \cite{Eringen1999} and Eremeyev, Lebedev and Altenbach \cite{EremeyevLebedevAltenbach2013}. A geometric treatment, together with the connection with Noether's theorem, is given by Yavari and Marsden \cite{YavariMarsden2009}. For the geometrically nonlinear Cosserat model with a curvature energy expressed through $R^T\Curl R$, B\"ohmer, Neff and Seymeno\u{g}lu \cite{BoehmerNeffSeymenoglu2016} and B\"ohmer, Lee and Neff \cite{BoehmerLeeNeff2019} have obtained equations of motion by varying the energy. Since their aim was the construction of soliton-like solutions, the rotations are parametrized there by a rotation vector or by one angle, and the rotational equations are written explicitly only under particular ansatzes. Couple stresses, body couples and conservation laws are not considered.

We need the equations in a form which is not given in these works, and for this reason we derive them again. To be more precise, we need four things.

(i) The closed matrix form of the system for the general isotropic quadratic strain energy and the curvature energy $\frac\kappa2|\Curl R|^2$: the couple stresses \eqref{mj}, their divergence \eqref{divm} and the natural boundary condition in \eqref{pb}. The weak formulation of Section~\ref{s3} is written in this form. 

(ii) Variations of the microrotation from the left, $R_s=e^{sB}R$. For the curvature energy $\frac\kappa2|\Curl R|^2$ only these variations lead to the cancellation explained after \eqref{divm}, and we use it again in Section~\ref{s6}. 

(iii) The body couple. It is not conservative (Remark~\ref{rM}), and therefore it enters Hamilton's principle only through its virtual work. 

(iv) The local form \eqref{lam} of the conservation law of the total angular momentum. The conservation law itself is known. Its local form, obtained by testing the balance of linear momentum with $B(\varphi-\mathrm{id})$, is the compensated identity on which the proof of Theorem~\ref{th2} is based (see Section~\ref{s7}).

\subsection{Basic notation}\label{s2.1}

For $X,Y\in\mathbb{R}^{3\times3}$ we denote by $\langle X,Y\rangle=\tr(X^TY)$ the Euclidean (Frobenius) scalar product, by $|X|=\langle X,X\rangle^{1/2}$ the corresponding norm, and we use the same symbols for vectors. The identity matrix is $\id$ and the identity mapping $x\mapsto x$ is $\mathrm{id}$. We denote by $\sym X=\frac12(X+X^T)$ and $\skw X=\frac12(X-X^T)$ the symmetric and the skew-symmetric parts of $X$ and by $\tr X$ its trace. The sets of symmetric matrices, skew-symmetric matrices and rotations are ${\rm Sym}(3)$, $\mathfrak{so}(3)$ and ${\rm SO}(3)$. We denote by $e_1,e_2,e_3$ the canonical basis of $\mathbb{R}^3$ and by $\epsilon_{ijk}$ the Levi-Civita symbol, and we use the summation convention over repeated indices. For $a\in\mathbb{R}^3$, $\anti(a)\in\mathfrak{so}(3)$ is the matrix with $\anti(a)b=a\times b$ for all $b\in\mathbb{R}^3$. In components we have $\anti(a)_{ij}=-\epsilon_{ijk}a_k$, and $\axl:\mathfrak{so}(3)\to\mathbb{R}^3$ is the inverse of $\anti$. For $S\in{\rm Sym}(3)$ and $A\in\so$ we have $\tr(SA)=\tr((SA)^T)=-\tr(AS)=-\tr(SA)$, and therefore
\begin{align}
\langle S,A\rangle=0\qquad\text{for all }S\in{\rm Sym}(3),\ A\in\so.\label{sa0}
\end{align}
In particular, $\langle X,BX\rangle=\tr(BXX^T)=0$ and $\langle X,XA\rangle=\tr(X^TXA)=0$ for all $X\in\mathbb{R}^{3\times3}$ and $A,B\in\so$, because $XX^T$ and $X^TX$ are symmetric. Many of the cancellations used in this paper are consequences of this simple fact.

We write $\partial_j=\partial/\partial x_j$ and $\partial_t$ for the partial derivatives, and also the subscript $t$ for time derivatives. For a vector field $u$, $\D u$ is the matrix with entries $(\D u)_{ij}=\partial_ju_i$, and $\D^2u$ is the third order tensor of the second derivatives of $u$. For a matrix field $Y$ we write $\D Y=(\partial_1Y,\partial_2Y,\partial_3Y)$ and $|\D Y|^2=\sum_j|\partial_jY|^2$. The operators $\Div$ and $\Curl$ act on the rows of a matrix field: if $y_i$ is the $i$-th row of $Y$, then the $i$-th component of $\Div Y$ is ${\rm div}\, y_i$ and the $i$-th row of $\Curl Y$ is $({\rm curl}\, y_i)^T$, i.e.,
\begin{align}
(\Div Y)_i=\partial_jY_{ij},\qquad (\Curl Y)_{ik}=\epsilon_{kjl}\,\partial_jY_{il}.\label{dc}
\end{align}
Since $\anti(e_j)_{lk}=-\epsilon_{lkj}=-\epsilon_{kjl}$, the second relation in \eqref{dc} can be written in the matrix form
\begin{align}
\Curl Y=-\sum_{j=1}^3(\partial_jY)\,\anti(e_j).\label{cm}
\end{align}

\subsection{Kinematics and balance laws}\label{s2.2}

The reference configuration of the body is a bounded Lipschitz domain $\Omega\subset\mathbb{R}^3$, and $T>0$ is fixed. The motion is described by the deformation $\varphi:\Omega\times[0,T]\to\mathbb{R}^3$ and by the microrotation $R:\Omega\times[0,T]\to\SO$, and we use the following notation 
\begin{align*}
F=\D\varphi,\qquad u=\varphi-\mathrm{id},\qquad v=\varphi_t,\qquad Z=R_tR^T
\end{align*}
for the deformation gradient, the displacement, the velocity and the spatial angular velocity of the microrotation, respectively. Differentiating $RR^T=\id$ with respect to $t$ we obtain $R_tR^T+RR_t^T=0$. Hence $Z\in\so$, and we have $R_t=ZR$ and $|R_t|=|Z|$. The vector $\axl Z$ is the angular velocity of the triad of directors.

Let $\rho>0$ be the mass density, $\mu_r>0$ the micro-inertia, $f$ the body force and $M$ the body couple. As all the moments in this paper, $M$ is written as a skew-symmetric matrix, and the corresponding moment vector is $\axl M$. We consider a scalar micro-inertia: the kinetic energy density is $\frac\rho2|\varphi_t|^2+\frac{\mu_r}{2}|R_t|^2=\frac\rho2|v|^2+\frac{\mu_r}{2}|Z|^2$, and the spin density is $\mu_rZ$. In the referential description, the balance of linear momentum and the balance of angular momentum of a Cosserat continuum \cite{Eringen1999} read
\begin{align}
\rho\varphi_{tt}&=\Div P+f,\label{blm}\\
\mu_rZ_t&=\sum_{j=1}^3\partial_j\mathfrak m_j+\skw(PF^T)+M\qquad\text{in }\Omega\times(0,T),\label{bam}
\end{align}
where $P$ is the first Piola--Kirchhoff stress tensor and $\mathfrak m_j\in\so$, $j=1,2,3$, are the components of the couple stress tensor, and $\mathfrak m_j$ is the moment per unit reference area acting on a surface element with normal $e_j$. The term $\skw(PF^T)$ is the torque exerted on the microstructure by the stresses of the macroscopic continuum.  Let us remark that, for a scalar micro-inertia, the time derivative of the spin density is $\mu_rZ_t$. Since $R_tR_t^T$ is symmetric, we also have $Z_t=\skw(R_{tt}R^T)$.

\subsection{Constitutive equations}\label{s2.3}

We consider a hyperelastic material with the stored energy density
\begin{align}
W(F,R,\D R)=\Wstr(R^TF)+\frac\kappa2|\Curl R|^2,\qquad \kappa>0.\label{w}
\end{align}
The strain energy $\Wstr$ is the general isotropic quadratic Cosserat energy \eqref{gcei0}, see \cite{NeffBirsanOsterbrink2015,BoehmerNeffSeymenoglu2016}. Here $U=R^TF$ is the first Cosserat deformation tensor, $\mu$ and $\lambda$ are the Lam\'e coefficients and $\mu_c$ is the Cosserat couple modulus. We assume
\begin{align}
\mu>0,\qquad \mu_c>0,\qquad 2\mu+3\lambda>0.\label{cp}
\end{align}
Let ${\rm dev}\,X=X-\frac13(\tr X)\id$. Since $|\sym X|^2=|{\rm dev}\,\sym X|^2+\frac13\tr^2X$ and $\skw U=\skw(U-\id)$, we have
\begin{align*}
\Wstr(U)=\mu\,|{\rm dev}\,\sym X|^2+\mu_c\,|\skw X|^2+\frac{2\mu+3\lambda}{6}\,\tr^2X,\qquad X=U-\id,
\end{align*}
and, since $|X|^2=|{\rm dev}\,\sym X|^2+|\skw X|^2+\frac13\tr^2X$, under the conditions \eqref{cp} we obtain $\Wstr(U)\ge c_*|U-\id|^2$ with $c_*=\min\{\mu,\mu_c,\frac{2\mu+3\lambda}{2}\}>0$. Using $|U-\id|^2\ge\frac12|U|^2-3$ and the fact that $\Wstr$ is a quadratic polynomial, we find constants $c,C>0$ such that
\begin{align}
c|U|^2-C\le \Wstr(U)\le C(1+|U|^2),\qquad |\Wstr'(U)|\le C(1+|U|).\label{wc}
\end{align}
Here $\Wstr'(U)$ is the matrix which represents the derivative of $\Wstr$. Let us explain this notation. The upright letter $\D$ is reserved for the derivatives with respect to the space variable $x$, while the italic letter $D$ is used for the derivatives with respect to matrix arguments. Let $g:\mathbb{R}^{3\times3}\to\mathbb{R}$ be differentiable (in the sense of Fr\'echet) at $X$. Its derivative is a linear map $\mathbb{R}^{3\times3}\to\mathbb{R}$, and we identify it with the matrix $Dg(X)\in\mathbb{R}^{3\times3}$ which represents it with respect to the scalar product $\langle\cdot,\cdot\rangle$:
\begin{align}
g(X+H)=g(X)+\langle Dg(X),H\rangle+o(|H|)\quad\text{as }H\to0,\qquad\text{i.e.,}\quad (Dg(X))_{ij}=\frac{\partial g}{\partial X_{ij}}(X).\label{fd}
\end{align}
We also write $Dg(X)[H]=\langle Dg(X),H\rangle$ and, for a function of one matrix variable, $g'(X)=Dg(X)$; for instance, $D\big(\frac12|X|^2\big)=X$. For a function of two matrix variables, like $g=g(Q,F)$, the partial derivatives $D_Qg$ and $D_Fg$ are represented in the same way. If $s\mapsto X(s)$ is a differentiable curve in $\mathbb{R}^{3\times3}$, the chain rule reads $\frac{d}{ds}g(X(s))=\langle Dg(X(s)),X'(s)\rangle$. In our case, $\frac{d}{ds}\Wstr(U+sH)|_{s=0}=2\mu\langle\sym(U-\id),H\rangle+2\mu_c\langle\skw U,H\rangle+\lambda\,\tr(U-\id)\,\tr H$, and with $\langle\sym X,H\rangle=\langle\sym X,\sym H\rangle$, $\langle\skw X,H\rangle=\langle\skw X,\skw H\rangle$, $\tr H=\langle\id,H\rangle$ we obtain
\begin{align}
\Wstr'(U)=2\mu\big(\sym U-\id\big)+2\mu_c\skw U+\lambda(\tr U-3)\id.\label{wg}
\end{align}

Since $|R^T\Curl R|=|\Curl R|$ for $R\in\SO$, the curvature energy in \eqref{w} is the quadratic energy of the dislocation density tensor $R^T\Curl R$. Let us recall its relation with the second Cosserat deformation tensor. For $R\in\Hs1(\Omega;\SO)$ the matrices $K_j=R^T\partial_jR$ are skew-symmetric (see Lemma~\ref{l18}), and the tensor $\Gamma$ whose $j$-th column is $\axl K_j$ is the so-called wryness tensor. The formula of Nye \cite{Nye1953} (see also \cite{NeffMuench2008}) reads $R^T\Curl R=-\Gamma^T+(\tr\Gamma)\id$, and we have $|\D R|^2=2|\Gamma|^2$ and $|\Curl R|^2=|\Gamma|^2+\tr^2\Gamma$. Hence
\begin{align}
|\D R|^2\le 2\,|\Curl R|^2\qquad\text{a.e. in }\Omega,\ \text{for every }R\in\Hs1(\Omega;\SO).\label{nm}
\end{align}
This inequality has been obtained by Neff and M\"unch \cite{NeffMuench2008} for rotation fields of class $C^1$. Its proof is algebraic and the inequality is pointwise. Hence it remains true for $\Hs1$-rotation fields, and we give some details in Lemma~\ref{l18} of the appendix. In the proof of the main result, \eqref{nm} gives the uniform estimates of $\D R$ from the curvature energy.

The constitutive equations are obtained by differentiating the stored energy. The first Piola--Kirchhoff stress tensor is the derivative of $F\mapsto\Wstr(R^TF)$, for fixed $R$; since $\frac{d}{ds}\Wstr(R^T(F+sH))|_{s=0}=\langle\Wstr'(R^TF),R^TH\rangle=\langle R\,\Wstr'(R^TF),H\rangle$, we have
\begin{align}
P=D_F\big[\Wstr(R^TF)\big]=R\,\Wstr'(R^TF),\label{pp2}
\end{align}
and $P$ is affine in $F$ for fixed $R\in\SO$. In order to identify the couple stresses we consider a spatial variation of the rotation, $R_s=e^{sB}R$, with $B=B(x)\in\so$ smooth. Here $e^{sB}=\sum_{k\ge0}\frac{s^k}{k!}B^k$ is the matrix exponential. Since $(e^{sB})^T=e^{-sB}$ and $\det e^{sB}=e^{s\tr B}=1$, we have $e^{sB}\in\SO$ and $R_s\in\SO$. Then $\frac{d}{ds}R_s|_{s=0}=BR$ and, from \eqref{cm},
\begin{align}
\Curl(BR)=B\,\Curl R-\sum_{j=1}^3(\partial_jB)\,R\,\anti(e_j).\label{cbr}
\end{align}
Since $\langle\Curl R,B\Curl R\rangle=0$, see \eqref{sa0}, we obtain
\begin{align}
\frac{d}{ds}\frac\kappa2|\Curl R_s|^2\Big|_{s=0}=\kappa\langle\Curl R,\Curl(BR)\rangle=\sum_{j=1}^3\langle\mathfrak m_j,\partial_jB\rangle,\qquad
\mathfrak m_j=\kappa\,\skw\big((\Curl R)\,\anti(e_j)\,R^T\big),\label{mj}
\end{align}
where we have used $\anti(e_j)^T=-\anti(e_j)$ and the fact that $\partial_jB$ is skew-symmetric. The matrices $\mathfrak m_j$ in \eqref{mj} are the couple stresses in \eqref{bam}. Their divergence is
\begin{align}
\sum_{j=1}^3\partial_j\mathfrak m_j=-\kappa\,\skw\big((\Curl\Curl R)\,R^T\big).\label{divm}
\end{align}
Indeed, by \eqref{cm} we have
\begin{align*}
\sum_{j=1}^3\partial_j(\Curl R)\,\anti(e_j)=-\Curl\Curl R,\qquad \sum_{j=1}^3\anti(e_j)\,\partial_jR^T=-\sum_{j=1}^3\big((\partial_jR)\anti(e_j)\big)^T=(\Curl R)^T,
\end{align*}
so that
\begin{align*}
\sum_{j=1}^3\partial_j\big((\Curl R)\anti(e_j)R^T\big)=-(\Curl\Curl R)R^T+(\Curl R)(\Curl R)^T,
\end{align*}
and the last matrix is symmetric. In view of \eqref{divm}, the balance of angular momentum \eqref{bam} becomes the second equation of \eqref{sys}.

Let us remark that only the derivatives of $B$ appear in \eqref{mj}. The term $B\Curl R$ in \eqref{cbr} would give a contribution quadratic in $\D R$, but it disappears. This is due to the fact that $\Curl$ acts on the rows of $R$, while $B$ acts by multiplication from the left and only mixes the rows. For variations from the right, $Re^{sA}$, a term quadratic in $\D R$ remains (see the remark after Proposition~\ref{p7}). For this reason we use only spatial variations $BR$ in the rotational equation.

For the strain energy, the same variation gives $\frac{d}{ds}(R_s^TF)|_{s=0}=-R^TBF$ and
\begin{align}
\frac{d}{ds}\Wstr(R_s^TF)\Big|_{s=0}=-\langle R\,\Wstr'(R^TF),BF\rangle=-\langle PF^T,B\rangle=-\langle\skw(PF^T),B\rangle.\label{vws}
\end{align}
Hence $\skw(PF^T)$ is the torque associated with the coupling between the macroscopic deformation and the microrotation, and with $F=RU$ we have
\begin{align}
\skw(PF^T)=R\,\skw\big(\Wstr'(U)U^T\big)R^T.\label{tbs}
\end{align}
The next proposition shows which part of the torque is quadratic in $F$.

\begin{proposition}\label{p1}
Let $S=\sym U$, $K=\skw U$ and $k=\axl K$. For the energy \eqref{gcei0} we have
\begin{align}
\skw(\Wstr'(U)U^T)&=(\mu_c-\mu)(SK+KS)+\bigl(2\mu-\lambda(\tr S-3)\bigr)K,\label{sgq}\\
\axl\big(\skw(\Wstr'(U)U^T)\big)&=(2\mu+3\lambda)k+\Big[(\mu_c-\mu-\lambda)(\tr S)\id-(\mu_c-\mu)S\Big]k.\label{agq}
\end{align}
Therefore, for fixed $R\in\SO$, the torque $\skw(PF^T)$ is an affine function of $F$ if and only if $\mu_c=\mu$ and $\lambda=0$. In this case $\Wstr(U)=\mu|U-\id|^2$ and $\skw(PF^T)=2\mu\,R\,\skw(R^TF)R^T=\mu(FR^T-RF^T)$.
\end{proposition}

\begin{proof}
Let $B_0=2\mu(S-\id)+\lambda(\tr S-3)\id$. This matrix is symmetric and $B_0S=SB_0$. Since $U^T=S-K$, from \eqref{wg} we get $\Wstr'(U)U^T=B_0S-B_0K+2\mu_cKS-2\mu_cK^2$. The matrices $B_0S$ and $K^2$ are symmetric, and if $C_0$ is symmetric and $K$ is skew-symmetric, then $\skw(C_0K)=\skw(KC_0)=\frac12(C_0K+KC_0)$. Hence $\skw(\Wstr'(U)U^T)=-\frac12(B_0K+KB_0)+\mu_c(KS+SK)$, and using $B_0=2\mu S+[-2\mu+\lambda(\tr S-3)]\id$ we find \eqref{sgq}. For the proof of \eqref{agq} we need the identity
\begin{align}
\axl(SK+KS)=\big((\tr S)\id-S\big)k\qquad\text{for all }S\in{\rm Sym}(3),\ K=\anti(k).\label{as}
\end{align}
If we change the orthonormal basis by a rotation, both sides of \eqref{as} change in the same way. Hence, we may verify \eqref{as} in a basis in which $S={\rm diag}(s_1,s_2,s_3)$, and in this basis a direct computation gives $\axl(SK+KS)=\big((s_2+s_3)k_1,(s_1+s_3)k_2,(s_1+s_2)k_3\big)^T=((\tr S)\id-S)k$.

It remains to show that the second term in \eqref{agq} vanishes for all $S\in{\rm Sym}(3)$ and all $k\in\mathbb{R}^3$ only if $\mu_c=\mu$ and $\lambda=0$, the converse being obvious. Let $a=\mu_c-\mu$ and $b=\mu_c-\mu-\lambda$. For $S={\rm diag}(1,-1,0)$ we have $\tr S=0$, the second term reduces to $-aSk$, and its vanishing for every $k$ gives $a=0$. Then the choice $S=\id$ leads to $3bk=0$, and hence $b=0$. For $\mu_c=\mu$ and $\lambda=0$ we have $\Wstr(U)=\mu(|\sym(U-\id)|^2+|\skw U|^2)=\mu|U-\id|^2$, and \eqref{sgq} and \eqref{tbs} give $\skw(PF^T)=2\mu R(\skw U)R^T=\mu R(R^TF-F^TR)R^T=\mu(FR^T-RF^T)$.
\end{proof}

For general coefficients, the terms $(\tr S)k$ and $Sk$ in \eqref{agq} are products of two quantities which depend linearly on $F$. Since at the energy level only the weak ${\rm L}^2$-convergence of $F$ is available, the limit of these products cannot be identified by a strong--weak argument. Nevertheless, due to the conservation of the total angular momentum, $\skw(PF^T)$ is weakly continuous along sequences of solutions of \eqref{blm}, as we explain in Section~\ref{s2.6}.

\subsection{Boundary and initial conditions, energy}\label{s2.4}

We assume that the boundary is kept in the reference configuration and that the couple traction vanishes. The second condition is the natural boundary condition for the microrotation:
\begin{align}
\varphi(x,t)=x,\qquad \sum_{j=1}^3\mathfrak m_j\,n_j=0\qquad\text{on }\partial\Omega\times(0,T),\label{pb}
\end{align}
where $n$ is the unit outward normal. Using \eqref{mj}, the second condition can be written as
\begin{align*}
\skw\big((\Curl R)\,\anti(n)\,R^T\big)=0\qquad\text{on }\partial\Omega\times(0,T),
\end{align*}
where the $i$-th row of $(\Curl R)\anti(n)$ is $(({\rm curl}\, r_i)\times n)^T$, $r_i$ being the $i$-th row of $R$, and only the tangential traces of the rows of $\Curl R$ appear. In the weak formulation this condition is obtained by test fields which do not vanish on $\partial\Omega$. As initial conditions we prescribe
\begin{align}
\varphi(0)=\varphi_0,\qquad \varphi_t(0)=v_0,\qquad R(0)=R_0,\qquad R_t(0)=Z_0R_0,\label{id2}
\end{align}
where $R_0(x)\in\SO$ and $Z_0(x)\in\so$. Thus the initial angular velocity is tangent to $\SO$.

For the stored energy and the kinetic energy,
\begin{align}
\mathcal E(\varphi,R)=\int_\Omega\Wstr(R^T\D\varphi)\,dx+\frac\kappa2\int_\Omega|\Curl R|^2\,dx,\qquad
\mathcal K(\varphi_t,R_t)=\frac\rho2\int_\Omega|\varphi_t|^2\,dx+\frac{\mu_r}{2}\int_\Omega|R_t|^2\,dx,\label{se}
\end{align}
we have, for sufficiently smooth solutions of \eqref{blm}--\eqref{bam} with \eqref{pb}, the energy identity
\begin{align}
\frac{d}{dt}\big[\mathcal K(\varphi_t,R_t)+\mathcal E(\varphi,R)\big]=\int_\Omega\langle f,\varphi_t\rangle\,dx+\int_\Omega\langle M,Z\rangle\,dx.\label{feb}
\end{align}
In order to see this, we multiply \eqref{blm} by $\varphi_t$ and \eqref{bam} by $Z$, we integrate over $\Omega$ and we integrate by parts. The boundary terms vanish, because $\varphi_t=0$ and $\sum_j\mathfrak m_jn_j=0$ on $\partial\Omega$. Using $\mu_r\langle Z_t,Z\rangle=\frac{d}{dt}\frac{\mu_r}2|Z|^2=\frac{d}{dt}\frac{\mu_r}2|R_t|^2$ and, by \eqref{sa0}, $\langle\skw(PF^T),Z\rangle=\langle PF^T,Z\rangle$, we obtain
\begin{align*}
\frac{d}{dt}\mathcal K(\varphi_t,R_t)=\int_\Omega\Big[\langle f,\varphi_t\rangle+\langle M,Z\rangle-\langle P,\D\varphi_t\rangle+\langle PF^T,Z\rangle-\sum_{j=1}^3\langle\mathfrak m_j,\partial_jZ\rangle\Big]dx.
\end{align*}
For the stored energy, using $F_t=\D\varphi_t$, $R_t=ZR$ and $R_t^TR=-R^TZR$, we have
\begin{align*}
\frac{d}{dt}\Wstr(R^TF)=\langle\Wstr'(U),R_t^TF+R^TF_t\rangle=\langle P,F_t\rangle+\langle\Wstr'(U)U^T,R_t^TR\rangle=\langle P,F_t\rangle-\langle PF^T,Z\rangle.
\end{align*}
On the other hand, from \eqref{cbr} with $B=Z$ and from \eqref{mj} we deduce
\begin{align*}
\frac{d}{dt}\frac\kappa2|\Curl R|^2=\kappa\langle\Curl R,\Curl(ZR)\rangle=\sum_{j=1}^3\langle\mathfrak m_j,\partial_jZ\rangle.
\end{align*}
Therefore,
\begin{align*}
\frac{d}{dt}\mathcal E(\varphi,R)=\int_\Omega\big[\langle P,\D\varphi_t\rangle-\langle PF^T,Z\rangle+\sum_j\langle\mathfrak m_j,\partial_jZ\rangle\big]dx,
\end{align*}
and, adding this relation to the expression of $\frac{d}{dt}\mathcal K(\varphi_t,R_t)$, we obtain \eqref{feb}, since the stress terms, the torque terms and the couple stress terms cancel.

\subsection{Hamilton's principle}\label{s2.5}

The balance laws \eqref{blm}--\eqref{bam}, together with the constitutive equations \eqref{pp2}, \eqref{mj} and the natural boundary condition in \eqref{pb}, follow from Hamilton's principle in the form of Lagrange and d'Alembert. In this form the external loads enter through their virtual work. Let $\psi\in C_c^\infty((0,T)\times\Omega;\mathbb{R}^3)$ and $B\in C_c^\infty((0,T)\times\overline\Omega;\so)$\footnote{For a set $A\subset\mathbb{R}\times\mathbb{R}^3$ (or $A\subset\mathbb{R}^3$) and a finite-dimensional space $V$, $C_c^\infty(A;V)$ is the set of the restrictions to $A$ of smooth functions with values in $V$ whose support intersected with $A$ is a compact subset of $A$. For instance, $B\in C_c^\infty((0,T)\times\overline\Omega;\so)$ vanishes near $t=0$ and near $t=T$, but not necessarily on $\partial\Omega$, while the functions in $C_c^\infty([0,T)\times\overline\Omega;\so)$ vanish only near $t=T$.}. We consider the one-parameter family of admissible fields
\begin{align*}
\varphi_s=\varphi+s\psi,\qquad R_s=e^{sB}R,\qquad s\in\mathbb{R}.
\end{align*}
Such variations, given by the action of the rotation group from the left, are usual in geometric mechanics, in particular in the Euler--Poincar\'e approach. Gay-Balmaz, Ratiu and Tronci \cite{GayBalmazRatiuTronci2012} have applied this approach also to Eringen's micropolar theory of liquid crystals.
We have $\varphi_s=\mathrm{id}$ on $\partial\Omega$, $R_s\in\SO$, $(\varphi_s,R_s)=(\varphi,R)$ near $t=0$ and $t=T$, and $\partial_s\varphi_s|_{s=0}=\psi$, $\partial_sR_s|_{s=0}=BR$. Since the tangent space of $\SO$ at $R$ is $\so\,R$, the variation of the rotation has the form $BR$, $B\in\so$. For a functional $\mathcal G$ of the fields, the first variation along this family is $\frac{d}{ds}\mathcal G(\varphi_s,R_s)|_{s=0}$. This is the G\^ateaux derivative of $\mathcal G$ at $(\varphi,R)$ in the direction $(\psi,BR)$. Hamilton's principle requires that, for all such $\psi$ and $B$,
\begin{align}
\frac{d}{ds}\int_0^T\big[\mathcal K(\partial_t\varphi_s,\partial_tR_s)-\mathcal E(\varphi_s,R_s)\big]\,dt\,\Big|_{s=0}+\int_0^T\!\!\int_\Omega\big(\langle f,\psi\rangle+\langle M,B\rangle\big)\,dxdt=0.\label{ham}
\end{align}
The last term is the virtual work of the external loads. Here $\langle f,\psi\rangle$ is the work of the body force on the virtual displacement $\psi$. Moreover, $\langle M,B\rangle=\langle M,(\partial_sR_s|_{s=0})R^T\rangle=2\,\langle \axl M,\axl B\rangle$ is, up to the factor $2$, the work of the moment $\axl M$ on the virtual rotation $\axl B$.

The body force could also be introduced by adding the potential $\int_\Omega\langle f,\varphi\rangle\,dx$ to the action, but for the body couple this is not possible (see Remark~\ref{rM}), and therefore both loads enter \eqref{ham} through their virtual work.

For the kinetic energy we have $\langle R_t,\partial_t(BR)\rangle=\langle R_t,B_tR\rangle+\langle R_t,BR_t\rangle=\langle Z,B_t\rangle$, see \eqref{sa0}. Using \eqref{mj} and \eqref{vws} for the first variation of the stored energy, from \eqref{ham} we deduce
\begin{align*}
&\int_0^T\!\!\int_\Omega\Big[-\rho\langle\varphi_t,\psi_t\rangle+\langle P,\D\psi\rangle-\langle f,\psi\rangle\Big]\,dxdt=0,\\
&\int_0^T\!\!\int_\Omega\Big[-\mu_r\langle Z,B_t\rangle+\sum_{j=1}^3\langle\mathfrak m_j,\partial_jB\rangle-\langle\skw(PF^T)+M,B\rangle\Big]\,dxdt=0.
\end{align*}
These are the weak forms of \eqref{blm} and \eqref{bam}. Since $B$ is not restricted on $\partial\Omega$, the second one contains also the natural boundary condition in \eqref{pb}. Completed with the initial data, these two identities give exactly the weak formulation used in Section~\ref{s3}.

\begin{remark}\label{rM}
A body couple is not conservative, in the same way as a follower load. For moments acting about axes fixed in space this fact is well known in the theory of large rotations, see Argyris \cite{Argyris1982} and Ritto-Corr\^ea and Camotim \cite{RittoCorreaCamotim2003}. Since this is the reason why the body couple enters \eqref{ham} only through its virtual work, we give the details in our notation.

Let $M\in\so$ be constant, $M\ne0$, and let $m=\axl M$. A potential of the body couple would be a differentiable function $V$, defined on $\SO$ or on an open subset $\mathcal U\subset\SO$, such that
\begin{align}
\frac{d}{ds}V(e^{sB}R)\Big|_{s=0}=\langle M,B\rangle\qquad\text{for all }R\in\mathcal U\text{ and }B\in\so,\label{pot}
\end{align}
i.e., such that the derivative of $V$ in the direction of a virtual rotation $BR$ is the virtual work of $M$. We show that such a function does not exist, first for $\mathcal U=\SO$ and then for an arbitrary open set $\mathcal U$.

\textit{A complete turn about the axis of the moment.} Let $a=m/|m|$, $A=\anti(a)$ and $R(t)=e^{tA}$, $t\in[0,2\pi]$, i.e., $R(t)$ is the rotation about the axis $a$ with the angle $t$. Since $|a|=1$, we have $A^3=-A$ and Rodrigues' formula
\begin{align*}
e^{tA}=\id+\sin t\,A+(1-\cos t)\,A^2,
\end{align*}
and therefore $R(2\pi)=R(0)=\id$, i.e., the curve $t\mapsto R(t)$ is closed. On the other hand, $R(t+s)=e^{sA}R(t)$, and \eqref{pot} with $B=A$ gives $\frac{d}{dt}V(R(t))=\langle M,A\rangle=2\,m\cdot a=2|m|$. Hence
\begin{align*}
0=V(R(2\pi))-V(R(0))=\int_0^{2\pi}\frac{d}{dt}V(R(t))\,dt=4\pi|m|,
\end{align*}
which is a contradiction. In other words, during one complete turn about the axis of the moment the body couple does the work $2\pi|m|$ (the factor $2$ in $4\pi|m|$ comes from the normalization $\langle M,B\rangle=2\,\langle\axl M,\axl B\rangle$), although the rotation returns to its initial value.

\textit{There is no local potential either.} The closed curve used above goes once around $\SO$, and the argument does not exclude a potential on a small open set $\mathcal U$. We consider the differential $1$-form $\omega$ on $\SO$ given by $\omega_R(BR)=\langle M,B\rangle$ for $B\in\so$. This definition makes sense, since the tangent space of $\SO$ at $R$ is $\so\,R$, and $\omega$ is smooth. Condition \eqref{pot} means that $\omega=dV$ on $\mathcal U$, and then $V$ is smooth on $\mathcal U$ and $d\omega=d(dV)=0$ on $\mathcal U$. For $B_1,B_2\in\so$ we consider the vector fields $X_i(R)=B_iR$, $i=1,2$, on $\SO$, whose flows are $R\mapsto e^{sB_i}R$. The functions $\omega(X_i)=\langle M,B_i\rangle$ are constant. The vector fields $X_i$ are restrictions of the linear vector fields $Y\mapsto B_iY$ on $\mathbb{R}^{3\times3}$, and therefore their Lie bracket is
\begin{align*}
[X_1,X_2](R)=B_2(B_1R)-B_1(B_2R)=-[B_1,B_2]R,
\end{align*}
where $[B_1,B_2]=B_1B_2-B_2B_1$ is the commutator. Using the formula $d\omega(X_1,X_2)=X_1(\omega(X_2))-X_2(\omega(X_1))-\omega([X_1,X_2])$, see \cite[Chapter~14]{Lee2013}, we obtain
\begin{align*}
0=d\omega(X_1,X_2)=-\omega([X_1,X_2])=\langle M,[B_1,B_2]\rangle\qquad\text{on }\mathcal U,
\end{align*}
for all $B_1,B_2\in\so$. The commutators span $\so$, because $[\anti(a),\anti(b)]=\anti(a\times b)$ for $a,b\in\mathbb{R}^3$, and therefore $M=0$, which is again a contradiction.

For the body force the situation is different. For a given $f$, the function $\varphi\mapsto\int_\Omega\langle f,\varphi\rangle\,dx$ is a potential, and its derivative in the direction $\psi$ is the virtual work $\int_\Omega\langle f,\psi\rangle\,dx$. For the body couple such a potential does not exist, and this is why, in the energy identity \eqref{feb}, the power $\int_\Omega\langle M,Z\rangle\,dx$ of the body couple is not the time derivative of a potential energy.
\end{remark}

\subsection{Conservation of the total angular momentum}\label{s2.6}

The energy \eqref{w} is invariant under simultaneous superposed rigid rotations. Indeed, $(\Lambda R)^T(\Lambda F)=R^TF$ and $\Curl(\Lambda R)=\Lambda\Curl R$, and therefore $W(\Lambda F,\Lambda R,\Lambda\D R)=W(F,R,\D R)$ for every constant rotation $\Lambda\in\SO$. By Noether's theorem, this invariance leads to a conservation law for the total angular momentum, which is the sum of the orbital angular momentum and of the spin. In order to obtain it, let $B\in\so$ be constant. We multiply \eqref{blm} by $B\varphi$ and, since $\langle\varphi_t,B\varphi_t\rangle=0$, we obtain
\begin{align*}
\frac{d}{dt}\int_\Omega\rho\langle\varphi_t,B\varphi\rangle\,dx=-\int_\Omega\langle PF^T,B\rangle\,dx+\int_\Omega\langle f,B\varphi\rangle\,dx+\int_{\partial\Omega}\langle Pn,B\varphi\rangle\,da,
\end{align*}
where $da$ is the surface element of $\partial\Omega$. On the other hand, the integration of \eqref{bam} against $B$ gives $\frac{d}{dt}\int_\Omega\mu_r\langle Z,B\rangle\,dx=\int_\Omega\langle\skw(PF^T)+M,B\rangle\,dx$. In the sum of these two relations the torque disappears, and we arrive at
\begin{align}
\frac{d}{dt}\int_\Omega\Big[\rho\langle\skw(\varphi_t\otimes\varphi),B\rangle+\mu_r\langle Z,B\rangle\Big]\,dx=\int_\Omega\big(\langle f,B\varphi\rangle+\langle M,B\rangle\big)\,dx+\int_{\partial\Omega}\langle Pn,B\varphi\rangle\,da,\label{tam}
\end{align}
where $(a\otimes b)_{ij}=a_ib_j$, so that $\langle\varphi_t,B\varphi\rangle=\langle\varphi_t\otimes\varphi,B\rangle$. Since $\axl\skw(a\otimes b)=-\frac12\,a\times b$ for $a,b\in\mathbb{R}^3$, the vector $\rho\,\axl\skw(\varphi_t\otimes\varphi)=\frac\rho2\,\varphi\times\varphi_t$ is, up to the factor $\frac12$, the orbital angular momentum density. This means that $\skw(PF^T)$ is the internal exchange of angular momentum between the macroscopic motion and the rotation of the microstructure. The total angular momentum is changed only by the external loads and by the boundary reactions.

The law \eqref{tam} is the conservation law associated by Noether's theorem with the invariance of the energy under superposed rigid rotations. As such it is known, see \cite{YavariMarsden2009}. What we need in the proof is its local form, with $B=B(x,t)$. Since the deformation is prescribed on $\partial\Omega$, we use the displacement $u=\varphi-\mathrm{id}$ instead of $\varphi$, and then $\psi=Bu$ vanishes on $\partial\Omega$ and it is an admissible test function in the weak form of \eqref{blm}. We have $\partial_\alpha(B_{ij}u_j)=B_{ij}\partial_\alpha u_j+(\partial_\alpha B_{ij})u_j$, and $\langle P,B\,\D u\rangle=\langle P(\D u)^T,B\rangle=\langle PF^T,B\rangle-\langle P,B\rangle$, since $\D u=F-\id$. Moreover, $\rho\langle\varphi_{tt},Bu\rangle=\partial_t\big(\rho\langle u_t,Bu\rangle\big)-\rho\langle u_t,B_tu\rangle$, because $\langle u_t,Bu_t\rangle=0$. Therefore, for $B\in C_c^\infty([0,T)\times\overline\Omega;\so)$ and with $Q_T:=(0,T)\times\Omega$, smooth solutions of \eqref{blm} with \eqref{pb} and \eqref{id2} satisfy
\begin{align}
\int_{Q_T}\langle PF^T,B\rangle\,dxdt
={}&\int_{Q_T}\langle P,B\rangle\,dxdt
-\int_{Q_T}u_j\,\partial_\alpha B_{ij}\,P_{i\alpha}\,dxdt
+\rho\int_{Q_T}u_j\,\partial_tB_{ij}\,v_i\,dxdt\notag\\
&+\int_{Q_T}u_jB_{ij}f_i\,dxdt+\rho\int_\Omega u_{0,j}B_{ij}(0)v_{0,i}\,dx,\label{lam}
\end{align}
where $u_0=\varphi_0-\mathrm{id}$. In the right-hand side of \eqref{lam} the stress $P$ and the velocity $v$ appear only linearly and are multiplied by the displacement $u$. Since at the energy level $u$ is compact in ${\rm L}^2$ and $\langle P,B\rangle$ is linear in $F$, we can expect that $\skw(PF^T)$ is weakly continuous along sequences of solutions, although it is quadratic in $F$. The rigorous version of \eqref{lam}, for the approximate problems, is proved in Section~\ref{s7}.

\section{Weak formulation and main result}\label{s3}\setcounter{equation}{0}

We use the Lebesgue and Sobolev spaces $\Lp p(\Omega)$, $\Hs1(\Omega)$, $\Hs1_0(\Omega)$, $\Hs2(\Omega)$, and we indicate the values of the functions only when it is necessary, as in $\Lp2(\Omega;\so)$. We denote by $\lVert\cdot\rVert_p$ the norm of $\Lp p(\Omega)$, and for vector or matrix fields we write $\langle Y_1,Y_2\rangle_{\Lp2}=\int_\Omega\langle Y_1,Y_2\rangle\,dx$. For a Banach space $X$ we use the Bochner spaces $\Lp p(0,T;X)$ and the space $C([0,T];X)$ of continuous functions, see \cite[Section~5.9]{Evans2010}. The space ${\rm W}^{1,p}(0,T;X)$ contains the functions in $\Lp p(0,T;X)$ whose distributional time derivative belongs to $\Lp p(0,T;X)$. If $X$ is a Hilbert space, $C_w([0,T];X)$ denotes the space of weakly continuous functions. These are the functions $u:[0,T]\to X$ for which $t\mapsto\langle u(t),h\rangle_X$ is continuous for every $h\in X$.

For $R\in\Hs1(\Omega;\SO)$ and $j=1,2,3$ we use the couple stresses
\begin{align}
\mathfrak m_j(R)=\kappa\,\skw\big((\Curl R)\,\anti(e_j)\,R^T\big),\label{mj2}
\end{align}
see \eqref{mj}, and we write $P(R,F)=R\,\Wstr'(R^TF)$, see \eqref{pp2}. The data satisfy
\begin{align}
&\varphi_0-\mathrm{id}\in \Hs1_0(\Omega;\mathbb{R}^3),\qquad v_0\in \Lp2(\Omega;\mathbb{R}^3),\qquad R_0\in \Hs1(\Omega;\SO),\qquad Z_0\in \Lp2(\Omega;\so),\notag\\
&f\in \Lp1(0,T;\Lp2(\Omega;\mathbb{R}^3)),\qquad M\in \Lp1(0,T;\Lp2(\Omega;\so)).\label{isn}
\end{align}

\begin{definition}[Finite-energy weak solution]\label{d1}
A pair $(\varphi,R)$ is a finite-energy weak solution of \eqref{blm}--\eqref{bam}, \eqref{pp2}, \eqref{mj}, \eqref{pb}, \eqref{id2} on $(0,T)$ if
\begin{align*}
&\varphi-\mathrm{id}\in \Lp\infty(0,T;\Hs1_0(\Omega;\mathbb{R}^3))\cap{\rm W}^{1,\infty}(0,T;\Lp2(\Omega;\mathbb{R}^3)),\\
&R\in \Lp\infty(0,T;\Hs1(\Omega;\SO))\cap {\rm W}^{1,\infty}(0,T;\Lp2(\Omega;\mathbb{R}^{3\times3})),
\end{align*}
and, with $Z=R_tR^T$, the following identities hold: for every $\psi\in C_c^\infty([0,T)\times\Omega;\mathbb{R}^3)$
\begin{align}
-\rho\int_0^T\langle\varphi_t,\psi_t\rangle_{\Lp2}\,dt+\int_0^T\!\!\int_\Omega\langle P(R,\D\varphi),\D\psi\rangle\,dxdt=\int_0^T\langle f,\psi\rangle_{\Lp2}\,dt+\rho\langle v_0,\psi(0)\rangle_{\Lp2},\label{mgf}
\end{align}
and for every $B\in C_c^\infty([0,T)\times\overline\Omega;\so)$
\begin{align}
-\mu_r\int_0^T\!\!\int_\Omega\langle Z,B_t\rangle\,dxdt+\sum_{j=1}^3\int_0^T\!\!\int_\Omega\langle\mathfrak m_j(R),\partial_jB\rangle\,dxdt&\notag\\
-\int_0^T\!\!\int_\Omega\langle P(R,\D\varphi)\D\varphi^T+M,B\rangle\,dxdt&=\mu_r\int_\Omega\langle Z_0,B(0)\rangle\,dx.\label{rgf}
\end{align}
Moreover, $\varphi(0)=\varphi_0$ and $R(0)=R_0$, the values at $t=0$ being those of the ${\rm L}^2$-continuous representatives (see Lemma~\ref{l13}).
\end{definition}

The test fields in \eqref{mgf} have compact support in $\Omega$, according to the Dirichlet condition for $\varphi$. The test fields in \eqref{rgf} are not restricted on $\partial\Omega$, and in this way \eqref{rgf} contains the natural boundary condition from \eqref{pb}. Since $B$ is skew-symmetric, $\langle P\D\varphi^T,B\rangle=\langle\skw(P\D\varphi^T),B\rangle$, and \eqref{rgf} is the weak form of \eqref{bam}. Let us note that all the terms are well defined for the indicated regularity. Indeed, from $R\in\SO$ a.e. we have $|R|=\sqrt3$, and therefore $Z$ and $\mathfrak m_j(R)$ belong to $\Lp\infty(0,T;\Lp2)$. From \eqref{wc} we get $P(R,\D\varphi)\in\Lp\infty(0,T;\Lp2)$. Therefore $P(R,\D\varphi)\D\varphi^T\in\Lp\infty(0,T;\Lp1)$, and this term is integrable against the bounded field $B$.

Let us explain why the test functions in \eqref{mgf} and \eqref{rgf} vanish near $t=T$, but not near $t=0$. In Hamilton's principle (Section~\ref{s2.5}) the variations vanish at $t=0$ and at $t=T$, since the configurations at both times are fixed. In an initial-boundary value problem the situation is different: the data are given at $t=0$, while the state at $t=T$ is not known. If $(\varphi,R)$ is smooth and satisfies \eqref{blm} and \eqref{pb}, we multiply \eqref{blm} by $\psi$, we integrate over $Q_T$ and we integrate by parts in time. We obtain
\begin{align*}
\int_0^T\rho\langle\varphi_{tt},\psi\rangle_{\Lp2}\,dt=-\rho\int_0^T\langle\varphi_t,\psi_t\rangle_{\Lp2}\,dt+\rho\langle\varphi_t(T),\psi(T)\rangle_{\Lp2}-\rho\langle\varphi_t(0),\psi(0)\rangle_{\Lp2}.
\end{align*}
The term at $t=0$ is kept, and, with $\varphi_t(0)=v_0$, it gives the last term in \eqref{mgf}. In this way the initial condition for the velocity is contained in the weak formulation. The term at $t=T$ contains the velocity at the final time, which is not known and, for a weak solution, is not defined a priori, since $\varphi_t$ belongs only to $\Lp\infty(0,T;\Lp2)$. This term is eliminated by the condition $\psi(T)=0$. In the same way, the initial condition $R_t(0)=Z_0R_0$ gives the right-hand side of \eqref{rgf}. The initial positions $\varphi(0)=\varphi_0$ and $R(0)=R_0$ are not contained in \eqref{mgf} and \eqref{rgf}, and they are required separately, for the continuous representatives.

\begin{theorem}\label{th2}
Let $\Omega\subset\mathbb{R}^3$ be a bounded Lipschitz domain, $T>0$, $\rho,\mu_r,\kappa>0$, let the constitutive coefficients satisfy \eqref{cp}, and let the data satisfy \eqref{isn}. Then there exists a finite-energy weak solution $(\varphi,R)$ in the sense of Definition~\ref{d1}. Its ${\rm L}^2$-continuous representatives satisfy $R(t,x)\in\SO$ for a.e. $x\in\Omega$ and every $t\in[0,T]$, the velocities have weakly continuous representatives
\begin{align*}
\varphi_t\in C_w([0,T];\Lp2(\Omega;\mathbb{R}^3)),\qquad Z=R_tR^T\in C_w([0,T];\Lp2(\Omega;\so)),
\end{align*}
with $\varphi_t(0)=v_0$ and $Z(0)=Z_0$, and for every $t\in[0,T]$ the mechanical energy inequality
\begin{align}
&\frac\rho2\lVert \varphi_t(t)\rVert_2^2+\frac{\mu_r}{2}\lVert Z(t)\rVert_2^2+\int_\Omega \Wstr(R(t)^T\D\varphi(t))\,dx+\frac\kappa2\lVert \Curl R(t)\rVert_2^2\notag\\
&\qquad\le \frac\rho2\lVert v_0\rVert_2^2+\frac{\mu_r}{2}\lVert Z_0\rVert_2^2+\int_\Omega \Wstr(R_0^T\D\varphi_0)\,dx+\frac\kappa2\lVert \Curl R_0\rVert_2^2+\int_0^t\big(\langle f,\varphi_t\rangle_{\Lp2}+\langle M,Z\rangle_{\Lp2}\big)\,ds\label{eat}
\end{align}
holds.
\end{theorem}

Let us explain the strategy of the proof. In the approximate problem we replace the rotation by a matrix field $Q$ which is not constrained to take values in $\SO$. The constraint is penalized by $\frac1\delta\int_\Omega\Psi(Q)\,dx$, $\delta>0$. Outside $\SO$, $|\Curl Q|^2$ does not control $|\D Q|^2$. Moreover, the derivative with respect to $Q$ of the extended strain energy is quadratic in $\D\varphi$. Hence, we add the regularizing terms $\frac\eps2\lVert\D Q\rVert_2^2$ and $\frac\eps2\lVert\D^2\varphi\rVert_2^2$, $\eps>0$. A first task is to construct, for fixed $\eps,\delta$, a solution of this problem by the Galerkin method (Section~\ref{s5}). The second task is the limit $\delta\to0$ for fixed $\eps$, and in this limit we recover the constraint $R\in\SO$ (Section~\ref{s6}). At last we let $\eps\to0$ (Sections~\ref{s7} and \ref{s8}).

\section{Penalization of the constraint and extension of the strain energy}\label{s4}\setcounter{equation}{0}

\subsection{The penalty}\label{s4.1}

As in the wave-map constructions of Shatah and Freire \cite{Shatah1988,Freire1996} (see in particular Struwe \cite{Struwe1995} for matrix groups), we penalize the constraint by the polynomial
\begin{align}
\Psi(Q)=\frac14|Q^TQ-\id|^2+\frac12(\det Q-1)^2,\qquad Q\in\mathbb{R}^{3\times3}.\label{pd}
\end{align}
We have $\Psi\ge0$ and $\Psi(Q)=0$ if and only if $Q^TQ=\id$ and $\det Q=1$, i.e.,
\begin{align}
\Psi(Q)=0\quad\Longleftrightarrow\quad Q\in\SO.\label{pz}
\end{align}
The first term vanishes exactly on the set ${\rm O}(3)=\{Q\in\mathbb{R}^{3\times3}:Q^TQ=\id\}$ of orthogonal matrices, and the determinant term selects the component $\SO$. We denote by $\Cof Q$ the cofactor matrix of $Q$, and we recall that $\Cof Q=(\det Q)Q^{-T}$ if $Q$ is invertible. $\Cof Q$ satisfies the basic inequality $\left|\Cof Q\right|\le\frac{1}{\sqrt{3}}\left|Q\right|^{2}$. Using $D(\det)(Q)[H]=\langle\Cof Q,H\rangle$ and $\frac{d}{ds}\frac14|(Q+sH)^T(Q+sH)-\id|^2\big|_{s=0}=\langle Q(Q^TQ-\id),H\rangle$, for all $H\in\mathbb{R}^{3\times3}$, we obtain the derivative of $\Psi$ and its growth\footnote{Here and in the sequel $c$ and $C$ denote positive constants, which may change from line to line.}
\begin{align}
D\Psi(Q)=Q(Q^TQ-\id)+(\det Q-1)\Cof Q,\qquad |D\Psi(Q)|\le C(1+|Q|^5).\label{dps}
\end{align}

\begin{lemma}\label{l1}
{\rm (i)} We have $\Psi(\Lambda Q)=\Psi(Q)$ for all $Q\in\mathbb{R}^{3\times3}$ and $\Lambda\in\SO$. In particular, $\langle D\Psi(Q),BQ\rangle=0$ for every $B\in\so$.

{\rm (ii)} There exist constants $c,C>0$ such that $\Psi(Q)\ge c|Q|^4-C$ for all $Q\in\mathbb{R}^{3\times3}$.

{\rm (iii)} There exists a constant $C>0$ such that $|\Psi(A)-\Psi(B)|\le C(1+|A|^5+|B|^5)|A-B|$ for all $A,B\in\mathbb{R}^{3\times3}$.
\end{lemma}

\begin{proof}
(i) The invariance follows from $(\Lambda Q)^T(\Lambda Q)=Q^TQ$ and $\det(\Lambda Q)=\det Q$. Hence, for $B\in\so$ the function $s\mapsto\Psi(e^{sB}Q)$ is constant, and its derivative at $s=0$, which is $\langle D\Psi(Q),BQ\rangle$, vanishes.

(ii) If $\sigma_1,\sigma_2,\sigma_3$ are the singular values of $Q$, then $|Q^TQ-\id|^2=\sum_j(\sigma_j^2-1)^2$. Using $(s^2-1)^2=s^4-2s^2+1\ge\frac12s^4-1$ for $s\ge0$ and $|Q|^4=(\sum_j\sigma_j^2)^2\le3\sum_j\sigma_j^4$, we deduce $|Q^TQ-\id|^2\ge\frac12\sum_j\sigma_j^4-3\ge\frac16|Q|^4-3$. Since the determinant term is nonnegative, (ii) follows.

(iii) It is enough to write $\Psi(A)-\Psi(B)=\int_0^1\langle D\Psi(B+s(A-B)),A-B\rangle\,ds$ and to use the growth estimate in \eqref{dps}.
\end{proof}

Let us remark that the invariance in (i) holds pointwise: if $\Lambda:\Omega\to\SO$ is a measurable field, then $\Psi(\Lambda(x)Q(x))=\Psi(Q(x))$. Therefore, when the penalized equation is tested with a spatial tangent field $BQ$, the penalization force disappears identically, for every $\delta>0$. In this way we do not need any estimate of $\delta^{-1}D\Psi(Q)$, which would in general blow up as $\delta\to0$.

\subsection{An objective extension of the strain energy}\label{s4.2}

The approximate rotation $Q$ does not take values in $\SO$, and therefore the strain energy $\Wstr(R^TF)$ has to be extended to arbitrary matrices $Q\in\mathbb{R}^{3\times3}$. The extension has to be uniformly coercive in $F$ and invariant under simultaneous left rotations of $Q$ and $F$, because this invariance gives the Noether identity which we need in the tangent equation. To this aim, let us define
\begin{align}
\mathcal R(Q)=2Q(\id+Q^TQ)^{-1},\qquad Q\in\mathbb{R}^{3\times3}.\label{rd}
\end{align}
The matrix $\id+Q^TQ$ is positive definite, and $\mathcal R$ is smooth. If $Q=V\Sigma\widetilde V^T$ is a singular value decomposition, $V,\widetilde V\in{\rm O}(3)$, $\Sigma={\rm diag}(\sigma_1,\sigma_2,\sigma_3)$, then $\mathcal R(Q)=V\,{\rm diag}\big(\frac{2\sigma_j}{1+\sigma_j^2}\big)\widetilde V^T$. Since $\frac{2\sigma}{1+\sigma^2}\le1$, we obtain
\begin{align}
|X\mathcal R(Q)|\le|X|\quad\text{for all }X\in\mathbb{R}^{3\times3},\qquad |\mathcal R(Q)|\le\sqrt3,\qquad \mathcal R(\Lambda Q)=\Lambda\mathcal R(Q)\ \ \forall \Lambda\in\SO,\label{re}
\end{align}
and $\mathcal R(Q)=Q$ for $Q\in{\rm O}(3)$. We choose $0<r_0<r_1<1$ and $\widehat\chi\in C^\infty([0,\infty);[0,1])$ with $\widehat\chi=1$ on $[0,r_0]$ and $\widehat\chi=0$ on $[r_1,\infty)$, and we set $\chi(Q)=\widehat\chi(|Q^TQ-\id|^2)$. If $|Q^TQ-\id|^2\le r_1$, then every singular value of $Q$ satisfies $|\sigma_j^2-1|\le\sqrt{r_1}$, and hence $\sqrt{1-\sqrt{r_1}}\le\sigma_j\le\sqrt{1+\sqrt{r_1}}$. Therefore, on the support of $\chi$ the matrices $Q$ and $\mathcal R(Q)$ are uniformly bounded and uniformly invertible. For a constant $c_0>0$ we define
\begin{align}
\widetilde W(Q,F)=\chi(Q)\,\Wstr\big(\mathcal R(Q)^TF\big)+(1-\chi(Q))\,c_0|F|^2,\qquad \widetilde P(Q,F)=D_F\widetilde W(Q,F).\label{wd}
\end{align}

\begin{lemma}\label{l7}
The function $\widetilde W$ has the following properties, with constants $c,C>0$ independent of $Q$ and $F$:
\begin{align}
&\widetilde W(R,F)=\Wstr(R^TF),\quad \widetilde P(R,F)=P(R,F)\qquad\text{for every }R\in\SO, \label{ea}\\
&\widetilde W(\Lambda Q,\Lambda F)=\widetilde W(Q,F)\qquad\text{for every }\Lambda\in\SO, \label{eo}\\
&c|F|^2-C\le\widetilde W(Q,F)\le C(1+|F|^2),\qquad |\widetilde P(Q,F)|\le C(1+|F|),\qquad |D_Q\widetilde W(Q,F)|\le C(1+|F|^2). \label{ec}
\end{align}
Moreover, for all $Q,F\in\mathbb{R}^{3\times3}$ and $B\in\so$,
\begin{align}
\langle D_Q\widetilde W(Q,F),BQ\rangle=-\langle\widetilde P(Q,F)F^T,B\rangle.\label{noe}
\end{align}
\end{lemma}

\begin{proof}
If $R\in\SO$, then $\chi=1$ in a neighbourhood of $R$ and $\mathcal R(R)=R$, and \eqref{ea} follows. From $(\Lambda Q)^T(\Lambda Q)=Q^TQ$ we have $\chi(\Lambda Q)=\chi(Q)$, and \eqref{re} together with $|\Lambda F|=|F|$ gives \eqref{eo}. On the support of $\chi$ the matrices $\mathcal R(Q)$ are uniformly bounded and uniformly invertible, and \eqref{wc} gives $c_1|F|^2-C_1\le\Wstr(\mathcal R(Q)^TF)\le C_1(1+|F|^2)$, with constants independent of $Q$. Outside the support of $\chi$ the second term in \eqref{wd} is $c_0|F|^2$, and, since $0\le\chi\le1$, the first estimate in \eqref{ec} follows. The second estimate follows because $\Wstr'$ is affine and $\mathcal R$ is bounded. Finally, $\widetilde W$ does not depend on $Q$ outside the set $\{|Q^TQ-\id|^2\le r_1\}$. On this set $\chi$, $D\chi$, $\mathcal R$ and $D\mathcal R$ are bounded, where $D\mathcal R(Q)$ is the linear map $H\mapsto\frac{d}{ds}\mathcal R(Q+sH)|_{s=0}$. Differentiating \eqref{wd} with respect to $Q$ we obtain the last estimate in \eqref{ec}.

In order to prove \eqref{noe} we differentiate $\widetilde W(e^{sB}Q,e^{sB}F)=\widetilde W(Q,F)$, see \eqref{eo}, at $s=0$, and we obtain $\langle D_Q\widetilde W(Q,F),BQ\rangle+\langle\widetilde P(Q,F),BF\rangle=0$. Since $\langle\widetilde P,BF\rangle=\langle\widetilde PF^T,B\rangle$, \eqref{noe} follows.
\end{proof}

The identity \eqref{noe} is the ambient form of \eqref{vws}: in the tangent equation, the derivative of the strain energy with respect to the approximate rotation is replaced by the torque $\widetilde P F^T$. In the approximate problem the body couple is introduced through the force $M\mathcal R(Q)$, whose power is $\langle M\mathcal R(Q),Q_t\rangle$. From \eqref{re} we have $|\langle M\mathcal R(Q),Q_t\rangle|\le|M||Q_t|$, and this is the estimate needed for the energy. On $\SO$ we have $\langle MR,R_t\rangle=\langle M,R_tR^T\rangle=\langle M,Z\rangle$, which is the power of $M$ from \eqref{feb}.

\section{The doubly regularized problem}\label{s5}\setcounter{equation}{0}

In this section $\eps,\delta\in(0,1]$ are fixed, and we construct a solution of the approximate problem described at the end of Section~\ref{s3}. Its energy inequality gives two kinds of bounds. The bounds independent of $\eps$ and $\delta$ are kept until the end of the proof, while the bounds depending on $\eps$ are used only for the limit $\delta\to0$ in Section~\ref{s6}.

For the initial deformation we take approximations $\varphi_{0,\eps}$ of $\varphi_0$ which satisfy
\begin{align}
\varphi_{0,\eps}-\mathrm{id}\in \Hs2(\Omega;\mathbb{R}^3)\cap \Hs1_0(\Omega;\mathbb{R}^3),\qquad \varphi_{0,\eps}\to\varphi_0\ \ \text{in }\Hs1,\qquad \eps\lVert \D^2\varphi_{0,\eps}\rVert_2^2\to0.\label{ia}
\end{align}
Such a family is obtained by a diagonal argument from the density of $C_c^\infty(\Omega;\mathbb{R}^3)$ in $\Hs1_0(\Omega;\mathbb{R}^3)$. We take $g_k\in C_c^\infty(\Omega;\mathbb{R}^3)$ with $\lVert g_k-(\varphi_0-\mathrm{id})\rVert_{\Hs1}\le1/k$. Let $k(\eps)$ be the largest integer $k\le1/\eps$ with $\eps\lVert\D^2g_k\rVert_2^2\le1/k$, and $k(\eps)=1$ if there is no such integer. We set $\varphi_{0,\eps}=\mathrm{id}+g_{k(\eps)}$. For every $K\ge1$ we have $k(\eps)\ge K$ for $\eps$ small enough, and therefore $k(\eps)\to\infty$ and \eqref{ia} holds.

We consider the energy
\begin{align}
\mathcal H_{\eps,\delta}(t)={}&\frac\rho2\lVert \varphi_t\rVert_2^2+\frac{\mu_r}{2}\lVert Q_t\rVert_2^2+\int_\Omega\widetilde W(Q,\D\varphi)\,dx+\frac\kappa2\lVert \Curl Q\rVert_2^2\notag\\
&+\frac\eps2\lVert \D Q\rVert_2^2+\frac\eps2\lVert \D^2\varphi\rVert_2^2+\frac1\delta\int_\Omega\Psi(Q)\,dx,\label{ae}
\end{align}
where all the fields are evaluated at the time $t$. The two terms multiplied by $\eps$ are used only in the approximation. The term $\frac\eps2\lVert \D Q\rVert_2^2$ gives an ${\rm H}^1$-estimate of $Q$, and outside $\SO$ such an estimate does not follow from $\frac\kappa2\lVert\Curl Q\rVert_2^2$. The term $\frac\eps2\lVert \D^2\varphi\rVert_2^2$ gives the strong convergence of $\D\varphi$. We need it in order to pass to the limit in $D_Q\widetilde W(Q,\D\varphi)$, since this derivative is quadratic in $\D\varphi$, see \eqref{ec}. The corresponding system, written formally, is
\begin{align*}
&\rho\varphi_{tt}-\Div\widetilde P(Q,\D\varphi)+\eps\,\Delta^2\varphi=f,\\
&\mu_r Q_{tt}+\kappa\Curl\Curl Q-\eps\Delta Q+D_Q\widetilde W(Q,\D\varphi)+\frac1\delta D\Psi(Q)=M\mathcal R(Q),
\end{align*}
with $\varphi=\mathrm{id}$ on $\partial\Omega$, the natural boundary conditions associated with the other terms, and the initial conditions $\varphi(0)=\varphi_{0,\eps}$, $\varphi_t(0)=v_0$, $Q(0)=R_0$, $Q_t(0)=Z_0R_0$. Here $(\Curl\Curl Q)$ is understood row-wise, and $\Delta^2\varphi$ is the bilaplacian. As in Definition~\ref{d1}, we use it only in the following variational form, which contains the initial velocities: for every $\psi\in C^1([0,T];\Hs2\cap\Hs1_0(\Omega;\mathbb{R}^3))$ with $\psi(T)=0$,
\begin{align}
-\rho\int_0^T\!\langle\varphi_t,\psi_t\rangle_{\Lp2}\,dt
+\int_0^T\!\!\int_\Omega\langle\widetilde P(Q,\D\varphi),\D\psi\rangle\,dxdt&\notag\\
+\eps\int_0^T\!\!\int_\Omega\langle\D^2\varphi,\D^2\psi\rangle\,dxdt
&=\int_0^T\!\langle f,\psi\rangle_{\Lp2}\,dt+\rho\langle v_0,\psi(0)\rangle_{\Lp2},\label{apw}
\end{align}
and for every $\eta\in C^1([0,T];\Hs1(\Omega;\mathbb{R}^{3\times3}))$ with $\eta(T)=0$,
\begin{align}
-\mu_r\int_0^T\!\langle Q_t,\eta_t\rangle_{\Lp2}\,dt
+\kappa\int_0^T\!\langle\Curl Q,\Curl\eta\rangle_{\Lp2}\,dt
+\eps\int_0^T\!\langle\D Q,\D\eta\rangle_{\Lp2}\,dt&\notag\\
+\int_0^T\!\!\int_\Omega\Big\langle D_Q\widetilde W(Q,\D\varphi)+\frac1\delta D\Psi(Q)-M\mathcal R(Q),\eta\Big\rangle\,dxdt&=\mu_r\langle Z_0R_0,\eta(0)\rangle_{\Lp2}.\label{aqa}
\end{align}
The essential boundary condition is contained in the requirement $\varphi-\mathrm{id}\in\Hs1_0$, while the boundary conditions associated with $\eps\langle\D^2\varphi,\D^2\psi\rangle$, $\kappa\langle\Curl Q,\Curl\eta\rangle$ and $\eps\langle\D Q,\D\eta\rangle$ are natural, since the test fields are not restricted further on $\partial\Omega$. If the boundary and the solutions are smooth, the first one reads $n^T(\D^2\varphi_i)\,n=0$ on $\partial\Omega$, $i=1,2,3$, $n$ being the unit outward normal.

At $t=0$ we have $\Psi(R_0)=0$, $|Z_0R_0|=|Z_0|$ and $\widetilde W(R_0,F)=\Wstr(R_0^TF)$, by \eqref{pz} and \eqref{ea}. Therefore the initial energy
\begin{align}
\mathcal H_{0,\eps}:={}&\frac\rho2\lVert v_0\rVert_2^2+\frac{\mu_r}{2}\lVert Z_0\rVert_2^2+\int_\Omega\Wstr(R_0^T\D\varphi_{0,\eps})\,dx+\frac\kappa2\lVert \Curl R_0\rVert_2^2+\frac\eps2\lVert \D R_0\rVert_2^2+\frac\eps2\lVert \D^2\varphi_{0,\eps}\rVert_2^2\label{h0}
\end{align}
does not depend on $\delta$. From \eqref{ia} we have $\mathcal H_{0,\eps}\to\mathcal H_0$ as $\eps\to0$, $\mathcal H_0$ being the initial energy from the right-hand side of \eqref{eat}. In particular, $\mathcal H_{0,\eps}\le C$ for $\eps\in(0,1]$. In order to work with nonnegative quantities, we choose $C_0\ge0$ such that $\widetilde W\ge c|F|^2-C_0$ (see \eqref{ec}), we add the constant $C_0|\Omega|$ to the energy and we write $\widetilde{\mathcal H}_{\eps,\delta}=\mathcal H_{\eps,\delta}+C_0|\Omega|\ge0$. In the estimates below, $\esssup$ denotes the essential supremum, $X\hookrightarrow Y$ denotes a continuous embedding and $X\Subset Y$ a compact one. We write $\rightharpoonup$ and $\rightharpoonup^*$ for the weak and the weak-* convergence. For the weak topologies and the Banach--Alaoglu theorem we refer to \cite[Chapter~3]{Brezis2011}.

\begin{proposition}\label{p10}
For every $\eps,\delta\in(0,1]$ there exists a pair $(\varphi,Q)=(\varphi_{\eps,\delta},Q_{\eps,\delta})$ with
\begin{align*}
\varphi-\mathrm{id}\in\Lp\infty(0,T;\Hs2\cap\Hs1_0)\cap{\rm W}^{1,\infty}(0,T;\Lp2),\qquad Q\in\Lp\infty(0,T;\Hs1)\cap{\rm W}^{1,\infty}(0,T;\Lp2),
\end{align*}
which satisfies \eqref{apw}--\eqref{aqa}, $\varphi(0)=\varphi_{0,\eps}$ and $Q(0)=R_0$, and for almost every $t\in(0,T)$
\begin{align}
\mathcal H_{\eps,\delta}(t)\le\mathcal H_{0,\eps}+\int_0^t\big(\langle f,\varphi_t\rangle_{\Lp2}+\langle M\mathcal R(Q),Q_t\rangle_{\Lp2}\big)\,ds.\label{fde}
\end{align}
Moreover, there is a constant $C$, independent of $\eps$ and $\delta$, such that
\begin{align}
&\esssup_{0<t<T}\Big[\lVert\varphi_t\rVert_2+\lVert Q_t\rVert_2+\lVert\D\varphi\rVert_2+\lVert\Curl Q\rVert_2+\sqrt\eps\lVert\D Q\rVert_2+\sqrt\eps\lVert\D^2\varphi\rVert_2+\lVert Q\rVert_4\Big]\le C,\notag\\
&\esssup_{0<t<T}\int_\Omega\Psi(Q)\,dx\le C\delta,\label{ab}
\end{align}
and a constant $C_\eps$, independent of $\delta$, such that $\lVert\varphi-\mathrm{id}\rVert_{\Lp\infty(0,T;\Hs2)}+\lVert Q\rVert_{\Lp\infty(0,T;\Hs1)}\le C_\eps$.
\end{proposition}

\begin{proof}
\textit{Galerkin approximation.} We choose linearly independent functions $\{w_k\}_{k\ge1}\subset\Hs2\cap\Hs1_0(\Omega;\mathbb{R}^3)$ and $\{\Theta_k\}_{k\ge1}\subset C^\infty(\overline\Omega;\mathbb{R}^{3\times3})$ whose linear spans are dense in $\Hs2\cap\Hs1_0(\Omega;\mathbb{R}^3)$ and in $\Hs1(\Omega;\mathbb{R}^{3\times3})$. We set $X_n={\rm span}\{w_1,\dots,w_n\}$ and $\mathcal Y_n={\rm span}\{\Theta_1,\dots,\Theta_n\}$. We choose $\varphi_{0,n}-\mathrm{id},\,v_{0,n}\in X_n$ and $R_{0,n},V_{0,n}\in\mathcal Y_n$ such that $\varphi_{0,n}\to\varphi_{0,\eps}$ in $\Hs2$, $v_{0,n}\to v_0$ in $\Lp2$, $R_{0,n}\to R_0$ in $\Hs1$ and $V_{0,n}\to Z_0R_0$ in $\Lp2$, which is possible, since $X_n$ and $\mathcal Y_n$ are dense also in $\Lp2$. We look for $\varphi_n(t)=\mathrm{id}+\sum_{k=1}^na_k(t)w_k$ and $Q_n(t)=\sum_{k=1}^nb_k(t)\Theta_k$ such that
\begin{align}
\rho\langle\varphi_{n,tt},\psi\rangle_{\Lp2}+\langle\widetilde P(Q_n,\D\varphi_n),\D\psi\rangle_{\Lp2}+\eps\langle\D^2\varphi_n,\D^2\psi\rangle_{\Lp2}&=\langle f,\psi\rangle_{\Lp2},\notag\\
\mu_r\langle Q_{n,tt},\eta\rangle_{\Lp2}+\kappa\langle\Curl Q_n,\Curl\eta\rangle_{\Lp2}+\eps\langle\D Q_n,\D\eta\rangle_{\Lp2}&\notag\\
+\Big\langle D_Q\widetilde W(Q_n,\D\varphi_n)+\frac1\delta D\Psi(Q_n)-M\mathcal R(Q_n),\eta\Big\rangle_{\Lp2}&=0\label{gal}
\end{align}
for all $\psi\in X_n$, $\eta\in\mathcal Y_n$, with $\varphi_n(0)=\varphi_{0,n}$, $\varphi_{n,t}(0)=v_{0,n}$, $Q_n(0)=R_{0,n}$, $Q_{n,t}(0)=V_{0,n}$. We denote by $a(t)=(a_1(t),\dots,a_n(t))^T$ and $b(t)=(b_1(t),\dots,b_n(t))^T$ the vectors of the unknown coefficients, and we define the maps $\Phi_n:\mathbb{R}^n\to\mathrm{id}+X_n$ and $\mathcal Q_n:\mathbb{R}^n\to\mathcal Y_n$ by
\begin{align*}
\Phi_n(a)=\mathrm{id}+\sum_{k=1}^na_kw_k,\qquad \mathcal Q_n(b)=\sum_{k=1}^nb_k\Theta_k,\qquad a,b\in\mathbb{R}^n,
\end{align*}
so that $\varphi_n(t)=\Phi_n(a(t))$ and $Q_n(t)=\mathcal Q_n(b(t))$. Taking $\psi=w_l$ and $\eta=\Theta_l$, $l=1,\dots,n$, in \eqref{gal}, we see that \eqref{gal} is the system of $2n$ ordinary differential equations
\begin{align}
\rho\,G\,a''(t)=\mathcal F_1(t,a(t),b(t)),\qquad \mu_r\,\widetilde G\,b''(t)=\mathcal F_2(t,a(t),b(t)),\label{ode}
\end{align}
where $G=(\langle w_k,w_l\rangle_{\Lp2})_{k,l}$ and $\widetilde G=(\langle\Theta_k,\Theta_l\rangle_{\Lp2})_{k,l}$ are the Gram matrices, and $\mathcal F_1,\mathcal F_2:(0,T)\times\mathbb{R}^n\times\mathbb{R}^n\to\mathbb{R}^n$ are the functions with the components
\begin{align*}
\mathcal F_{1,l}(t,a,b)={}&\langle f(t),w_l\rangle_{\Lp2}-\langle\widetilde P(\mathcal Q_n(b),\D\Phi_n(a)),\D w_l\rangle_{\Lp2}-\eps\langle\D^2\Phi_n(a),\D^2w_l\rangle_{\Lp2},\\
\mathcal F_{2,l}(t,a,b)={}&-\kappa\langle\Curl \mathcal Q_n(b),\Curl\Theta_l\rangle_{\Lp2}-\eps\langle\D \mathcal Q_n(b),\D\Theta_l\rangle_{\Lp2}\\
&-\Big\langle D_Q\widetilde W(\mathcal Q_n(b),\D\Phi_n(a))+\frac1\delta D\Psi(\mathcal Q_n(b))-M(t)\mathcal R(\mathcal Q_n(b)),\Theta_l\Big\rangle_{\Lp2},\qquad l=1,\dots,n.
\end{align*}
The initial values $a(0)$, $a'(0)$, $b(0)$ and $b'(0)$ are the coefficients of $\varphi_{0,n}-\mathrm{id}$, $v_{0,n}$, $R_{0,n}$ and $V_{0,n}$ with respect to the bases $\{w_k\}$ and $\{\Theta_k\}$. The Gram matrices are positive definite, since the functions $w_k$ and the functions $\Theta_k$ are linearly independent, and therefore \eqref{ode} can be solved with respect to $a''$ and $b''$.

Let us show that $\mathcal F_1$ and $\mathcal F_2$ are locally Lipschitz in $(a,b)$. For $(a,b)$ in a bounded subset of $\mathbb{R}^{2n}$, the fields $\D\Phi_n(a)$ are bounded in $\Lp2(\Omega)$, and the fields $\mathcal Q_n(b)$ are even bounded in $\Lp\infty(\Omega)$, since the functions $\Theta_k$ are smooth up to the boundary. Moreover, $\widetilde P(Q,F)$ is affine and $D_Q\widetilde W(Q,F)$ is quadratic in $F$. Their coefficients are smooth functions of $Q$, bounded together with their derivatives, since $\widetilde W$ depends on $Q$ only through $\chi(Q)$ and $\mathcal R(Q)$ on the bounded set $\{|Q^TQ-\id|^2\le r_1\}$, see \eqref{wd}. For instance,
\begin{align*}
|D_Q\widetilde W(Q,F)-D_Q\widetilde W(Q',F')|\le C(1+|F|+|F'|)|F-F'|+C(1+|F|^2)|Q-Q'|,
\end{align*}
and the integral of such a difference against $\Theta_l$ is estimated by the $\Lp2$-norms of $\D\Phi_n(a)$ and the $\Lp\infty$-norms of $\mathcal Q_n(b)$. Since $\Psi$ and $\mathcal R$ are smooth as well, we deduce that $\mathcal F_1$ and $\mathcal F_2$ are locally Lipschitz in $(a,b)$, with Lipschitz constants on bounded sets of the form $C(1+\lVert M(t)\rVert_2)$. On bounded sets we also have
\begin{align*}
|\mathcal F_1(t,a,b)|+|\mathcal F_2(t,a,b)|\le C\big(1+\lVert f(t)\rVert_2+\lVert M(t)\rVert_2\big),
\end{align*}
and this function of $t$ is integrable, since $f$ and $M$ belong to $\Lp1(0,T;\Lp2)$. By the Carath\'eodory theorem \cite[Chapter~I, Section~5]{Hale1980}, the first-order system for $(a,a',b,b')$ which corresponds to \eqref{ode} has a unique absolutely continuous solution on a maximal interval $[0,T_n^*)$. If $T_n^*<T$, then $(a,a',b,b')$ is unbounded on $[0,T_n^*)$.

\textit{Energy estimate.} We take $\psi=\varphi_{n,t}$ and $\eta=Q_{n,t}$ in \eqref{gal} and we add the two equations. Since
\begin{align*}
\frac{d}{dt}\int_\Omega\widetilde W(Q_n,\D\varphi_n)\,dx&=\langle D_Q\widetilde W(Q_n,\D\varphi_n),Q_{n,t}\rangle_{\Lp2}+\langle\widetilde P(Q_n,\D\varphi_n),\D\varphi_{n,t}\rangle_{\Lp2},\\
\langle D\Psi(Q_n),Q_{n,t}\rangle&=\frac{d}{dt}\Psi(Q_n),
\end{align*}
we obtain, for almost every $t<T_n^*$,
\begin{align}
\frac{d}{dt}\mathcal H_n(t)=\langle f,\varphi_{n,t}\rangle_{\Lp2}+\langle M\mathcal R(Q_n),Q_{n,t}\rangle_{\Lp2},\label{gei}
\end{align}
where $\mathcal H_n$ is the energy \eqref{ae} evaluated at $(\varphi_n,Q_n)$. Let $\widetilde{\mathcal H}_n=\mathcal H_n+C_0|\Omega|$ and let $N_n(t)$ be the supremum of $\widetilde{\mathcal H}_n^{1/2}$ on $[0,t]$. We have
\begin{align*}
\lVert\varphi_{n,t}\rVert_2\le\sqrt{2/\rho}\,\widetilde{\mathcal H}_n^{1/2},\qquad \lVert Q_{n,t}\rVert_2\le\sqrt{2/\mu_r}\,\widetilde{\mathcal H}_n^{1/2},\qquad |\langle M\mathcal R(Q_n),Q_{n,t}\rangle|\le|M||Q_{n,t}|,
\end{align*}
see \eqref{re}, and the integration of \eqref{gei} gives
\begin{align*}
N_n(t)^2\le\widetilde{\mathcal H}_n(0)+\mathcal L(t)N_n(t),\qquad \mathcal L(t)=\sqrt{\frac2\rho}\int_0^t\lVert f\rVert_2\,ds+\sqrt{\frac2{\mu_r}}\int_0^t\lVert M\rVert_2\,ds.
\end{align*}
Since $y\ge0$ and $y^2\le A+Ly$ imply $y\le\frac12\big(L+\sqrt{L^2+4A}\big)\le L+\sqrt A$, we obtain $N_n(t)\le\widetilde{\mathcal H}_n(0)^{1/2}+\mathcal L(T)$.

The initial energies converge, $\mathcal H_n(0)\to\mathcal H_{0,\eps}$. Indeed, the quadratic terms converge by the choice of the initial data. Let us consider a subsequence for which $R_{0,n}\to R_0$ and $\D\varphi_{0,n}\to\D\varphi_{0,\eps}$ a.e. Since $|\widetilde W(Q,F)|\le C(1+|F|^2)$ and $\D\varphi_{0,n}\to\D\varphi_{0,\eps}$ in $\Lp2$, Vitali's theorem \cite{FonsecaLeoni2007} gives
\begin{align*}
\int_\Omega\widetilde W(R_{0,n},\D\varphi_{0,n})\,dx\to\int_\Omega\widetilde W(R_0,\D\varphi_{0,\eps})\,dx.
\end{align*}
For the penalty term we use Lemma~\ref{l1}(iii), H\"older's inequality with the exponents $\frac65$ and $6$, and the embedding $\Hs1\hookrightarrow\Lp6$, and we deduce
\begin{align*}
\lVert\Psi(R_{0,n})-\Psi(R_0)\rVert_1\le C\big(1+\lVert R_{0,n}\rVert_6^5+\lVert R_0\rVert_6^5\big)\lVert R_{0,n}-R_0\rVert_6\to0,
\end{align*}
where $\Psi(R_0)=0$. The limit does not depend on the subsequence, and therefore the whole sequence $\mathcal H_n(0)$ converges to $\mathcal H_{0,\eps}$. Hence $\mathcal H_n(0)\le\mathcal H_{0,\eps}+1\le C$ for $n\ge n_0(\eps,\delta)$, with $C$ independent of $n$, $\delta$ and $\eps$, and we consider only such $n$. Then $\widetilde{\mathcal H}_n$ is bounded on $[0,T_n^*)$ independently of $n$, $\delta$ and $\eps$. After the constant $C_0|\Omega|$ is used in the strain energy term, each term of $\widetilde{\mathcal H}_n$ is nonnegative. Together with \eqref{ec} and Lemma~\ref{l1}(ii), this leads to the estimates \eqref{ab} for $(\varphi_n,Q_n)$, uniformly in $n$, $\eps$, $\delta$. In particular, $\lVert Q_n\rVert_2\le|\Omega|^{1/4}\lVert Q_n\rVert_4\le C$. All norms on the finite-dimensional spaces $X_n$ and $\mathcal Y_n$ are equivalent. The bound of $\lVert\varphi_n-\mathrm{id}\rVert_2$ follows from the bound of $\lVert\D\varphi_n\rVert_2$ and the Poincar\'e inequality. Hence the bounds of $\lVert\varphi_n-\mathrm{id}\rVert_2$, $\lVert\varphi_{n,t}\rVert_2$, $\lVert Q_n\rVert_2$ and $\lVert Q_{n,t}\rVert_2$ give a bound of $(a,a',b,b')$ on $[0,T_n^*)$, with a constant depending on $n$, and therefore $T_n^*=T$.

For fixed $\eps$ we have further bounds. Here and below $C_\eps$ denotes constants which may depend on $\eps$, but not on $n$ and $\delta$. From $\lVert\D Q_n\rVert_2\le C\eps^{-1/2}$ we have $\lVert Q_n\rVert_{\Hs1}\le C_\eps$. For $u_n=\varphi_n-\mathrm{id}\in\Hs2\cap\Hs1_0$, the inequality \eqref{interp} and the Poincar\'e inequality give
\begin{align*}
\lVert u_n\rVert_{\Hs2}\le C\big(\lVert\D^2u_n\rVert_2+\lVert u_n\rVert_2\big),\qquad \lVert u_n\rVert_2\le C\lVert\D u_n\rVert_2\le C\big(\lVert\D\varphi_n\rVert_2+\sqrt{3|\Omega|}\big),
\end{align*}
and therefore $\lVert u_n\rVert_{\Hs2}\le C_\eps$.

\textit{Compactness.} From Lemma~\ref{l13} and from the interpolation inequality $\lVert w\rVert_{\Hs1}\le C\lVert w\rVert_2^{1/2}\lVert w\rVert_{\Hs2}^{1/2}$ in \eqref{interp} we get
\begin{align*}
\lVert\varphi_n(t)-\varphi_n(s)\rVert_2+\lVert Q_n(t)-Q_n(s)\rVert_2\le C|t-s|,\qquad \lVert\varphi_n(t)-\varphi_n(s)\rVert_{\Hs1}\le C_\eps|t-s|^{1/2}.
\end{align*} We apply Lemma~\ref{l14} with $X=\Hs2$, $H=\Hs1$ for $\varphi_n$ and with $X=\Hs1$, $H=\Lp2$ for $Q_n$, and we obtain, for a subsequence,
\begin{align}
\varphi_n\to\varphi\quad\text{in }C([0,T];\Hs1),\qquad Q_n\to Q\quad\text{in }C([0,T];\Lp2).\label{pshf}
\end{align}
Due to the embedding $\Hs1\hookrightarrow\Lp6$, the fields $\D\varphi_n$ and $Q_n$ are bounded in $\Lp\infty(0,T;\Lp6)$. The interpolation inequality
\begin{align*}
\lVert g\rVert_p\le\lVert g\rVert_2^{\theta}\lVert g\rVert_6^{1-\theta},\qquad \frac1p=\frac\theta2+\frac{1-\theta}6,
\end{align*}
gives $\D\varphi_n\to\D\varphi$ and $Q_n\to Q$ in $\Lp p(Q_T)$ for every $p<6$, and, for a further subsequence, almost everywhere in $Q_T$. Moreover,
\begin{align*}
\varphi_{n,t}\rightharpoonup^*\varphi_t,\quad Q_{n,t}\rightharpoonup^*Q_t,\quad \D^2\varphi_n\rightharpoonup^*\D^2\varphi,\quad \D Q_n\rightharpoonup^*\D Q,\quad \Curl Q_n\rightharpoonup^*\Curl Q\qquad\text{in }\Lp\infty(0,T;\Lp2).
\end{align*} The weak-* limits of the time derivatives are the distributional derivatives of the limits. Indeed, for $\xi\in C_c^\infty((0,T);\Lp2)$ we have
\begin{align*}
\int_0^T\langle Q_{n,t},\xi\rangle_{\Lp2}\,dt=-\int_0^T\langle Q_n,\xi_t\rangle_{\Lp2}\,dt,
\end{align*}
and in the right-hand side we may pass to the limit by \eqref{pshf}. The same holds for $\varphi_n$. From \eqref{pshf} we also obtain $\varphi(0)=\varphi_{0,\eps}$ and $Q(0)=R_0$.

\textit{Passage to the limit in the nonlinear terms.} Since $\widetilde P$, $D_Q\widetilde W$, $D\Psi$ and $\mathcal R$ are continuous, the sequences $\widetilde P(Q_n,\D\varphi_n)$, $D_Q\widetilde W(Q_n,\D\varphi_n)$, $D\Psi(Q_n)$ and $M\mathcal R(Q_n)$ converge almost everywhere in $Q_T$ to the corresponding expressions with $(Q,\D\varphi)$. From \eqref{ec}, \eqref{dps} and the $\Lp\infty(0,T;\Lp6)$-bounds we deduce that the first three sequences are bounded in $\Lp\infty(0,T;\Lp6)$, $\Lp\infty(0,T;\Lp3)$ and $\Lp\infty(0,T;\Lp{6/5})$. Hence the first sequence is uniformly integrable in $\Lp q(Q_T)$ for $q<6$, the second one for $q<3$ and the third one for $q<\frac65$, and Vitali's theorem gives the strong convergence in these spaces. Finally, $|M\mathcal R(Q_n)|\le|M|$, and the dominated convergence theorem gives $M\mathcal R(Q_n)\to M\mathcal R(Q)$ in $\Lp1(0,T;\Lp2)$.

\textit{Passage to the limit in the equations.} Let $m\le n$, and let $\psi\in C^1([0,T];X_m)$, $\eta\in C^1([0,T];\mathcal Y_m)$ vanish at $t=T$. Since $X_m\subset X_n$ and $\mathcal Y_m\subset\mathcal Y_n$, we may take $\psi(t)$ and $\eta(t)$ in \eqref{gal}. We integrate over $(0,T)$ and, in the inertial terms, we integrate by parts in time. This is possible, since $a'$ and $b'$ are absolutely continuous. Since $\psi(T)=0$ and $\eta(T)=0$, we obtain
\begin{align*}
\int_0^T\rho\langle\varphi_{n,tt},\psi\rangle_{\Lp2}\,dt=-\int_0^T\rho\langle\varphi_{n,t},\psi_t\rangle_{\Lp2}\,dt-\rho\langle v_{0,n},\psi(0)\rangle_{\Lp2},
\end{align*}
and the analogous relation for $Q_n$, with the initial term $\mu_r\langle V_{0,n},\eta(0)\rangle_{\Lp2}$. Let us pass to the limit term by term. The inertial terms, the terms with $\eps$ and the term with $\kappa$ are linear in $(\varphi_n,Q_n)$. Since $\psi_t$, $\D^2\psi$, $\eta_t$, $\D\eta$ and $\Curl\eta$ belong to $\Lp1(0,T;\Lp2)$, these terms converge by the weak-* convergences of $\varphi_{n,t}$, $Q_{n,t}$, $\D^2\varphi_n$, $\D Q_n$ and $\Curl Q_n$ in $\Lp\infty(0,T;\Lp2)$. In the stress term we use $\widetilde P(Q_n,\D\varphi_n)\to\widetilde P(Q,\D\varphi)$ in $\Lp2(Q_T)$ and $\D\psi\in\Lp2(Q_T)$. The field $\eta$ takes values in the finite-dimensional space $\mathcal Y_m$ of smooth fields, and therefore it is bounded in $Q_T$. Hence the remaining terms of \eqref{aqa} converge, since $D_Q\widetilde W(Q_n,\D\varphi_n)$ and $D\Psi(Q_n)$ converge strongly in $\Lp1(Q_T)$ and $M\mathcal R(Q_n)$ converges strongly in $\Lp1(0,T;\Lp2)$. The term $\langle f,\psi\rangle_{\Lp2}$ does not depend on $n$, and the initial terms converge, since $v_{0,n}\to v_0$ and $V_{0,n}\to Z_0R_0$ in $\Lp2$. Thus \eqref{apw}--\eqref{aqa} hold for such test functions. For a general $\psi\in C^1([0,T];\Hs2\cap\Hs1_0)$ with $\psi(T)=0$, let $\Pi_m$ be the orthogonal projection of $\Hs2\cap\Hs1_0$ onto $X_m$. We have $\Pi_m\to I$ strongly and $\lVert\Pi_m\rVert\le1$, and the sets $\{\psi(t)\}$ and $\{\psi_t(t)\}$ are compact in $\Hs2$. Hence $\Pi_m\psi\to\psi$ in $C^1([0,T];\Hs2)$. In the same way, with the $\Hs1$-orthogonal projection onto $\mathcal Y_m$, we approximate $\eta$. All the terms in \eqref{apw}--\eqref{aqa} are continuous with respect to these convergences, and \eqref{apw}--\eqref{aqa} follow.

\textit{Energy inequality.} Let $\zeta\in C_c^\infty(0,T)$, $\zeta\ge0$. We integrate \eqref{gei} from $0$ to $t$, we multiply by $\zeta(t)$ and we integrate over $(0,T)$. Using Fubini's theorem, the work terms can be written as
\begin{align*}
\int_0^T\Big(\int_s^T\zeta\,dt\Big)\big(\langle f,\varphi_{n,t}\rangle_{\Lp2}+\langle M\mathcal R(Q_n),Q_{n,t}\rangle_{\Lp2}\big)\,ds,
\end{align*}
and they converge, because $f$ and $M\mathcal R(Q_n)$ converge strongly in $\Lp1(0,T;\Lp2)$ and $\varphi_{n,t}$, $Q_{n,t}$ converge weakly-* in $\Lp\infty(0,T;\Lp2)$. On the left-hand side, the term $\int_0^T\zeta\int_\Omega\widetilde W(Q_n,\D\varphi_n)\,dxdt$ converges, in view of the a.e. convergence, of the bound $|\widetilde W|\le C(1+|F|^2)$ and of the strong convergence of $\D\varphi_n$ in $\Lp2(Q_T)$. For the quadratic terms we use Lemma~\ref{l16}, and for the penalty Fatou's lemma. Hence, we arrive at
\begin{align*}
\int_0^T\zeta(t)\Big[\mathcal H_{\eps,\delta}(t)-\mathcal H_{0,\eps}-\int_0^t\big(\langle f,\varphi_t\rangle_{\Lp2}+\langle M\mathcal R(Q),Q_t\rangle_{\Lp2}\big)ds\Big]dt\le0
\end{align*}
for every nonnegative $\zeta\in C_c^\infty(0,T)$. Thus \eqref{fde} holds for almost every $t$. The estimates \eqref{ab} and the bound with $C_\eps$ for the limit follow from those for $(\varphi_n,Q_n)$ by weak lower semicontinuity, and, for the penalty term, by Fatou's lemma.
\end{proof}

\section{The tangent equation and the limit \texorpdfstring{$\delta\to0$}{delta to 0}}\label{s6}\setcounter{equation}{0}

In this section $\eps$ is fixed and we let $\delta\to0$. Since the penalization force $\frac1\delta D\Psi(Q)$ is not bounded uniformly in $\delta$, we first remove it from the rotational equation, by testing \eqref{aqa} with the spatial tangent fields $BQ$ (Proposition~\ref{p7}). In the resulting identity all the terms are bounded uniformly in $\delta$. For fixed $\eps$ the deformation gradients converge strongly, and therefore we can pass to the limit $\delta\to0$ in all the terms (Proposition~\ref{p4}).

\subsection{Test fields which depend on the solution}\label{s6.1}

In order to eliminate the penalization force we want to test \eqref{aqa} with $\eta=BQ$, where $B\in C_c^\infty([0,T)\times\overline\Omega;\so)$. This field depends on the solution and it is not smooth in time with values in $\Hs1$, and therefore we have to extend \eqref{aqa} to a larger class of test fields.

\begin{lemma}\label{l9}
Let $(\varphi,Q)$ be given by Proposition~\ref{p10}. Then \eqref{aqa} holds for every
\begin{align}
\eta\in \Lp1(0,T;\Hs1(\Omega;\mathbb{R}^{3\times3}))\cap{\rm W}^{1,1}(0,T;\Lp2(\Omega;\mathbb{R}^{3\times3}))\quad\text{which vanishes in a neighbourhood of }t=T,\label{tts}
\end{align}
and, for every $B\in C_c^\infty([0,T)\times\overline\Omega;\so)$, the field $\eta=BQ$ belongs to this class.
\end{lemma}

\begin{proof}
Let $\mathcal V_T$ and $\lVert\cdot\rVert_{\mathcal V}$ be as in Lemma~\ref{ldens}, with $V=\Hs1(\Omega;\mathbb{R}^{3\times3})$. We show first that every term in \eqref{aqa} is a continuous linear functional of $\eta$ with respect to $\lVert\cdot\rVert_{\mathcal V}$. For the inertial term we have
\begin{align*}
\Big|\int_0^T\langle Q_t,\eta_t\rangle_{\Lp2}\,dt\Big|\le\lVert Q_t\rVert_{\Lp\infty(0,T;\Lp2)}\lVert\eta_t\rVert_{\Lp1(0,T;\Lp2)},
\end{align*}
and the terms with $\Curl Q$ and $\D Q$ are estimated in the same way, by $\lVert\eta\rVert_{\Lp1(0,T;\Hs1)}$. Due to the embedding $\Hs1\hookrightarrow\Lp6$, the fields $\D\varphi$ and $Q$ belong to $\Lp\infty(0,T;\Lp6)$, and the growth estimates \eqref{ec} and \eqref{dps} give $D_Q\widetilde W(Q,\D\varphi)\in\Lp\infty(0,T;\Lp3)$ and $D\Psi(Q)\in\Lp\infty(0,T;\Lp{6/5})$. Since $\eta\in\Lp1(0,T;\Lp6)$ and $\Omega$ is bounded, H\"older's inequality gives the continuity of the corresponding terms. For the term with $M$ and for the initial term $\mu_r\langle Z_0R_0,\eta(0)\rangle_{\Lp2}$ we use $M\mathcal R(Q)\in\Lp1(0,T;\Lp2)$, by \eqref{re}, and $\sup_t\lVert\eta(t)\rVert_2\le C\lVert\eta\rVert_{\mathcal V}$, by Lemma~\ref{ldens}(i). Now, by Lemma~\ref{ldens}(ii), every $\eta$ in the class \eqref{tts} is the limit, with respect to $\lVert\cdot\rVert_{\mathcal V}$, of functions in $C^\infty([0,T];\Hs1)$ which vanish near $t=T$ and for which \eqref{aqa} holds, and therefore \eqref{aqa} holds also for $\eta$.

Let now $\eta=BQ$. Since $B$ and its first-order derivatives are bounded, we have $\lVert BQ\rVert_{\Hs1}\le C_B\lVert Q\rVert_{\Hs1}$, and hence $BQ\in\Lp\infty(0,T;\Hs1)$. The product rule gives $(BQ)_t=B_tQ+BQ_t\in\Lp\infty(0,T;\Lp2)$, and $BQ=0$ near $t=T$, because $B$ has compact support in $[0,T)\times\overline\Omega$.
\end{proof}

\subsection{The tangent identity}\label{s6.2}

For an arbitrary matrix field $Q\in\Hs1(\Omega;\mathbb{R}^{3\times3})$ we define, in agreement with \eqref{mj2},
\begin{align}
\mathfrak m_j(Q)=\kappa\,\skw\big((\Curl Q)\,\anti(e_j)\,Q^T\big),\qquad j=1,2,3.\label{mjq}
\end{align}

\begin{proposition}\label{p7}
Let $(\varphi,Q)$ be given by Proposition~\ref{p10}. Then, for every $B\in C_c^\infty([0,T)\times\overline\Omega;\so)$,
\begin{align}
-\mu_r\int_0^T\!\!\int_\Omega\langle Q_tQ^T,B_t\rangle\,dxdt
+\sum_{j=1}^3\int_0^T\!\!\int_\Omega\big\langle\mathfrak m_j(Q)+\eps\,\partial_jQ\,Q^T,\partial_jB\big\rangle\,dxdt&\notag\\
-\int_0^T\!\!\int_\Omega\big\langle\widetilde P(Q,\D\varphi)\D\varphi^T+M\mathcal R(Q)Q^T,B\big\rangle\,dxdt
&=\mu_r\int_\Omega\langle Z_0,B(0)\rangle\,dx.\label{ta}
\end{align}
This identity does not contain terms proportional to $\delta^{-1}$.
\end{proposition}

\begin{proof}
By Lemma~\ref{l9}, $\eta=BQ$ is an admissible test field in \eqref{aqa}. We compute each term. All the calculations are pointwise.

\textit{Penalty.} By Lemma~\ref{l1}(i) we have $\langle D\Psi(Q),BQ\rangle=0$ pointwise, and the term with $\delta^{-1}$ vanishes identically.

\textit{Inertia.} From $(BQ)_t=B_tQ+BQ_t$ and $\langle Q_t,BQ_t\rangle=0$ we have $\langle Q_t,(BQ)_t\rangle=\langle Q_t,B_tQ\rangle=\langle Q_tQ^T,B_t\rangle$. Let us note that the orthogonality of $Q$ is not needed for this cancellation.

\textit{Curvature.} By \eqref{cm}, exactly as in \eqref{cbr}, we have $\Curl(BQ)=B\Curl Q-\sum_j(\partial_jB)Q\,\anti(e_j)$, and $\langle\Curl Q,B\Curl Q\rangle=0$. Using $\anti(e_j)^T=-\anti(e_j)$ and the skew-symmetry of $\partial_jB$, we obtain
\begin{align*}
\kappa\langle\Curl Q,\Curl(BQ)\rangle&=-\kappa\sum_{j=1}^3\langle\Curl Q,(\partial_jB)Q\,\anti(e_j)\rangle\\&=\kappa\sum_{j=1}^3\langle(\Curl Q)\anti(e_j)Q^T,\partial_jB\rangle=\sum_{j=1}^3\langle\mathfrak m_j(Q),\partial_jB\rangle.
\end{align*}

\textit{Regularization.} Since $\partial_j(BQ)=B\,\partial_jQ+(\partial_jB)Q$ and $\langle\partial_jQ,B\,\partial_jQ\rangle=0$, we have $\eps\langle\D Q,\D(BQ)\rangle=\eps\sum_j\langle\partial_jQ\,Q^T,\partial_jB\rangle$.

\textit{Strain energy and body couple.} By \eqref{noe}, $\langle D_Q\widetilde W(Q,\D\varphi),BQ\rangle=-\langle\widetilde P(Q,\D\varphi)\D\varphi^T,B\rangle$, and $\langle M\mathcal R(Q),BQ\rangle=\langle M\mathcal R(Q)Q^T,B\rangle$.

\textit{Initial term.} Since $R_0R_0^T=\id$, $\langle Z_0R_0,B(0)R_0\rangle=\tr(R_0^TZ_0^TB(0)R_0)=\tr(Z_0^TB(0))=\langle Z_0,B(0)\rangle$.

Putting these calculations in \eqref{aqa}, we obtain \eqref{ta}.
\end{proof}

We note that the cancellations in the proof of Proposition~\ref{p7} use only the left action $Q\mapsto BQ$ and the fact that $\D$ and $\Curl$ act on the rows of $Q$. With body tangent fields $QA$, $A\in\so$, the penalty and the inertial terms would still cancel. However, $\Curl(QA)$ contains the term $-\sum_j(\partial_jQ)A\,\anti(e_j)$, and its product with $\Curl Q$ is quadratic in $\D Q$ and does not vanish in general, and for this reason we work with the spatial form of the balance of angular momentum.

\subsection{The limit \texorpdfstring{$\delta\to0$}{delta to 0}}\label{s6.3}

Let $\eps\in(0,1]$ be fixed and let $(\varphi_\delta,Q_\delta)=(\varphi_{\eps,\delta},Q_{\eps,\delta})$ be given by Proposition~\ref{p10}.

\begin{proposition}\label{p4}
There exist a sequence $\delta_k\to0$ and a pair $(\varphi_\eps,R_\eps)$ with
\begin{align*}
\varphi_\eps-\mathrm{id}\in\Lp\infty(0,T;\Hs2\cap\Hs1_0)\cap{\rm W}^{1,\infty}(0,T;\Lp2),\qquad R_\eps\in\Lp\infty(0,T;\Hs1(\Omega;\SO))\cap{\rm W}^{1,\infty}(0,T;\Lp2),
\end{align*}
such that $\varphi_{\delta_k}\to\varphi_\eps$ in $C([0,T];\Hs1)$, $Q_{\delta_k}\to R_\eps$ in $C([0,T];\Lp2)$ and in $\Lp p(Q_T)$ for every $p<6$, and $R_\eps(t,x)\in\SO$ for a.e. $x$ and every $t\in[0,T]$. With $Z_\eps=R_{\eps,t}R_\eps^T$ and $P_\eps=P(R_\eps,\D\varphi_\eps)$, the pair satisfies $\varphi_\eps(0)=\varphi_{0,\eps}$, $R_\eps(0)=R_0$,
\begin{align}
-\rho\int_0^T\!\langle\varphi_{\eps,t},\psi_t\rangle_{\Lp2}\,dt
+\int_0^T\!\!\int_\Omega\langle P_\eps,\D\psi\rangle\,dxdt
+\eps\int_0^T\!\!\int_\Omega\langle\D^2\varphi_\eps,\D^2\psi\rangle\,dxdt
=\int_0^T\!\langle f,\psi\rangle_{\Lp2}\,dt+\rho\langle v_0,\psi(0)\rangle_{\Lp2}\label{me}
\end{align}
for every $\psi\in C^1([0,T];\Hs2\cap\Hs1_0)$ with $\psi(T)=0$,
\begin{align}
-\mu_r\int_0^T\!\!\int_\Omega\langle Z_\eps,B_t\rangle\,dxdt
+\sum_{j=1}^3\int_0^T\!\!\int_\Omega\big\langle\mathfrak m_j(R_\eps)+\eps\,\partial_jR_\eps R_\eps^T,\partial_jB\big\rangle\,dxdt&\notag\\
-\int_0^T\!\!\int_\Omega\langle P_\eps\D\varphi_\eps^T+M,B\rangle\,dxdt&=\mu_r\int_\Omega\langle Z_0,B(0)\rangle\,dx\label{te}
\end{align}
for every $B\in C_c^\infty([0,T)\times\overline\Omega;\so)$, and, for almost every $t\in(0,T)$,
\begin{align}
&\frac\rho2\lVert \varphi_{\eps,t}\rVert_2^2+\frac{\mu_r}{2}\lVert Z_\eps\rVert_2^2+\int_\Omega\Wstr(R_\eps^T\D\varphi_\eps)\,dx+\frac\kappa2\lVert \Curl R_\eps\rVert_2^2+\frac\eps2\lVert\D R_\eps\rVert_2^2+\frac\eps2\lVert\D^2\varphi_\eps\rVert_2^2\notag\\
&\qquad\le\mathcal H_{0,\eps}+\int_0^t\big(\langle f,\varphi_{\eps,t}\rangle_{\Lp2}+\langle M,Z_\eps\rangle_{\Lp2}\big)\,ds.\label{fdeps}
\end{align}
\end{proposition}

\begin{proof}
\textit{Compactness.} By Proposition~\ref{p10} we have
\begin{align*}
\lVert\varphi_\delta-\mathrm{id}\rVert_{\Lp\infty(0,T;\Hs2)}+\lVert Q_\delta\rVert_{\Lp\infty(0,T;\Hs1)}\le C_\eps,\qquad \lVert\varphi_{\delta,t}\rVert_{\Lp\infty(0,T;\Lp2)}+\lVert Q_{\delta,t}\rVert_{\Lp\infty(0,T;\Lp2)}\le C,
\end{align*}
with $C_\eps$ independent of $\delta$. Lemma~\ref{l13} shows that $\varphi_\delta$ and $Q_\delta$ are Lipschitz continuous with values in $\Lp2$, uniformly in $\delta$. By Remark~\ref{r3}, the bounds in $\Hs2$ and $\Hs1$ hold for every $t\in[0,T]$. As in the proof of Proposition~\ref{p10}, from \eqref{interp} and Lemma~\ref{l14} we get a subsequence with $\varphi_\delta\to\varphi_\eps$ in $C([0,T];\Hs1)$ and $\D\varphi_\delta\to\D\varphi_\eps$ in $\Lp p(Q_T)$. Moreover, $Q_\delta\to R_\eps$ in $C([0,T];\Lp2)$, in $\Lp p(Q_T)$ for every $p<6$, and almost everywhere in $Q_T$. Moreover, $\varphi_{\delta,t}$, $Q_{\delta,t}$, $\D^2\varphi_\delta$, $\D Q_\delta$ and $\Curl Q_\delta$ converge weakly-* in $\Lp\infty(0,T;\Lp2)$.

\textit{Recovery of the constraint.} In view of \eqref{ab}, $\int_0^T\!\int_\Omega\Psi(Q_\delta)\,dxdt\le CT\delta\to0$. Since $Q_\delta\to R_\eps$ a.e. and $\Psi$ is continuous and nonnegative, Fatou's lemma gives $\int_0^T\!\int_\Omega\Psi(R_\eps)\,dxdt=0$. From \eqref{pz} we deduce $R_\eps(t,x)\in\SO$ for a.e. $(t,x)\in Q_T$. By Fubini's theorem, the set $\mathcal T$ of the times $t$ for which $R_\eps(t,x)\in\SO$ for a.e. $x$ has full measure. For $t\in[0,T]$ we take $t_m\in\mathcal T$ with $t_m\to t$. Then $R_\eps(t_m)\to R_\eps(t)$ in $\Lp2(\Omega)$, hence a.e. in $\Omega$ for a subsequence. Since $\SO$ is closed, we obtain $R_\eps(t,x)\in\SO$ for a.e. $x$. Thus $|R_\eps|=\sqrt3$ and $R_\eps\in\Lp\infty(Q_T)$. Lemma~\ref{l5}, applied to $R_\eps^T$, allows us to differentiate $R_\eps R_\eps^T=\id$ with respect to time. We obtain $R_{\eps,t}R_\eps^T+R_\eps R_{\eps,t}^T=0$, and therefore $Z_\eps\in\Lp\infty(0,T;\Lp2(\Omega;\so))$ and $|R_{\eps,t}|=|Z_\eps R_\eps|=|Z_\eps|$.

\textit{The equations.} The function $\widetilde P$ is continuous and $|\widetilde P(Q,F)|\le C(1+|F|)$. Hence the a.e. convergence and Vitali's theorem give $\widetilde P(Q_\delta,\D\varphi_\delta)\to\widetilde P(R_\eps,\D\varphi_\eps)$ in $\Lp q(Q_T)$, $q<6$, and $\widetilde P(R_\eps,\D\varphi_\eps)=P_\eps$ by \eqref{ea}. Consequently, $\widetilde P(Q_\delta,\D\varphi_\delta)\D\varphi_\delta^T\to P_\eps\D\varphi_\eps^T$ in $\Lp1(Q_T)$, and from \eqref{apw} we obtain \eqref{me}. In \eqref{ta} we write $\langle Q_{\delta,t}Q_\delta^T,B_t\rangle=\langle Q_{\delta,t},B_tQ_\delta\rangle$, where $Q_{\delta,t}\rightharpoonup^*R_{\eps,t}$ in $\Lp\infty(0,T;\Lp2)$ and $B_tQ_\delta\to B_tR_\eps$ in $\Lp2(Q_T)$. Hence the first term converges, and its limit is $\langle R_{\eps,t},B_tR_\eps\rangle=\langle Z_\eps,B_t\rangle$. In the same way, the terms
\begin{align*}
\langle\mathfrak m_j(Q_\delta),\partial_jB\rangle=-\kappa\langle\Curl Q_\delta,(\partial_jB)Q_\delta\anti(e_j)\rangle,\qquad \langle\partial_jQ_\delta Q_\delta^T,\partial_jB\rangle=\langle\partial_jQ_\delta,(\partial_jB)Q_\delta\rangle
\end{align*}
are products of a weakly convergent factor in $\Lp2(Q_T)$ with a strongly convergent factor in $\Lp2(Q_T)$, and they converge, by Lemma~\ref{l15}. For the body couple we use $M\mathcal R(Q_\delta)\to M\mathcal R(R_\eps)=MR_\eps$ in $\Lp1(0,T;\Lp2)$, by dominated convergence, and $BQ_\delta\to BR_\eps$ in $C([0,T];\Lp2)$. We deduce
\begin{align*}
\langle M\mathcal R(Q_\delta)Q_\delta^T,B\rangle=\langle M\mathcal R(Q_\delta),BQ_\delta\rangle\to\langle MR_\eps,BR_\eps\rangle=\langle M,B\rangle\qquad\text{in }\Lp1(Q_T).
\end{align*} Thus \eqref{ta} gives \eqref{te}.

\textit{Energy inequality.} We proceed as in the proof of Proposition~\ref{p10}, with a nonnegative weight $\zeta\in C_c^\infty(0,T)$, and we omit the nonnegative penalty term in \eqref{fde}. The strain energy term converges, due to \eqref{ea} and to the strong convergence of $\D\varphi_\delta$. The other quadratic terms are lower semicontinuous, and we have $\lVert R_{\eps,t}\rVert_2=\lVert Z_\eps\rVert_2$. The work term of the body couple converges to
\begin{align*}
\int_0^t\langle MR_\eps,R_{\eps,t}\rangle_{\Lp2}\,ds=\int_0^t\langle M,Z_\eps\rangle_{\Lp2}\,ds,
\end{align*}
because $M\mathcal R(Q_\delta)\to MR_\eps$ strongly in $\Lp1(0,T;\Lp2)$ and $Q_{\delta,t}\rightharpoonup^*R_{\eps,t}$. Since $\mathcal H_{0,\eps}$ does not depend on $\delta$, \eqref{fdeps} follows.
\end{proof}

\section{The compensated torque identity}\label{s7}\setcounter{equation}{0}

In the limit $\eps\to0$ only the weak $\Lp2$-convergence of $\D\varphi_\eps$ is available, and in the term $\langle P_\eps\D\varphi_\eps^T,B\rangle$ of \eqref{te} we cannot pass to the limit by a strong--weak argument. In this section we show that the local balance \eqref{lam} holds, in a rigorous form, for the regularized balance of linear momentum \eqref{me}, and that the contribution of the regularization tends to zero as $\eps\to0$. First, we have to justify the use of the test function $Bu_\eps$ in \eqref{me}.

\begin{lemma}\label{l10}
Let $u\in\Lp\infty(0,T;\Hs2\cap\Hs1_0(\Omega;\mathbb{R}^3))\cap{\rm W}^{1,\infty}(0,T;\Lp2(\Omega;\mathbb{R}^3))$ and $B\in C_c^\infty([0,T)\times\overline\Omega;\so)$. Then the field $Y=Bu$ belongs to $\Lp1(0,T;\Hs2\cap\Hs1_0)\cap{\rm W}^{1,1}(0,T;\Lp2)$ and it vanishes near $t=T$. Moreover, there exist $Y_m\in C^1([0,T];\Hs2\cap\Hs1_0)$, vanishing near $t=T$, with $Y_m\to Y$ in $\Lp1(0,T;\Hs2)$, $(Y_m)_t\to Y_t$ in $\Lp1(0,T;\Lp2)$ and $Y_m(0)\to Y(0)$ in $\Lp2$. In particular, \eqref{me} holds for $\psi=Bu_\eps$, where $u_\eps=\varphi_\eps-\mathrm{id}$.
\end{lemma}

\begin{proof}
The multiplication by the smooth matrix field $B$ preserves $\Hs2$ and $\Hs1_0$, with $\lVert Bu\rVert_{\Hs2}\le C_B\lVert u\rVert_{\Hs2}$, and $(Bu)_t=B_tu+Bu_t\in\Lp\infty(0,T;\Lp2)$. Moreover, $Y$ vanishes near $t=T$, as $B$ does. The functions $Y_m$ are given by Lemma~\ref{ldens}(ii), with $V=\Hs2\cap\Hs1_0$, and Lemma~\ref{ldens}(i) gives $Y_m(0)\to Y(0)$ in $\Lp2$. Since $\varphi_{\eps,t}$, $P_\eps$ and $\D^2\varphi_\eps$ belong to $\Lp\infty(0,T;\Lp2)$, $f\in\Lp1(0,T;\Lp2)$, and $\sup_t\lVert\psi(t)\rVert_2$ is controlled by $\lVert\psi\rVert_{\Lp1(0,T;\Hs2)}+\lVert\psi_t\rVert_{\Lp1(0,T;\Lp2)}$ (Lemma~\ref{ldens}(i)), all the terms in \eqref{me} are continuous with respect to this norm, and therefore \eqref{me} extends to $\psi=Bu_\eps$.
\end{proof}

\begin{lemma}\label{l11}
For $\eps\in(0,1]$ let $(\varphi_\eps,R_\eps)$ be given by Proposition~\ref{p4}, and let $u_\eps=\varphi_\eps-\mathrm{id}$, $v_\eps=u_{\eps,t}$, $F_\eps=\D\varphi_\eps=\id+\D u_\eps$, $u_{0,\eps}=\varphi_{0,\eps}-\mathrm{id}$. Then, for every $B\in C_c^\infty([0,T)\times\overline\Omega;\so)$,
\begin{align}
\int_{Q_T}\langle P_\eps F_\eps^T,B\rangle\,dxdt
={}&\int_{Q_T}\langle P_\eps,B\rangle\,dxdt
-\int_{Q_T}u_{\eps,j}\,\partial_\alpha B_{ij}\,(P_\eps)_{i\alpha}\,dxdt
+\rho\int_{Q_T}u_{\eps,j}\,\partial_tB_{ij}\,v_{\eps,i}\,dxdt\notag\\
&+\int_{Q_T}u_{\eps,j}B_{ij}f_i\,dxdt+\rho\int_\Omega u_{0,\eps,j}B_{ij}(0)v_{0,i}\,dx
-\eps\int_{Q_T}\langle\D^2u_\eps,\D^2(Bu_\eps)\rangle\,dxdt,\label{cie}
\end{align}
and
\begin{align}
\Big|\eps\int_{Q_T}\langle\D^2u_\eps,\D^2(Bu_\eps)\rangle\,dxdt\Big|\le C_B\,\sqrt\eps\,\big(\sqrt\eps\lVert\D^2u_\eps\rVert_{\Lp2(Q_T)}\big)\lVert u_\eps\rVert_{\Lp2(0,T;\Hs1)}.\label{hre}
\end{align}
Assume, in addition, that $u_\eps\to u$ in $C([0,T];\Lp2)$, $v_\eps\rightharpoonup^*v$ in $\Lp\infty(0,T;\Lp2)$, $P_\eps\rightharpoonup P$ in $\Lp2(Q_T)$, that $\sqrt\eps\lVert\D^2u_\eps\rVert_{\Lp\infty(0,T;\Lp2)}$ and $\lVert u_\eps\rVert_{\Lp\infty(0,T;\Hs1)}$ are bounded, and that $u_{0,\eps}\to u_0$ in $\Lp2$. Let $F=\id+\D u$. Then
\begin{align}
\int_{Q_T}\langle P_\eps F_\eps^T,B\rangle\,dxdt\longrightarrow\int_{Q_T}\langle PF^T,B\rangle\,dxdt\qquad\text{for every }B\in C_c^\infty([0,T)\times\overline\Omega;\so).\label{ctc}
\end{align}
\end{lemma}

\begin{proof}
By Lemma~\ref{l10}, $\psi=Bu_\eps$ is an admissible test function in \eqref{me}. We compute the terms one by one. From $\varphi_{\eps,t}=v_\eps$, $\partial_t(Bu_\eps)=B_tu_\eps+Bv_\eps$ and $\langle v_\eps,Bv_\eps\rangle=0$ (see \eqref{sa0}) we see that the inertial term is $-\rho\int_{Q_T}\langle v_\eps,B_tu_\eps\rangle$. For the stress term we use $\partial_\alpha(B_{ij}u_{\eps,j})=B_{ij}\partial_\alpha u_{\eps,j}+(\partial_\alpha B_{ij})u_{\eps,j}$ and
\begin{align*}
\langle P_\eps,B\,\D u_\eps\rangle=\langle P_\eps(\D u_\eps)^T,B\rangle=\langle P_\eps F_\eps^T,B\rangle-\langle P_\eps,B\rangle.
\end{align*}
The force and initial terms are $\int_{Q_T}u_{\eps,j}B_{ij}f_i$ and $\rho\int_\Omega u_{0,\eps,j}B_{ij}(0)v_{0,i}$. Collecting these terms we obtain \eqref{cie}.

In order to estimate the regularizing term we write, for $\alpha,\beta=1,2,3$,
\begin{align*}
\partial_{\alpha\beta}(B_{ij}u_{\eps,j})=B_{ij}\partial_{\alpha\beta}u_{\eps,j}+(\partial_\alpha B_{ij})\partial_\beta u_{\eps,j}+(\partial_\beta B_{ij})\partial_\alpha u_{\eps,j}+(\partial_{\alpha\beta}B_{ij})u_{\eps,j}.
\end{align*}
The contribution of the first term vanishes, because for every pair $(\alpha,\beta)$ the vector $z$ with the components $z_i=\partial_{\alpha\beta}u_{\eps,i}$ satisfies $z^TBz=0$, $B$ being skew-symmetric, i.e.,
\begin{align}
\sum_{\alpha,\beta}\partial_{\alpha\beta}u_{\eps,i}\,B_{ij}\,\partial_{\alpha\beta}u_{\eps,j}=0.\label{hc}
\end{align}
The remaining terms contain at most first derivatives of $u_\eps$, and the Cauchy--Schwarz inequality gives \eqref{hre}.

Let us now pass to the limit. Under the additional assumptions, the right-hand side of \eqref{hre} is bounded by $C\sqrt\eps\to0$. In the second and in the third term of the right-hand side of \eqref{cie}, $u_\eps$ converges strongly in $\Lp2(Q_T)$. It is multiplied by a smooth bounded function and by $P_\eps$ or $v_\eps$, and these converge weakly in $\Lp2(Q_T)$. In the term with $f$ we use $u_\eps\to u$ in $C([0,T];\Lp2)$ and $f\in\Lp1(0,T;\Lp2)$. The term $\int_{Q_T}\langle P_\eps,B\rangle$ is linear in $P_\eps$, and the initial term converges, since $u_{0,\eps}\to u_0$ in $\Lp2$. By Lemma~\ref{l15}, the right-hand side of \eqref{cie} converges to the same expression, without the last term and with $(u,v,P,u_0)$ in place of $(u_\eps,v_\eps,P_\eps,u_{0,\eps})$, and it remains to identify this expression. To this aim we first let $\eps\to0$ in \eqref{me} with a fixed smooth test function $\psi$. Since
\begin{align*}
\Big|\eps\int_{Q_T}\langle\D^2u_\eps,\D^2\psi\rangle\,dxdt\Big|\le\sqrt\eps\,\big(\sqrt\eps\lVert\D^2u_\eps\rVert_{\Lp2(Q_T)}\big)\lVert\D^2\psi\rVert_{\Lp2(Q_T)}\to0,
\end{align*}
the limit satisfies
\begin{align}
-\rho\int_0^T\langle v,\psi_t\rangle_{\Lp2}\,dt+\int_{Q_T}\langle P,\D\psi\rangle\,dxdt=\int_0^T\langle f,\psi\rangle_{\Lp2}\,dt+\rho\langle v_0,\psi(0)\rangle_{\Lp2}\label{mlim}
\end{align}
for $\psi\in C_c^\infty([0,T)\times\Omega;\mathbb{R}^3)$. As $v$ and $P$ belong to $\Lp\infty(0,T;\Lp2)$, $f\in\Lp1(0,T;\Lp2)$ and the supremum of $\lVert\psi(t)\rVert_2$ is controlled by Lemma~\ref{ldens}(i), all the terms in \eqref{mlim} are continuous with respect to the norm $\lVert\psi\rVert_{\Lp1(0,T;\Hs1)}+\lVert\psi_t\rVert_{\Lp1(0,T;\Lp2)}$. We apply Lemma~\ref{ldens}(iii) with $V=\Hs1_0$ and $\mathcal D=C_c^\infty(\Omega;\mathbb{R}^3)$. The finite sums $\sum_k\theta_k(t)\gamma_k(x)$ belong to $C_c^\infty([0,T)\times\Omega;\mathbb{R}^3)$, and they are dense in the class of the functions $\psi\in\Lp1(0,T;\Hs1_0)\cap{\rm W}^{1,1}(0,T;\Lp2)$ which vanish near $t=T$. Hence \eqref{mlim} holds for every such $\psi$, in particular for $\psi=Bu$, because $u\in\Lp\infty(0,T;\Hs1_0)\cap{\rm W}^{1,\infty}(0,T;\Lp2)$. We have $u(0)=\lim_\eps u_{0,\eps}=u_0$, since $u_\eps\to u$ in $C([0,T];\Lp2)$. Testing \eqref{mlim} with $Bu$ and repeating the above calculation without the regularizing term, we see that the limit of the right-hand side of \eqref{cie} is $\int_{Q_T}\langle PF^T,B\rangle$. This proves \eqref{ctc}.
\end{proof}

\begin{remark}\label{r1}
The identity \eqref{cie} is the rigorous form of the local balance \eqref{lam} of the total angular momentum, and Lemma~\ref{l11} is closely related to the div--curl lemma of Murat and Tartar \cite{Murat1978,Tartar1979}. Indeed, in space--time the divergence of the field $(\rho v,-P)$ is controlled by the balance of linear momentum, while $F=\D\varphi$ is a gradient. We note that div--curl structures are used also in the regularity theory of stationary Cosserat equations, see Li and Wang \cite{LiWang2022}. However, we do not apply a local div--curl lemma directly, for two reasons. First, the rotational test fields $B$ do not vanish on $\partial\Omega$, since the natural boundary condition for the couple stresses is contained in the weak formulation, while in \eqref{cie} the boundary is handled by the Dirichlet condition for $u$. Second, the regularized balance of linear momentum contains the term with $\eps$, and the skew-symmetric cancellation \eqref{hc} shows directly that its contribution is of order $O(\sqrt\eps)$. Let us also notice that only the skew-symmetric part of $P_\eps F_\eps^T$ converges in this way. For the symmetric part, the term $\rho\langle v_\eps,Bv_\eps\rangle$ would be replaced by a term which is quadratic in $v_\eps$ and does not vanish.
\end{remark}

\section{The limit \texorpdfstring{$\eps\to0$}{epsilon to 0} and the proof of Theorem~\ref{th2}}\label{s8}\setcounter{equation}{0}

In this section we let $\eps\to0$ and we complete the proof of Theorem~\ref{th2}. The uniform estimates and the compactness are proved in Section~\ref{s8.1}. In Section~\ref{s8.2} we pass to the limit in the balance laws, and for the torque we use Lemma~\ref{l11}. The initial values of the velocities and the energy inequality are considered in Section~\ref{s8.3}.

\subsection{Uniform estimates and compactness}\label{s8.1}

Let $(\varphi_\eps,R_\eps)$ be given by Proposition~\ref{p4}, and let $u_\eps=\varphi_\eps-\mathrm{id}$, $Z_\eps=R_{\eps,t}R_\eps^T$, $F_\eps=\D\varphi_\eps$ and $P_\eps=P(R_\eps,F_\eps)$.

\begin{proposition}\label{p3}
There is a constant $C$, independent of $\eps\in(0,1]$, such that
\begin{align}
\esssup_{0<t<T}\Big[\lVert\varphi_{\eps,t}\rVert_2+\lVert Z_\eps\rVert_2+\lVert\D\varphi_\eps\rVert_2+\lVert u_\eps\rVert_{\Hs1}+\lVert\Curl R_\eps\rVert_2+\lVert\D R_\eps\rVert_2+\sqrt\eps\lVert\D^2\varphi_\eps\rVert_2\Big]\le C.\label{uem}
\end{align}
\end{proposition}

\begin{proof}
Since $R_\eps\in\SO$, we have $|R_\eps^TF_\eps|=|F_\eps|$, and \eqref{wc} gives $\Wstr(R_\eps^TF_\eps)\ge c|F_\eps|^2-C$. We add $C|\Omega|$ to both sides of \eqref{fdeps}. Then the left-hand side becomes a sum of nonnegative terms, and this sum controls $\frac\rho2\lVert\varphi_{\eps,t}\rVert_2^2$ and $\frac{\mu_r}2\lVert Z_\eps\rVert_2^2$. The work terms are estimated by $\big(\sqrt{2/\rho}\,\lVert f\rVert_2+\sqrt{2/\mu_r}\,\lVert M\rVert_2\big)$ times the square root of this sum. We use the argument from the proof of Proposition~\ref{p10}, with the essential supremum in place of the supremum. It leads to a bound of the left-hand side of \eqref{fdeps} which depends only on $\sup_{\eps}\mathcal H_{0,\eps}$, $\lVert f\rVert_{\Lp1(0,T;\Lp2)}$, $\lVert M\rVert_{\Lp1(0,T;\Lp2)}$, $|\Omega|$ and on the coefficients. In this way we obtain the bounds of all the terms in \eqref{uem}, except $\lVert u_\eps\rVert_{\Hs1}$ and $\lVert\D R_\eps\rVert_2$. The bound of $\lVert u_\eps\rVert_{\Hs1}$ follows from $\lVert\D u_\eps\rVert_2\le\lVert\D\varphi_\eps\rVert_2+\sqrt{3|\Omega|}$ and from the Poincar\'e inequality. For $\lVert\D R_\eps\rVert_2$ we use the inequality \eqref{nm} of Neff and M\"unch, proved for $\Hs1$-rotations in Lemma~\ref{l18}: since $R_\eps(t)\in\Hs1(\Omega;\SO)$ for a.e. $t$, we have $\lVert\D R_\eps(t)\rVert_2^2\le2\lVert\Curl R_\eps(t)\rVert_2^2\le C$.
\end{proof}

Let us remark that the estimate of $\D R_\eps$ is obtained only at this level, where the rotation constraint has already been recovered. For the approximations $Q_{\eps,\delta}$, which do not take values in $\SO$, the inequality \eqref{nm} is not available, and for this reason we need the term $\frac\eps2\lVert\D Q\rVert_2^2$. Since $|R_\eps|=\sqrt3$ and $|R_{\eps,t}|=|Z_\eps|$, we also have $\lVert R_\eps\rVert_{\Lp\infty(0,T;\Hs1)}\le C$ and $\lVert R_{\eps,t}\rVert_{\Lp\infty(0,T;\Lp2)}\le C$.

\begin{proposition}\label{p5}
There exist a sequence $\eps_k\to0$ and a pair $(\varphi,R)$ with
\begin{align*}
\varphi-\mathrm{id}\in\Lp\infty(0,T;\Hs1_0)\cap{\rm W}^{1,\infty}(0,T;\Lp2),\qquad R\in\Lp\infty(0,T;\Hs1(\Omega;\SO))\cap{\rm W}^{1,\infty}(0,T;\Lp2),
\end{align*}
such that, for $\eps=\eps_k\to0$,
\begin{align}
&\varphi_\eps\to\varphi,\quad R_\eps\to R\quad\text{in }C([0,T];\Lp2),\qquad R_\eps\to R\ \text{ a.e. in }Q_T,\notag\\
&\varphi_{\eps,t}\rightharpoonup^*\varphi_t,\quad \D\varphi_\eps\rightharpoonup^*\D\varphi,\quad R_{\eps,t}\rightharpoonup^*R_t,\quad\D R_\eps\rightharpoonup^*\D R,\quad \Curl R_\eps\rightharpoonup^*\Curl R\quad\text{in }\Lp\infty(0,T;\Lp2).\label{ew}
\end{align}
The $\Lp2$-continuous representative of $R$ satisfies $R(t,x)\in\SO$ for a.e. $x$ and every $t\in[0,T]$, $\varphi(0)=\varphi_0$ and $R(0)=R_0$. Moreover, $Z=R_tR^T\in\Lp\infty(0,T;\Lp2(\Omega;\so))$, $Z_\eps\rightharpoonup^*Z$ in $\Lp\infty(0,T;\Lp2)$, and $P_\eps\rightharpoonup P(R,\D\varphi)$ in $\Lp2(Q_T)$.
\end{proposition}

\begin{proof}
From \eqref{uem} and Lemma~\ref{l13} we deduce that the families $\varphi_\eps$ and $R_\eps$ are bounded in $\Lp\infty(0,T;\Hs1)$ and equi-Lipschitz with values in $\Lp2$. By Remark~\ref{r3}, the $\Hs1$-bounds hold at every time. Lemma~\ref{l14}, with $X=\Hs1$ and $H=\Lp2$, gives a subsequence which converges in $C([0,T];\Lp2)$, and a further subsequence converges a.e. Since $\Lp\infty(0,T;\Lp2)$ is the dual of the separable space $\Lp1(0,T;\Lp2)$, the Banach--Alaoglu theorem gives the weak-* convergences, for a further subsequence. The limits are identified by means of the strong convergence. For instance, if $\varphi_{\eps,t}\rightharpoonup^*w$, then for $\xi\in C_c^\infty((0,T);\Lp2)$ we have
\begin{align*}
\int_0^T\langle w,\xi\rangle_{\Lp2}dt=\lim_\eps\int_0^T\langle\varphi_{\eps,t},\xi\rangle_{\Lp2}dt=-\lim_\eps\int_0^T\langle\varphi_\eps,\xi_t\rangle_{\Lp2}dt=-\int_0^T\langle\varphi,\xi_t\rangle_{\Lp2}dt,
\end{align*}
i.e., $w=\varphi_t$. The weak-* limits of $\D\varphi_\eps$, $\D R_\eps$ and $\Curl R_\eps$ are identified in the same way, by an integration by parts in $x$ against test functions in $C_c^\infty(Q_T)$, and they are $\D\varphi$, $\D R$ and $\Curl R$. Since $R_\eps(t,x)\in\SO$ and $\SO$ is closed, from the a.e. convergence we deduce $R\in\SO$ a.e. in $Q_T$, and the argument from the proof of Proposition~\ref{p4} shows that this property holds for every $t$. The initial values follow from $R_\eps(0)=R_0$ and from $\varphi_\eps(0)=\varphi_{0,\eps}\to\varphi_0$ in $\Lp2$, see \eqref{ia}. Using Lemma~\ref{l5} we obtain also $Z\in\Lp\infty(0,T;\Lp2(\Omega;\so))$.

In order to identify the limit of $Z_\eps$, let $\xi\in\Lp2(Q_T;\mathbb{R}^{3\times3})$. We have $\langle Z_\eps,\xi\rangle=\langle R_{\eps,t},\xi R_\eps\rangle$, where $\xi R_\eps\to\xi R$ in $\Lp2(Q_T)$ by dominated convergence, since $R_\eps$ is bounded and converges a.e. Together with $R_{\eps,t}\rightharpoonup R_t$ in $\Lp2(Q_T)$, this gives $Z_\eps\rightharpoonup Z$ in $\Lp2(Q_T)$, and, $Z_\eps$ being bounded in $\Lp\infty(0,T;\Lp2)$, the convergence is also weak-* in this space. For the stress we use the fact that it is affine in $F$: from \eqref{wg} and \eqref{pp2},
\begin{align}
P(R,F)=2\mu R\,\sym(R^TF)+2\mu_cR\,\skw(R^TF)+\lambda\,\tr(R^TF)\,R-(2\mu+3\lambda)R,\label{pa}
\end{align}
i.e., $P(R,F)=\mathbb C(R)F+b(R)$, where the linear map $\mathbb C(R)$ and the matrix $b(R)$ depend continuously on $R$ and are bounded for $R\in\SO$. Let $\xi\in\Lp2(Q_T;\mathbb{R}^{3\times3})$ and let $\mathbb C(R)^*$ be the adjoint of $\mathbb C(R)$. By dominated convergence, $\mathbb C(R_\eps)^*\xi\to\mathbb C(R)^*\xi$ and $b(R_\eps)\to b(R)$ strongly in $\Lp2(Q_T)$, and with $F_\eps\rightharpoonup F=\D\varphi$ in $\Lp2(Q_T)$ we arrive at $\int_{Q_T}\langle P_\eps,\xi\rangle\to\int_{Q_T}\langle P(R,\D\varphi),\xi\rangle$.
\end{proof}

\subsection{Passage to the limit in the balance laws}\label{s8.2}

\begin{proposition}\label{p6}
The pair $(\varphi,R)$ from Proposition~\ref{p5} satisfies \eqref{mgf} and \eqref{rgf}.
\end{proposition}

\begin{proof}
Every $\psi\in C_c^\infty([0,T)\times\Omega;\mathbb{R}^3)$ is an admissible test function in \eqref{me}. The inertial term passes to the limit by the weak-* convergence of $\varphi_{\eps,t}$, and the stress term by $P_\eps\rightharpoonup P(R,\D\varphi)$, while the force term and the initial term do not depend on $\eps$. Due to \eqref{uem}, the regularizing term satisfies
\begin{align*}
\Big|\eps\int_{Q_T}\langle\D^2\varphi_\eps,\D^2\psi\rangle\,dxdt\Big|\le\sqrt\eps\,\big(\sqrt\eps\lVert\D^2\varphi_\eps\rVert_{\Lp2(Q_T)}\big)\lVert\D^2\psi\rVert_{\Lp2(Q_T)}\le C\sqrt\eps.
\end{align*}
Thus \eqref{mgf} holds.

Let now $B\in C_c^\infty([0,T)\times\overline\Omega;\so)$. In \eqref{te} the inertial term converges, since $Z_\eps\rightharpoonup^*Z$. For the couple stresses we write
\begin{align*}
\langle\mathfrak m_j(R_\eps),\partial_jB\rangle=-\kappa\langle\Curl R_\eps,(\partial_jB)R_\eps\anti(e_j)\rangle,
\end{align*}
where $\Curl R_\eps\rightharpoonup\Curl R$ in $\Lp2(Q_T)$ and $(\partial_jB)R_\eps\anti(e_j)\to(\partial_jB)R\anti(e_j)$ in $\Lp2(Q_T)$, and Lemma~\ref{l15} shows that this term converges to $\langle\mathfrak m_j(R),\partial_jB\rangle$. Since $|\partial_jR_\eps R_\eps^T|=|\partial_jR_\eps|$, the regularizing term satisfies, by \eqref{uem},
\begin{align*}
\Big|\eps\sum_{j=1}^3\int_{Q_T}\langle\partial_jR_\eps R_\eps^T,\partial_jB\rangle\,dxdt\Big|\le\eps\lVert\D R_\eps\rVert_{\Lp2(Q_T)}\lVert\D B\rVert_{\Lp2(Q_T)}\le C\eps,
\end{align*}
and the term with $M$ does not depend on $\eps$. It remains the torque. The assumptions of Lemma~\ref{l11} are satisfied: $u_\eps\to u=\varphi-\mathrm{id}$ in $C([0,T];\Lp2)$, $v_\eps=\varphi_{\eps,t}\rightharpoonup^*\varphi_t$, $P_\eps\rightharpoonup P(R,\D\varphi)$ in $\Lp2(Q_T)$, the bounds follow from \eqref{uem}, and $u_{0,\eps}\to u_0$ in $\Lp2$ by \eqref{ia}. Therefore
\begin{align*}
\int_{Q_T}\langle P_\eps F_\eps^T,B\rangle\,dxdt\to\int_{Q_T}\langle P(R,\D\varphi)\D\varphi^T,B\rangle\,dxdt,
\end{align*}
and \eqref{te} gives \eqref{rgf}.
\end{proof}

\subsection{Initial velocities and the energy inequality}\label{s8.3}

\begin{proposition}\label{p11}
Let $(\varphi,R)$ be the pair from Proposition~\ref{p5} and $Z=R_tR^T$. Then $\varphi_t$ and $Z$ have representatives $\varphi_t\in C_w([0,T];\Lp2(\Omega;\mathbb{R}^3))$ and $Z\in C_w([0,T];\Lp2(\Omega;\so))$, with $\varphi_t(0)=v_0$ and $Z(0)=Z_0$. Moreover,
\begin{align}
\varphi\in C_w([0,T];\Hs1(\Omega;\mathbb{R}^3)),\qquad R\in C_w([0,T];\Hs1(\Omega;\mathbb{R}^{3\times3})).\label{wcc}
\end{align}
\end{proposition}

\begin{proof}
Let $\eta\in C_c^\infty(\Omega;\mathbb{R}^3)$. Taking $\psi(t,x)=\theta(t)\eta(x)$ in \eqref{mgf}, with $\theta\in C_c^\infty([0,T))$, we obtain
\begin{align*}
-\rho\int_0^T\langle\varphi_t,\eta\rangle_{\Lp2}\theta'\,dt=\rho\langle v_0,\eta\rangle_{\Lp2}\theta(0)+\int_0^Tg_\eta\,\theta\,dt,\qquad g_\eta=\langle f,\eta\rangle_{\Lp2}-\langle P(R,\D\varphi),\D\eta\rangle_{\Lp2}\in\Lp1(0,T).
\end{align*}
For $\theta\in C_c^\infty((0,T))$ this means that the distributional derivative of $t\mapsto\rho\langle\varphi_t(t),\eta\rangle_{\Lp2}$ is $g_\eta\in\Lp1(0,T)$. Hence this function has an absolutely continuous representative $\rho\,c_\eta$, with $\rho\,c_\eta'=g_\eta$. For $\theta\in C_c^\infty([0,T))$ an integration by parts gives
\begin{align*}
-\rho\int_0^Tc_\eta\theta'\,dt=\rho\,c_\eta(0)\theta(0)+\int_0^Tg_\eta\theta\,dt.
\end{align*} Comparing with the above identity for $\theta(0)\ne0$, we deduce $c_\eta(0)=\langle v_0,\eta\rangle_{\Lp2}$. Since $\varphi_t\in\Lp\infty(0,T;\Lp2)$ and $C_c^\infty(\Omega;\mathbb{R}^3)$ is dense in $\Lp2(\Omega;\mathbb{R}^3)$, Lemma~\ref{l17} gives a representative $\varphi_t\in C_w([0,T];\Lp2)$ with $\langle\varphi_t(t),\eta\rangle_{\Lp2}=c_\eta(t)$ for all $t$ and all $\eta\in C_c^\infty$. In particular, $\langle\varphi_t(0),\eta\rangle_{\Lp2}=\langle v_0,\eta\rangle_{\Lp2}$ for all $\eta\in C_c^\infty$, and hence $\varphi_t(0)=v_0$.

In the same way we take $B(t,x)=\theta(t)B_0(x)$ in \eqref{rgf}, with $B_0\in C^\infty(\overline\Omega;\so)$. The function
\begin{align*}
h_{B_0}=-\sum_{j=1}^3\langle\mathfrak m_j(R),\partial_jB_0\rangle_{\Lp2}+\langle P(R,\D\varphi)\D\varphi^T+M,B_0\rangle_{\Lp2}
\end{align*}
belongs to $\Lp1(0,T)$, since $\mathfrak m_j(R)\in\Lp\infty(0,T;\Lp2)$, $P(R,\D\varphi)\D\varphi^T\in\Lp\infty(0,T;\Lp1)$ and $M\in\Lp1(0,T;\Lp2)$, and $\mu_r\frac{d}{dt}\langle Z,B_0\rangle_{\Lp2}=h_{B_0}$ in the sense of distributions on $(0,T)$. As before, it follows that $t\mapsto\langle Z(t),B_0\rangle_{\Lp2}$ has an absolutely continuous representative, whose value at $t=0$ is $\langle Z_0,B_0\rangle_{\Lp2}$. Since the smooth skew-symmetric fields are dense in $\Lp2(\Omega;\so)$ and $Z\in\Lp\infty(0,T;\Lp2)$, Lemma~\ref{l17} gives $Z\in C_w([0,T];\Lp2(\Omega;\so))$ and $Z(0)=Z_0$.

The weak continuity \eqref{wcc} is a particular case of a result of Strauss \cite{Strauss1966}, and we give here only the short argument. Let $t_n\to t$. By Remark~\ref{r3}, the $\Hs1$-bounds of the $\Lp2$-continuous representatives hold at every time, and therefore $\varphi(t_n)$ and $R(t_n)$ are bounded in $\Hs1$. Every subsequence has a further subsequence which converges weakly in $\Hs1$, and, by the continuity in $\Lp2$, its limit is $\varphi(t)$, respectively $R(t)$. Hence the whole sequences converge weakly in $\Hs1$.
\end{proof}

\begin{proposition}\label{p12}
For the representatives from Proposition~\ref{p11}, the energy inequality \eqref{eat} holds for every $t\in[0,T]$.
\end{proposition}

\begin{proof}
Let $\zeta\in C_c^\infty(0,T)$, $\zeta\ge0$. We omit in \eqref{fdeps} the two nonnegative terms multiplied by $\eps$, we multiply by $\zeta(t)$ and we integrate over $(0,T)$. By Fubini's theorem, the work term becomes
\begin{align*}
\int_0^T\Big(\int_s^T\zeta\,dt\Big)\big(\langle f,\varphi_{\eps,t}\rangle_{\Lp2}+\langle M,Z_\eps\rangle_{\Lp2}\big)\,ds.
\end{align*}
It converges to the corresponding expression for $(\varphi,R)$, since $\big(\int_s^T\zeta\,dt\big)f$ and $\big(\int_s^T\zeta\,dt\big)M$ belong to $\Lp1(0,T;\Lp2)$ and $\varphi_{\eps,t}\rightharpoonup^*\varphi_t$, $Z_\eps\rightharpoonup^*Z$ in $\Lp\infty(0,T;\Lp2)$. The initial energies $\mathcal H_{0,\eps}$ converge to $\mathcal H_0$. On the left-hand side, $\sqrt\zeta\,\varphi_{\eps,t}$, $\sqrt\zeta\,Z_\eps$ and $\sqrt\zeta\,\Curl R_\eps$ converge weakly in $\Lp2(Q_T)$. As in the proof of Proposition~\ref{p5}, the a.e. convergence of the bounded fields $R_\eps$ and the weak convergence of $F_\eps$ give $R_\eps^TF_\eps\rightharpoonup R^TF$ in $\Lp2(Q_T)$. Under the conditions \eqref{cp} the function $\Wstr$ is convex, see Section~\ref{s2.3}, and the functional $U\mapsto\int_{Q_T}\zeta\,\Wstr(U)\,dxdt$ is convex and continuous on $\Lp2(Q_T)$. Hence it is weakly lower semicontinuous, and we arrive at
\begin{align*}
\int_0^T\zeta(t)\Big[\mathcal E_{\rm ph}(t)-\mathcal H_0-\int_0^t\big(\langle f,\varphi_t\rangle_{\Lp2}+\langle M,Z\rangle_{\Lp2}\big)ds\Big]dt\le0,
\end{align*}
where $\mathcal E_{\rm ph}(t)$ is the left-hand side of \eqref{eat}. Since $\zeta\ge0$ is arbitrary, \eqref{eat} holds for almost every $t$.

In order to obtain \eqref{eat} for every $t\in[0,T]$, we consider a sequence $t_j\to t$ of times for which \eqref{eat} holds. By Proposition~\ref{p11}, $\varphi_t(t_j)\rightharpoonup\varphi_t(t)$ and $Z(t_j)\rightharpoonup Z(t)$ in $\Lp2$, and $\varphi(t_j)\rightharpoonup\varphi(t)$, $R(t_j)\rightharpoonup R(t)$ in $\Hs1$. Hence $\Curl R(t_j)\rightharpoonup\Curl R(t)$ in $\Lp2$. Moreover, $R(t_j)\to R(t)$ in $\Lp2$ and $|R(t_j)|=\sqrt3$. For a subsequence, which we do not relabel, $R(t_j)\to R(t)$ a.e. By dominated convergence we get $R(t_j)\xi\to R(t)\xi$ in $\Lp2$ for every $\xi\in\Lp2(\Omega;\mathbb{R}^{3\times3})$, and thus $R(t_j)^T\D\varphi(t_j)\rightharpoonup R(t)^T\D\varphi(t)$ in $\Lp2$. By the weak lower semicontinuity of all the terms of $\mathcal E_{\rm ph}$, $\mathcal E_{\rm ph}(t)\le\liminf_j\mathcal E_{\rm ph}(t_j)$, while the right-hand side of \eqref{eat} is continuous in $t$. Therefore \eqref{eat} holds at $t$.
\end{proof}

\begin{proof}[Proof of Theorem~\ref{th2}]
We collect the steps. For fixed $\eps,\delta\in(0,1]$, Proposition~\ref{p10} gives a solution of the doubly regularized problem. For fixed $\eps$, the penalization force is eliminated from the rotational equation by Proposition~\ref{p7}, and Proposition~\ref{p4} gives the limit $\delta\to0$, with values in $\SO$. The estimates of Proposition~\ref{p3} do not depend on $\eps$, and the estimate of $\D R_\eps$ is a consequence of \eqref{nm}. Proposition~\ref{p5} gives the limit pair $(\varphi,R)$, with $R\in\Lp\infty(0,T;\Hs1(\Omega;\SO))$, $\varphi(0)=\varphi_0$ and $R(0)=R_0$. Proposition~\ref{p6} shows that $(\varphi,R)$ satisfies \eqref{mgf} and \eqref{rgf}, the limit of the elastic torque being identified by the compensated identity of Lemma~\ref{l11}. The weakly continuous representatives of the velocities and their initial values are given by Proposition~\ref{p11}, while the energy inequality \eqref{eat} for every $t\in[0,T]$ is proved in Proposition~\ref{p12}.
\end{proof}

\section{The case \texorpdfstring{$\mu_c=\mu$, $\lambda=0$}{mu\_c=mu, lambda=0} and other curvature energies}\label{s9}\setcounter{equation}{0}

In this section we explain which steps of the proof of Theorem~\ref{th2} become simpler when the elastic torque is affine in $F$, and we compare our problem with the theory of wave maps (Section~\ref{s9.1}). In Section~\ref{s9.2} we show that the proof applies also to a class of other isotropic curvature energies, but not to the energy $\frac\kappa2|\Div R|^2$ alone. In both subsections we only indicate the changes, and we do not repeat the arguments from the previous sections.

\subsection{The case \texorpdfstring{$\mu_c=\mu$, $\lambda=0$}{mu\_c=mu, lambda=0} and the relation with wave maps}\label{s9.1}

By Proposition~\ref{p1}, the elastic torque is affine in $F$ if and only if $\mu_c=\mu$ and $\lambda=0$, and in this case we have $\Wstr(R^TF)=\mu|F-R|^2$. The function $(Q,F)\mapsto\mu|F-Q|^2$ is defined for all matrices $Q$ and it is invariant under $(Q,F)\mapsto(\Lambda Q,\Lambda F)$, $\Lambda\in\SO$. Hence it can be used in the approximate problem instead of the extension $\widetilde W$ from Section~\ref{s4.2}. Its derivatives with respect to $F$ and $Q$ are $2\mu(F-Q)$ and $-2\mu(F-Q)$, which are affine in $F$. Since $FF^T$ is symmetric, the torque in the tangent identity becomes $\langle2\mu(F-Q)F^T,B\rangle=-2\mu\langle QF^T,B\rangle$, i.e., the product of the approximate rotation, which converges strongly, with the deformation gradient, which converges weakly. Therefore we can pass directly to the weak limit, and in this case we need neither the regularizing term $\frac\eps2\lVert\D^2\varphi\rVert_2^2$ nor the compensated identity from Section~\ref{s7}. However, with the curvature energy $\frac\kappa2|\Curl R|^2$ the regularization $\frac\eps2\lVert\D Q\rVert_2^2$ is still needed, since $\Curl Q$ does not control $\D Q$ outside $\SO$.

Let us assume, in addition to $\mu_c=\mu$, $\lambda=0$, that the curvature energy $\frac\kappa2|\Curl R|^2$ is replaced by the Dirichlet energy $\frac\kappa2|\D R|^2$. Then our problem is very close to the problem of wave maps with values in $\SO$. We use the body variables $\widehat Z=R^TR_t=R^TZR$ and $K_i=R^T\partial_iR$, $i=1,2,3$, which are skew-symmetric. With $\alpha=2\mu$, the balance of angular momentum reads
\begin{align*}
\mu_r\widehat Z_t-\kappa\sum_{i=1}^3\partial_iK_i-\alpha\,\skw\big(R^T(\D\varphi-R)\big)=R^TMR,
\end{align*}
and it is coupled with $\rho\varphi_{tt}-\alpha\Div(\D\varphi-R)=f$.

The energy identity in these variables follows from the Maurer--Cartan relation
\begin{align*}
(K_i)_t=\partial_i\widehat Z+[K_i,\widehat Z],
\end{align*}
which we obtain by differentiating $K_i$ and $\widehat Z$ and using $\partial_iR=RK_i$, $R_t=R\widehat Z$. We also need $\langle K_i,[K_i,\widehat Z]\rangle=\tr(K_i^TK_i\widehat Z)-\tr(K_iK_i^T\widehat Z)=0$. This holds by the cyclicity of the trace, since $K_i^TK_i=K_iK_i^T=-K_i^2$. In the same way $\langle\widehat Z,[\widehat Z,A]\rangle=0$ for $A\in\so$. Since the variation of $\widehat Z$ along $Re^{sA}$ is $A_t+[\widehat Z,A]$, it follows that, for a scalar micro-inertia, the body form of the equation contains no gyroscopic term.

Without the coupling term, the rotational equation is the equation of wave maps with values in $\SO$, while the coupling term is of order zero in $R$ and linear in $\D\varphi$. In this situation we can follow step by step the construction of Shatah \cite{Shatah1988} and Freire \cite{Freire1996}, in the form given by Struwe \cite{Struwe1995} for ${\rm SO}(n)$. One penalization parameter is sufficient, and the penalization force is eliminated by testing with tangent fields. The coupling term passes to the limit as a product of strongly convergent rotations with weakly convergent deformation gradients. In other words, in this particular case the coupled system can be treated with the techniques developed for wave maps, without new ideas, and we do not give the details.

Let us also remark that, for the Dirichlet energy, the cancellations from the proof of Proposition~\ref{p7} hold also for the body tangent fields $RA$, because $\langle\partial_jR,(\partial_jR)A\rangle=0$. Therefore both the spatial and the body form of the balance of angular momentum can be used, while for the energy $\frac\kappa2|\Curl R|^2$ only the spatial tangent fields are suitable, see the remark after Proposition~\ref{p7}.

\subsection{Other isotropic curvature energies}\label{s9.2}

The proof of Theorem~\ref{th2} can be repeated for the curvature energies
\begin{align}
\nu_1|\D R|^2+\nu_2|\Curl R|^2+\nu_3|\Div R|^2,\qquad \nu_1,\nu_2,\nu_3\ge0,\quad \nu_1+\nu_2>0.\label{gce}
\end{align}
Indeed, the additional terms have the same structure as $|\Curl Q|^2$. They are quadratic forms in $\D Q$ with constant coefficients, which are defined for all matrix fields, and $\Div(BQ)-B\Div Q=\sum_j(\partial_jB)Qe_j$ contains no derivatives of $Q$. Moreover, on $\SO$ the energy \eqref{gce} is bounded from below by $(\nu_1+\frac12\nu_2)|\D R|^2$, see \eqref{nm}. In order to see which energies are obtained in this way, let $R\in\Hs1(\Omega;\SO)$ and let $k_j$ and $\Gamma$ be as in Lemma~\ref{l18}. We have $\Div R=R\sum_jk_j\times e_j=-2R\axl(\skw\Gamma)$, and, in view of \eqref{nye}, $|\Div R|^2=2|\skw\Gamma|^2=2|\skw(R^T\Curl R)|^2$. Hence the term with $\Div R$ only increases the weight of the skew-symmetric part of the dislocation density tensor, while the term with $\D R$ is the Dirichlet energy from Section~\ref{s9.1}, which controls $\D Q$ also outside $\SO$.

The condition $\nu_1+\nu_2>0$ in \eqref{gce} cannot be dropped. For $\nu_1=\nu_2=0$ only the energy $\frac\kappa2|\Div R|^2$ remains, and the argument does not work. On $\SO$ this energy controls only the skew-symmetric part of $\Gamma$, and it vanishes on nontrivial rotation fields. Indeed, let $\theta:\mathbb{R}\to\mathbb{R}$ be smooth and let $R(x)=e^{\theta(x_3)\anti(e_3)}$ be the rotation about $e_3$ with the angle $\theta(x_3)$. We have $\partial_1R=\partial_2R=0$ and $\partial_3R=\theta'(x_3)R\,\anti(e_3)$, and therefore
\begin{align*}
\Div R=\theta'(x_3)\,R\,(e_3\times e_3)=0,\qquad |\D R|^2=|\Curl R|^2=2\,\theta'(x_3)^2.
\end{align*}
For $\theta_n(s)=ns$ the curvature energy $\frac\kappa2\lVert\Div R_n\rVert_2^2$ vanishes and $\lVert\D R_n\rVert_2\to\infty$. Moreover, $R_n\rightharpoonup e_3\otimes e_3$ weakly in $\Lp2(\Omega)$, because $\cos(nx_3)\rightharpoonup0$ and $\sin(nx_3)\rightharpoonup0$, and the weak limit is not a rotation. For $\varphi=\mathrm{id}$ the strain energy $\int_\Omega\Wstr(R_n^T)\,dx$ remains bounded as well. Therefore, for the energy $\frac\kappa2|\Div R|^2$, sequences with bounded energy are not compact in $\Lp2$, they do not preserve the constraint $R\in\SO$ in the limit, and the estimates and the compactness from Propositions~\ref{p3} and \ref{p5} are not available. The same degeneracy can be seen in the linearization at $R=\id$: for $R\approx\id+\anti(a)$ we have $\Div R\approx\sum_j\partial_ja\times e_j=-{\rm curl}\,a$, and the infinitesimal rotations $a=\nabla\psi$ do not contribute to the curvature energy, while $\Curl(\anti(a))=-(\D a)^T+({\rm div}\,a)\id$ controls the whole gradient of $a$.

\section{Final comments}\label{s10}\setcounter{equation}{0}

In this paper we have proved the existence of global finite-energy weak solutions for the geometrically nonlinear Cosserat elastodynamics. The strain energy is the general isotropic quadratic energy, with all coefficients satisfying \eqref{cp}, the curvature energy is the energy of the dislocation density tensor, the micro-inertia is scalar, and body forces and body couples are taken into account. Compared to the theory of wave maps, two new ingredients are needed: the local form of the conservation law of the total angular momentum, which identifies the quadratic elastic torque, and, for the curvature energy $\frac\kappa2|\Curl R|^2$, the spatial tangent fields together with the inequality of Neff and M\"unch.

Our result is based on two simplifying assumptions. The first one is the scalar micro-inertia. For a general positive definite micro-inertia tensor $\mathbb J$, the kinetic energy is $\frac12\langle\mathbb J\widehat Z,\widehat Z\rangle$, where $\widehat Z=R^TR_t$ is the body angular velocity from Section~\ref{s9.1}, and its variation contains the term $\langle\mathbb J\widehat Z,[\widehat Z,A]\rangle$, which is quadratic in the angular velocity and does not vanish in general. The second assumption concerns the curvature energy $\frac\kappa2|\Curl R|^2$. The proof applies also to the energies \eqref{gce}, see Section~\ref{s9.2}, but we do not know whether it can be extended to all isotropic quadratic curvature energies. Another open question is the weak--strong uniqueness. For wave maps, Widmayer \cite{Widmayer2015} has proved a local weak--strong uniqueness result, in the same paper in which he has shown the non-uniqueness of unrestricted weak solutions, while for a simplified hyperbolic Ericksen--Leslie system a weak--strong stability principle is given in \cite{ChengJiangLuo2021}. It would be interesting to see whether a relative energy argument, together with the spatial tangential formulation and the cancellations used in the present paper, gives weak--strong uniqueness when the comparison solution is more regular. More research is needed in this direction.

\appendix

\section{Auxiliary results}\label{s11}\setcounter{equation}{0}

\subsection{Compactness and weak convergence}\label{sA1}

Let us recall that, for the bounded Lipschitz domain $\Omega\subset\mathbb{R}^3$, we have $\Hs1(\Omega)\hookrightarrow\Lp6(\Omega)$, $\Hs1(\Omega)\Subset\Lp2(\Omega)$ and $\Hs2(\Omega)\Subset\Hs1(\Omega)$, see \cite[Chapter~9]{Brezis2011}. The same holds componentwise for vector- and matrix-valued functions. In addition, Stein's extension operator \cite{Stein1970} is bounded simultaneously from $\Lp2(\Omega)$, $\Hs1(\Omega)$ and $\Hs2(\Omega)$ into $\Lp2(\mathbb{R}^3)$, $\Hs1(\mathbb{R}^3)$ and $\Hs2(\mathbb{R}^3)$. For the Fourier transform $\widehat w$ of a function $w\in\Hs2(\mathbb{R}^3)$ the Cauchy--Schwarz inequality gives
\begin{align*}
\int(1+|\xi|^2)|\widehat w|^2\,d\xi\le\Big(\int|\widehat w|^2\,d\xi\Big)^{1/2}\Big(\int(1+|\xi|^2)^2|\widehat w|^2\,d\xi\Big)^{1/2}.
\end{align*}
Therefore
\begin{align}
\lVert w\rVert_{\Hs1}\le C\lVert w\rVert_2^{1/2}\lVert w\rVert_{\Hs2}^{1/2},\qquad \lVert w\rVert_{\Hs2}\le C\big(\lVert\D^2w\rVert_2+\lVert w\rVert_2\big)\qquad\text{for all }w\in\Hs2(\Omega),\label{interp}
\end{align}
where the second inequality follows from the first one, since $\lVert w\rVert_{\Hs2}\le\lVert w\rVert_2+\lVert\D w\rVert_2+\lVert\D^2w\rVert_2$ and, by Young's inequality, $\lVert\D w\rVert_2\le\lVert w\rVert_{\Hs1}\le\frac12\lVert w\rVert_{\Hs2}+C\lVert w\rVert_2$.

\begin{lemma}\label{l13}
Let $H$ be a Hilbert space and $u\in{\rm W}^{1,\infty}(0,T;H)$. Then $u$ has a unique representative in $C([0,T];H)$, and $\lVert u(t)-u(s)\rVert_H\le\lVert u_t\rVert_{\Lp\infty(0,T;H)}|t-s|$ for all $s,t\in[0,T]$.
\end{lemma}

This result is well known, see \cite[Section~5.9.2]{Evans2010}, and we recall only the argument.

\begin{proof}
After a modification on a set of times of measure zero we have $u(t)-u(s)=\int_s^tu_t(\tau)\,d\tau$ in $H$, and the inequality follows from the estimate of the Bochner integral. The continuous representative is unique, because two continuous functions which are equal almost everywhere are equal everywhere.
\end{proof}

\begin{lemma}\label{l14}
Let $X\Subset H$ be Banach spaces and let $u_n:[0,T]\to H$, $n\ge1$, be such that
\begin{align*}
\sup_n\sup_{t\in[0,T]}\lVert u_n(t)\rVert_X\le C,\qquad \lVert u_n(t)-u_n(s)\rVert_H\le\omega(|t-s|)\quad\text{for all }s,t\in[0,T],
\end{align*}
where $\omega(r)\to0$ as $r\to0$ and $\omega$ does not depend on $n$. Then $(u_n)$ is relatively compact in $C([0,T];H)$.
\end{lemma}

\begin{proof}
For every $t\in[0,T]$ the set $\{u_n(t)\}_n$ is bounded in $X$, and hence it is relatively compact in $H$. Moreover, the family $(u_n)$ is equicontinuous, and the assertion follows from the Arzel\`a--Ascoli theorem for functions with values in a metric space. More general compactness criteria in spaces of vector-valued functions can be found in the paper of Simon \cite{Simon1987}.
\end{proof}

\begin{remark}\label{r3}
When Lemma~\ref{l14} is applied, the bound in $X$ is known at the beginning only for almost every time. This is enough, as the following argument shows. Let $X\hookrightarrow H$ be Hilbert spaces, $u\in C([0,T];H)$, and $\lVert u(t)\rVert_X\le C$ for almost every $t\in(0,T)$. Then $u(t)\in X$ and $\lVert u(t)\rVert_X\le C$ for every $t\in[0,T]$. Indeed, for a fixed $t$ we take $t_k\to t$ outside the exceptional set. A subsequence of $u(t_k)$ converges weakly in $X$, hence also weakly in $H$, and, by the continuity in $H$, its limit is $u(t)$. The weak lower semicontinuity of the norm gives $\lVert u(t)\rVert_X\le C$. In the paper we use this remark with $H=\Lp2$ and $X=\Hs1$ or $X=\Hs2$.
\end{remark}

\begin{lemma}\label{l15}
Let $a_n\to a$ strongly and $b_n\rightharpoonup b$ weakly in $\Lp2(Q_T)$ (with values in some Euclidean spaces), let $\beta$ be a bilinear form and $\zeta\in\Lp\infty(Q_T)$. Then $\int_{Q_T}\zeta\,\beta(a_n,b_n)\to\int_{Q_T}\zeta\,\beta(a,b)$.
\end{lemma}

\begin{proof}
We have $\beta(a_n,b_n)-\beta(a,b)=\beta(a_n-a,b_n)+\beta(a,b_n-b)$. The integral of the first term is bounded by $C\lVert\zeta\rVert_\infty\lVert a_n-a\rVert_2\lVert b_n\rVert_2$, and it tends to zero. Since $\zeta a\in\Lp2(Q_T)$, the integral of the second one tends to zero by the weak convergence.
\end{proof}

\begin{lemma}\label{l16}
Let $H$ be a Hilbert space, $u_n\rightharpoonup u$ in $\Lp2(0,T;H)$ and $\zeta\in\Lp\infty(0,T)$, $\zeta\ge0$. Then $\int_0^T\zeta\lVert u\rVert_H^2\,dt\le\liminf_n\int_0^T\zeta\lVert u_n\rVert_H^2\,dt$.
\end{lemma}

\begin{proof}
The multiplication by $\sqrt\zeta$ is a bounded linear operator on $\Lp2(0,T;H)$. Hence $\sqrt\zeta u_n\rightharpoonup\sqrt\zeta u$, and the norm is weakly lower semicontinuous.
\end{proof}

\begin{lemma}\label{l17}
Let $H$ be a separable Hilbert space, let $\mathcal D\subset H$ be dense, and let $u\in\Lp\infty(0,T;H)$ be such that, for every $\phi\in\mathcal D$, the function $t\mapsto\langle u(t),\phi\rangle_H$ has a continuous representative on $[0,T]$. Then $u$ has a representative in $C_w([0,T];H)$.
\end{lemma}

Results of this type are classical (see Strauss \cite{Strauss1966}). We give the proof in the form in which the lemma is used in Section~\ref{s8.3}.

\begin{proof}
Since $H$ is separable, there is a countable set $\{\phi_m\}_{m\ge1}\subset\mathcal D$ which is dense in $H$. For each $m$ let $c_m\in C([0,T])$ be the continuous representative of $t\mapsto\langle u(t),\phi_m\rangle_H$, and let $N\subset(0,T)$ be a set of measure zero such that, for $t\notin N$, $\lVert u(t)\rVert_H\le L:=\lVert u\rVert_{\Lp\infty(0,T;H)}$ and $c_m(t)=\langle u(t),\phi_m\rangle_H$ for all $m$. For $t\notin N$ we have $|c_m(t)-c_l(t)|\le L\lVert\phi_m-\phi_l\rVert_H$, and, by the continuity of $c_m$, $c_l$ and the density of $[0,T]\setminus N$ in $[0,T]$, this inequality holds for every $t\in[0,T]$. Let $h\in H$ and $\phi_{m_k}\to h$. Then $(c_{m_k})_k$ is a Cauchy sequence in $C([0,T])$, and its limit, which we denote by $t\mapsto\ell_t(h)$, is continuous and does not depend on the chosen sequence. For $t\notin N$ we have $\ell_t(h)=\lim_k\langle u(t),\phi_{m_k}\rangle_H=\langle u(t),h\rangle_H$. Hence $h\mapsto\ell_t(h)$ is linear and $|\ell_t(h)|\le L\lVert h\rVert_H$, and, by the continuity of $t\mapsto\ell_t(h)$ and the density of $[0,T]\setminus N$, these two properties hold for every $t\in[0,T]$. By the Riesz theorem, for every $t$ there is $\widetilde u(t)\in H$ with $\langle\widetilde u(t),h\rangle_H=\ell_t(h)$ for all $h\in H$. Thus $t\mapsto\langle\widetilde u(t),h\rangle_H$ is continuous for every $h\in H$. We have $\widetilde u\in C_w([0,T];H)$ and $\widetilde u(t)=u(t)$ for $t\notin N$. Therefore $\widetilde u$ is a representative of $u$ in $C_w([0,T];H)$.
\end{proof}

\begin{lemma}\label{ldens}
Let $V$ be one of the spaces $\Hs1(\Omega)$, $\Hs1_0(\Omega)$ or $\Hs2\cap\Hs1_0(\Omega)$ (with values in $\mathbb{R}^3$ or $\mathbb{R}^{3\times3}$), and let
\begin{align*}
&\mathcal V_T=\big\{\eta\in\Lp1(0,T;V)\cap{\rm W}^{1,1}(0,T;\Lp2(\Omega)):\ \eta=0\ \text{on }(T-\tau,T)\text{ for some }\tau>0\big\},\\
&\lVert\eta\rVert_{\mathcal V}=\lVert\eta\rVert_{\Lp1(0,T;V)}+\lVert\eta_t\rVert_{\Lp1(0,T;\Lp2)}.
\end{align*}
{\rm (i)} Every $\eta\in\mathcal V_T$ has a representative in $C([0,T];\Lp2)$, and $\sup_{t\in[0,T]}\lVert\eta(t)\rVert_2\le C_T\lVert\eta\rVert_{\mathcal V}$.

{\rm (ii)} For every $\eta\in\mathcal V_T$ there are $\eta_\sigma\in C^\infty([0,T];V)$, vanishing near $t=T$, with $\lVert\eta_\sigma-\eta\rVert_{\mathcal V}\to0$ as $\sigma\to0$.

{\rm (iii)} Let $\mathcal D$ be a dense subset of $V$. Then the set of the finite sums $\sum_k\theta_k(t)\gamma_k(x)$, with $\theta_k\in C_c^\infty([0,T))$ and $\gamma_k\in\mathcal D$, is dense in $\mathcal V_T$ with respect to $\lVert\cdot\rVert_{\mathcal V}$.
\end{lemma}

\begin{proof}
(i) After a modification on a set of measure zero we have $\eta(t)=\eta(s)+\int_s^t\eta_t(\tau)\,d\tau$ in $\Lp2$, for all $s,t\in[0,T]$. Hence $\eta$ is continuous with values in $\Lp2$, and $\lVert\eta(t)\rVert_2\le\lVert\eta(s)\rVert_2+\lVert\eta_t\rVert_{\Lp1(0,T;\Lp2)}$. Integrating this inequality with respect to $s$ over $(0,T)$ and using $\lVert\cdot\rVert_2\le C\lVert\cdot\rVert_V$, we obtain the estimate.

(ii) Let $\eta=0$ on $(T-\tau,T)$. We extend $\eta$ to $(-T,0)$ by the even reflection $\bar\eta(t)=\eta(-t)$, and by $0$ for $t\ge T$. The extension has no jump at $t=0$ and at $t=T$, since $\eta$ is continuous with values in $\Lp2$, and therefore $\bar\eta\in{\rm W}^{1,1}(-T,\infty;\Lp2)\cap\Lp1(-T,\infty;V)$, where $\bar\eta_t(t)=-\eta_t(-t)$ for $t\in(-T,0)$, $\bar\eta_t=\eta_t$ on $(0,T)$ and $\bar\eta_t=0$ for $t>T$. We use the reflection, and not the constant extension by $\eta(0)$, because $\eta(0)$ belongs, in general, only to $\Lp2$, while the reflection keeps the values of $\bar\eta$ in $V$ for $t<0$. Let $\varrho_\sigma$ be a mollifier in $t$ with support in $(-\sigma,\sigma)$, $\sigma<\tau/2$, and let $\eta_\sigma=\varrho_\sigma*\bar\eta$. Then $\eta_\sigma\in C^\infty([0,T];V)$ and $\eta_\sigma=0$ on $(T-\tau/2,T]$. The mollification converges in $\Lp1_{\rm loc}$ for Bochner integrable functions, and therefore $\eta_\sigma\to\eta$ in $\Lp1(0,T;V)$ and $(\eta_\sigma)_t=\varrho_\sigma*\bar\eta_t\to\eta_t$ in $\Lp1(0,T;\Lp2)$.

(iii) In view of (ii), it is enough to approximate $g=\eta_\sigma\in C^\infty([0,T];V)$, which vanishes on $(T-\tau/2,T]$. Let $t_i=iT/N$, $i=0,\dots,N$, and let $\lambda_i$ be the piecewise linear hat functions with $\lambda_i(t_i)=1$ and $\lambda_i(t_l)=0$ for $l\ne i$. Since $g$ is of class $C^1$ with values in $V$, the interpolant $g_N=\sum_ig(t_i)\lambda_i$ satisfies $g_N\to g$ in ${\rm W}^{1,\infty}(0,T;V)$, and for $N$ large we have $g_N=0$ on $(T-\tau/4,T]$. We extend $g_N$ as in (ii) and we mollify in time with a small parameter. This gives finite sums $\sum_i\theta_i(t)g(t_i)$ with $\theta_i\in C_c^\infty([0,T))$, which converge to $g_N$ in $\lVert\cdot\rVert_{\mathcal V}$. Finally, we replace each $g(t_i)\in V$ by an element $\gamma_i\in\mathcal D$ close to it in $V$.
\end{proof}

\begin{lemma}\label{l5}
Let $U\in{\rm W}^{1,1}(0,T;\Lp2(\Omega;\mathbb{R}^{3\times3}))\cap\Lp\infty(Q_T)$. Then $U^TU\in{\rm W}^{1,1}(0,T;\Lp2)$ and $\partial_t(U^TU)=U_t^TU+U^TU_t$.
\end{lemma}

\begin{proof}
We extend $U$ constantly near the endpoints of $[0,T]$, and we mollify in time with a standard mollifier $\varrho_\sigma$ in the variable $t$, $U^\sigma=\varrho_\sigma*_tU$. Then $U^\sigma\to U$ in ${\rm W}^{1,1}(0,T;\Lp2)$ and, for a subsequence, a.e., and $\lVert U^\sigma\rVert_\infty\le\lVert U\rVert_\infty$. The product rule holds for the smooth functions $U^\sigma$, and we write
\begin{align*}
(U^\sigma_t)^TU^\sigma-U_t^TU=(U^\sigma_t-U_t)^TU^\sigma+U_t^T(U^\sigma-U).
\end{align*} The first term is bounded by $\lVert U\rVert_\infty\lVert U^\sigma_t-U_t\rVert_{\Lp1(0,T;\Lp2)}$, and therefore it tends to zero in $\Lp1(0,T;\Lp2)$. The second one tends to zero by dominated convergence, first in space and then in time, since $|U_t^T(U^\sigma-U)|\le2\lVert U\rVert_\infty|U_t|$, and the other product is treated in the same way. Thus $(U^\sigma)^TU^\sigma\to U^TU$ and $\partial_t\big((U^\sigma)^TU^\sigma\big)\to U_t^TU+U^TU_t$ in $\Lp1(0,T;\Lp2)$, and, passing to the limit in the definition of the distributional derivative, we obtain the assertion.
\end{proof}

\subsection{The formula of Nye and the inequality of Neff and M\"unch for \texorpdfstring{$\Hs1$}{H1}-rotations}\label{sA2}

\begin{lemma}\label{l18}
Let $R\in\Hs1(\Omega;\SO)$, and let $K_j=R^T\partial_jR$, $k_j=\axl K_j$, $j=1,2,3$, and $\Gamma=(k_1\,|\,k_2\,|\,k_3)$, i.e., $\Gamma_{lj}=(k_j)_l$. Then $K_j\in\Lp2(\Omega;\so)$, $\partial_jR=RK_j$ a.e., and
\begin{align}
R^T\Curl R=-\Gamma^T+(\tr\Gamma)\id,\qquad |\D R|^2=2|\Gamma|^2,\qquad |\Curl R|^2=|\Gamma|^2+\tr^2\Gamma\qquad\text{a.e. in }\Omega.\label{nye}
\end{align}
In particular, $|\D R|^2\le2|\Curl R|^2$ a.e. in $\Omega$.
\end{lemma}

\begin{proof}
The first formula in \eqref{nye} is the formula of Nye \cite{Nye1953}, and the inequality is due to Neff and M\"unch \cite{NeffMuench2008}, who considered rotation fields of class $C^1$. Since all the relations are pointwise, we only have to check that they hold a.e. for $\Hs1$-rotation fields. Since $R\in\Hs1\cap\Lp\infty$, the product rule $\partial_j(R^TR)=(\partial_jR)^TR+R^T\partial_jR$ holds in $\Lp2(\Omega)$. This is proved as Lemma~\ref{l5}, by mollification in space on subdomains $\Omega'\Subset\Omega$, since the distributional derivatives are tested with functions with compact support in $\Omega$. Since $R^TR=\id$ a.e., we obtain $K_j^T+K_j=0$ a.e. Hence $K_j\in\so$, and $|K_j|\le|R||\partial_jR|$ gives $K_j\in\Lp2$. Since $RR^T=\id$, $\partial_jR=RR^T\partial_jR=RK_j$.

By \eqref{cm} we have
\begin{align*}
R^T\Curl R=-\sum_{j=1}^3R^T(\partial_jR)\anti(e_j)=-\sum_{j=1}^3K_j\anti(e_j)=-\sum_{j=1}^3\anti(k_j)\anti(e_j).
\end{align*} For $a,b\in\mathbb{R}^3$ we have $\anti(a)\anti(b)c=a\times(b\times c)=b\,(a\cdot c)-c\,(a\cdot b)$, i.e., $\anti(a)\anti(b)=b\otimes a-(a\cdot b)\id$. Therefore
\begin{align*}
R^T\Curl R=-\sum_{j=1}^3e_j\otimes k_j+\Big(\sum_{j=1}^3(k_j)_j\Big)\id=-\Gamma^T+(\tr\Gamma)\id,
\end{align*}
because $(\sum_je_j\otimes k_j)_{pq}=(k_p)_q=\Gamma_{qp}$ and $\sum_j(k_j)_j=\sum_j\Gamma_{jj}$. Since $R$ is orthogonal, $|\partial_jR|=|K_j|=\sqrt2\,|k_j|$, and summing over $j$ we obtain $|\D R|^2=2|\Gamma|^2$. Finally,
\begin{align*}
|\Curl R|^2=|R^T\Curl R|^2=|\Gamma|^2-2\,(\tr\Gamma)^2+3\,(\tr\Gamma)^2=|\Gamma|^2+\tr^2\Gamma\ge\frac12|\D R|^2.
\end{align*}
\end{proof}

\section*{Statements and Declarations}

\noindent\textbf{Use of AI tools.}
During the preparation of this work, the authors used AI-assisted tools
for language editing, for verifying calculations, and for drafting assistance. The authors subsequently
reviewed and verified the relevant content and take full responsibility for
the accuracy and integrity of the published work.

\noindent\textbf{Competing interests.} The authors have no competing
interests to declare.

\noindent\textbf{Data availability.} Data sharing is not applicable to
this article, as no datasets were generated or analysed.

\paragraph*{Acknowledgments.}
		
		The work was supported by a grant of the Ministry of Education and Research, CNCS--UEFISCDI,
		project number PN-IV-P1-PCE2026-0163, within PNCDI IV.

\bibliographystyle{amsplain}
\bibliography{cosserat_references}

\end{document}